\documentclass[reqno]{amsart}
\usepackage{amsthm}
\usepackage{amsmath}
\usepackage{amssymb}
\usepackage{amsrefs}
\usepackage{enumitem}
\usepackage{crossreftools}
\usepackage{longtable}
\usepackage{afterpage}
\usepackage[font=normalsize]{caption} 
\usepackage{graphicx}
\usepackage[linesnumbered,ruled,vlined]{algorithm2e}
\usepackage{alphabeta}

\newlength{\figwidth}
\newlength{\figwidthB}
\newlength{\figjump}
\newtheorem{thm}{Theorem}
\newcommand{\figdir}[0]{.}

\newcommand\TS{\rule{0pt}{2.6ex}}
 
\newcommand{\gfextn}[0]{pdf}

\begin{document}

\title[Ideal solutions to PTE over the Eisenstein integers]{Ideal solutions in the Prouhet--Tarry--Escott problem over the Eisenstein integers}

\author[M.~J. Mossinghoff]{Michael J. Mossinghoff}
\address{Center for Communications Research\\
Princeton, NJ, USA}
\email{m.mossinghoff@ccr-princeton.org}

\date{\today}

\begin{abstract}
We find $75$ new primitive ideal solutions of size $9$ in the Prouhet--Tarry--Escott problem over the Eisenstein integers, and an infinite number of size $12$ using an elliptic curve of rank~2.
The latter are not inherited from the known infinite class of solutions of size~$12$ over the integers.
Four new sporadic solutions of size $12$ are also reported.
All of these solutions take advantage of symmetries available over the Eisenstein integers that are not present in the classical integer setting.
We also show that no symmetric ideal solutions with size $9$ and height at most $10000$ exist in the classical PTE problem over the integers, and report on new symmetric searches over the Gaussian integers at sizes $12$ and $16$, and over the Eisenstein integers at sizes $18$ and $24$.
\end{abstract}

\dedicatory{Dedicated to Krishna Alladi on the occasion of his 70th birthday}

\maketitle

\section{Introduction}\label{secIntro}

The Prouhet--Tarry--Escott (PTE) problem has a long history in additive number theory and Diophantine analysis, tracing back to correspondence between Euler and Goldbach around 1750.
Gaston Tarry and Edward Brind Escott made a number of contributions to this problem between 1908 and 1914 (see for example \cites{Aubry14,Escott10}), and after Wright \cite{Wright59} pointed out some earlier work on this topic by Eug\`ene Prouhet, the problem is most commonly designated using all three names.
See Dickson \cite{Dickson66}*{Chapter XXIV} for more on the early history of this problem.
In its classical setting, it asks for disjoint finite multisets of integers $A=\{a_1,\ldots,a_n\}$ and $B=\{b_1,\ldots,b_n\}$ of the same cardinality, having matching $k$th moments for all positive integers $k$ up to a given number $m$, so
\[
\sum_{i=1}^n a_i^k = \sum_{i=1}^n b_i^k
\]
for $1\leq k\leq m$.
The integer $n$ is called the \textit{size} of the problem and $m$ is its \textit{degree}.
Its \textit{height} is the largest element of $A$ or $B$ in absolute value.
The degree satisfies $m\leq n-1$, and PTE solutions where $m=n-1$ are known as \textit{ideal} solutions.
It is well known that if $(A,B)$ is a PTE solution of size $n$ and degree $m$, then applying any fixed affine map to the elements of $A$ and $B$ produces another solution.
We refer to \cites{Borwein02,BI94,Hua82,CMSV24} for these and other basic facts on this problem, as well as for additional background and history on it.

We require that the elements of $A$ and $B$ have no common factor, and apply an additive shift to normalize the presentation of a solution.
A commonly studied class of solutions has a natural normalized presentation: the class of \textit{symmetric} solutions.
For this class, when $n$ is even, the multisets $A$ and $B$ are each invariant under negation; when $n$ is odd, they satisfy $A=-B$.
Thus, in a symmetric solution, when $n$ is even the odd moments are all $0$ and so automatically match; when $n$ is odd, the even moments automatically match.
We call a symmetric PTE solution \textit{primitive} if the elements of its two sets have no common factor.

Ideal solutions in the PTE problem are known only for $n\leq10$ and $n=12$ \cites{Borwein02,CW08,Smyth91}, and in each of these cases except for $n=9$, an infinite family of distinct solutions is known (that is, after discounting simple affine equivalence).
These families at $n=6$, $8$, $10$ and $12$ are in fact symmetric.
Only two distinct ideal solutions are known however with size $n=9$, found by Letac in 1942 \cite{Letac42} (see also \cite{Gloden44}). Both are symmetric:
\begin{equation}\label{eqnPTEKnown9}
\begin{split}
A &= \{-98, -82, -58, -34, 13, 16, 69, 75, 99\},\; B=-A;\\
A &= \{-174, -148, -132, -50, -8, 63, 119, 161, 169\},\; B=-A.
\end{split}
\end{equation}

The PTE problem has been applied in broader settings too.
In 2007, Alpers and Tijdeman \cite{AT07} introduced a multidimensional generalization, and also applied the problem to the setting of the Gaussian integers $\mathbb{Z}[i]$.
In 2012 and 2013, Caley \cites{Caley12,Caley13} extended the PTE problem to the setting of the ring of integers over an algebraic number field, especially when that ring is a unique factorization domain (UFD), and paid particular attention to the setting of the Gaussian integers.
Caley adapted an algorithm of Borwein, Lisonek, and Percival \cite{BLP03} for searching for symmetric ideal solutions over the integers to the setting of the Gaussian integers, and found new solutions in this setting, not equivalent to known solutions over the integers, for sizes $6\leq n\leq8$ and $n=10$.

In 2024, the author, together with Coppersmith, Scheinerman, and VanderKam \cite{CMSV24}, reported on new algorithms for investigating the PTE problem, both over the integers and over the ring of integers of a number of imaginary quadratic number fields.
For the former case, the new methods allowed searching for symmetric ideal solutions over the integers to a significantly wider extent, in comparison with prior computational efforts.
For example, in 2003 Borwein, Lisonek, and Percival \cite{BLP03} established that the only symmetric ideal solutions of size $9$ and height at most $2000$ are equivalent to one of the Letac solutions \eqref{eqnPTEKnown9}.
In the 2024 effort, this bound was extended to height $7000$ by using new methods, and again no new primitive solutions were found.
In \cite{CMSV24}, the new method was also applied to the previously unexplored sizes $13\leq n\leq 16$, where no solutions were found up to particular heights.

For the PTE problem over broader algebraic settings, that same paper reported on searches over the ring of integers of several imaginary quadratic fields $\mathbb{Q}(i\sqrt{d})$ with class number~$1$: the Gaussian integers ($d=1$), the Eisenstein integers ($d=3$), and the cases $d=2$, $7$, $11$, $19$.
A solution was announced there for the first time over the Gaussian integers at size $n=12$, and four new solutions were found over this ring at $n=10$.
In addition, one solution was found at $n=9$ for the case $d=2$, and over the Eisenstein integers, one was announced at $n=9$, and two at $n=12$.

This article explores a number of new directions in the study of the Prouhet--Tarry--Escott problem.
First, we expand the search for symmetric ideal solutions of size $9$ over the integers, and verify that no new primitive solutions exist up to height $10000$, beyond those found by Letac.
This is accomplished by modifying the method of \cite{CMSV24} to take advantage of some structure at larger primes, which produce improved local restrictions and a more efficient search.
We prove the following theorem.

\begin{thm}\label{thm9Z10k}
There are exactly two primitive, symmetric, ideal solutions of size $9$ of the Prouhet--Tarry--Escott problem over $\mathbb{Z}$ with height at most $10^4$: the solutions of Letac \eqref{eqnPTEKnown9}.
\end{thm}

Second, we describe new searches for symmetric ideal solutions of sizes $12$ and $16$ over the Gaussian integers, and of sizes $9$, $12$, $18$, and $24$ over the Eisenstein integers.
Unlike the computations in \cite{CMSV24}, these methods restrict to searches for such solutions possessing symmetry different from the simple sign symmetry employed in the integer case, and so take advantage of the larger unit groups in these rings.
While these searches turn up no new examples for the Gaussian integers, they uncover a substantial number of new solutions over the Eisenstein integers at $n=9$ and $n=12$.
Third, we show that there are infinitely many primitive ideal solutions to the PTE problem with $n=12$ having six-fold symmetry over the Eisenstein integers, by identifying an elliptic curve with positive rank whose points over the Eisenstein integers correspond to solutions.
This is different from the infinite family for $n=12$ over the integers identified in 2008 by Choudhry and Wr\'oblewski \cite{CW08}.
We establish the following theorem.

\begin{thm}\label{thmE12}
There exist infinitely many primitive, ideal solutions of size $12$ of the Prouhet--Tarry--Escott problem over the Eisenstein integers, where $A$ and $B$ are each symmetric with respect to multiplication by the sixth roots of unity.
\end{thm}

This article is organized in the following way.
Section~\ref{secInteger9} provides an overview of the algorithm developed in \cite{CMSV24} for searching for symmetric ideal PTE solutions over the integers, and details the new developments at $n=9$.
Section~\ref{secGaussian} describes the new searches over the Gaussian integers at $n=12$ and $16$, assuming four-fold symmetry.
Section~\ref{secEisenstein} summarizes new searches over the Eisenstein integers, at $n=9$ with three-fold symmetry, and at $n=12$, $18$, and $24$ with six-fold symmetry.
The $75$ new primitive solutions at $n=9$ found by this method, as well as the $10$ solutions at $n=12$, are exhibited in Appendix~\ref{apdxMenagerie}\@.
Section~\ref{secInfiniteE} develops a new infinite class of primitive, ideal, six-fold symmetric solutions to the PTE problem over the Eisenstein integers with size $n=12$.
Section~\ref{secFuture} concludes with some potential avenues for future research.

\section{Proof of Theorem~\ref{thm9Z10k}: Ideal symmetric solutions of size $9$ over $\mathbb{Z}$}\label{secInteger9}

We briefly review the methods developed in \cite{BLP03} and \cite{CMSV24} for searching for ideal PTE solutions.
Both methods rely on arithmetic properties of an integer $C_n$ associated with solutions of size $n$, known as the \textit{PTE constant}.
If $(A,B)$ is an ideal solution of size $n$, then it follows easily that the polynomial
\[
\prod_{k=1}^n (x-a_k) - \prod_{k=1}^n (x-b_k)
\]
has degree $0$.
Denote its value by the integer $C_n(A,B)$.
The PTE constant $C_n$ is defined as the gcd of the values $C_n(A,B)$ over all ideal PTE solutions $(A,B)$ of size $n$.
Information on $C_n$ is very helpful in searches.
We outline it briefly here for the case when $n$ is odd, a similar strategy is used when $n$ is even.

Suppose $n$ is odd and $p_1$ is a prime dividing $C_n$.
Then
\begin{equation}\label{eqnPoly}
\prod_{k=1}^n (x-a_k) = \prod_{k=1}^n (x-b_k)
\end{equation}
in $\mathbb{F}_{p_1}[x]$, and since this ring is a UFD, it follows at once that $A\equiv B$ mod $p_1$ as multisets.
If we assume further that $(A,B)$ is a symmetric solution, so that $B=-A$, then $A\equiv -A$ mod $p_1$, and since $n$ is odd, it follows that $p\mid a$ for some $a\in A$.
Thus, when searching for symmetric ideal solutions, we can restrict to multiples of $p_1$ when choosing the first element, $a_1$.
A similar strategy extends to later selections.
Suppose $p_2\neq p_1$ and $p_2\mid C_n$.
Using the definition of $C_n$ and \eqref{eqnPoly} with $x=a_2$, it follows that if $p_2\nmid a_1$ then $p_2\mid (a_1-a_2)$ for some element $a_2$ of $A$.
Thus, in most cases one may deflate the pool of choices for $a_2$ by a factor of approximately $p_2$.
One then turns back to $p_1$ for the next choice $a_3$, and continues alternating between $p_1$ and $p_2$ for arithmetic restrictions on selecting the $a_k$.

In \cite{BLP03}, polynomial interpolation was employed after choosing $(n+1)/2$ values in $A$.
These choices determined a unique polynomial with degree $(n-1)/2$ whose roots, together with the values already selected $a_1$, \ldots, $a_{(n+1)/2}$, satisfy the required moment conditions for the symmetric PTE problem.
If this polynomial has all integer roots, then this multiset $A$, together with $-A$, is a solution for the ideal symmetric case.
In \cite{CMSV24}, the first $(n+3)/2$ elements of $A$ are selected using the initial strategy, and then a particular fixed polynomial $F_n$ is evaluated at certain odd moments of these numbers.
(Various local tests using other required divisors of $C_n$ were also employed to cut the search space significantly, we do not describe those here.)
If the selections $a_1$, \ldots, $a_{(n+3)/2}$ form a subset of an ideal symmetric PTE solution of size $n$, then this polynomial evaluates to $0$.
This is an extremely restrictive test that eliminates most candidates quickly, without any need for computing the roots of a polynomial.
For selections that pass this test, a Gr\"obner basis calculation determines if a solution exists and completes the calculation.
For details on the polynomial $F_n$ and its construction, see \cite{CMSV24}.

Substantial information is known regarding divisors of $C_n$.
In 1975, Kleiman  \cite{Kleiman} proved that $(n-1)!\mid C_n$, and in 1990 Rees and Smyth \cite{RS90} expanded on this significantly.
Borwein et al.\ \cite{BLP03} noted that one may often deduce additional arithmetic properties if one restricts to required divisors of the PTE constant in symmetric ideal solutions, rather than all ideal solutions.
We denote this PTE constant for symmetric ideal solutions by $C_n'$.
The paper \cite{CMSV24} includes a table of divisors that are known to be required for $C_n$ and for $C_n'$, for each $n\leq 20$.
We add one update here: Bera and Nair \cite{BN24} recently proved that $2^9\mid C_{10}$ and $2^{12}\mid C_{12}$. 

We are concerned here only with the case $n=9$, and here it is known that $2^9\cdot3^3\cdot5^2\cdot7^2\cdot11\cdot13\mid C_9$, and no additional requirements are known for $C_9'$.
Borwein et al.\ used $p_1=13$ and $p_2=11$ in their algorithm, and with this they determined that there are no new primitive ideal symmetric solutions of this size with height at most $2000$.
In \cite{CMSV24}, the PTE problem was also investigated in the setting of finite fields, and families of ideal symmetric solutions in local settings were determined.
These obstruct particular primes from appearing as divisors of $C_n$ or $C_n'$.
In some cases, all of the local obstructions for a prime $p$ were identified, and this information was leveraged into an improvement in the algorithm.
For example, it was shown there that if $(A,-A)$ is a symmetric ideal solution of size $9$ for the PTE problem over the integers, then either $19\mid C_n(A,-A)$, or there is a constant $r\in\mathbb{F}_{19}^\times$ such that one of the following congruences holds:
\begin{equation}\label{eqnLocal19}
\begin{split}
A &\equiv r\{1,4,5,6,7,9,11,16,17\} \bmod19,\\
A &\equiv r\{1,9,9,11,11,13,13,14,14\} \bmod 19.
\end{split}
\end{equation}
In addition, either $23\mid C_n(A,-A)$, or there exists $r\in\mathbb{F}_{23}^\times$ such that
\begin{equation}\label{eqnLocal23}
A \equiv r\{1,1,1,15,19,21,21,22,23,25,25\} \bmod 23.
\end{equation}
In that paper, the search for ideal symmetric solutions of size $9$ consists of two phases.
First, determine if there exists a multiset $A$ satisfying one of these three congruence conditions.
Second, use the enumeration strategy described earlier, but with $p_1=23$ and $p_2=19$.
This allowed searching up to height $7000$. 

We find however that we can search to a larger height by using different parameters, while decreasing the total work.
 A short calculation establishes that are exactly three nontrivial symmetric ideal solutions of size $9$ for the PTE problem over $\mathbb{F}_{29}$, up to constant multiples:
\begin{equation}\label{eqnLocal29}
\begin{gathered}
\{1,1,1,4,7,14,19,20,20\},\\
\{1,1,3,7,11,15,16,16,17\},\\
\{1,1,10,13,15,25,26,27,27\}.
\end{gathered}
\end{equation}
If we use $p_1=29$ and $p_2=23$, instead of $p_1=23$ and $p_2=19$, then we would need to enumerate far fewer polynomials relative to the height $H$, at a cost of checking three local solutions mod $29$, rather than two mod $19$.
The latter trade may even be beneficial by itself, since checking a local solution is easier with a larger prime.
We can quantify this by estimating the total number of polynomials in each case.
From \cite{CMSV24}, the number of sextuples considered by the algorithm when constructing multisets $A$ with height at most $H$, assuming that $p_1$ and $p_2$ are divisors of $C_9(A,-A)$, is approximately $2^5 H^6/p_1^3 p_2^3$.
In addition, the number of tuples constructed to check if any solutions exist that are congruent mod $p_i$ to a particular multiset $A_0$ is about $\sigma(A_0) 2^5 H^6/p_i^5$, where $\sigma(A_0)$ is a deflation factor that accounts for symmetries that may be exploited due to repeated elements in $A_0$.
For the three solutions mod $29$ in \eqref{eqnLocal29}, this factor is $1/12$, $1/4$, and $1/4$ respectively; for the lone solution \eqref{eqnLocal23} mod $23$ it is $1/12$, and for the two solutions mod $19$ in \eqref{eqnLocal19} the respective values are $1$ and $1/8$.
Using this, we estimate that the total number of sextuples constructed for checking if any ideal symmetric solutions in the PTE problem with size $n=9$ exist up to height $10000$, using $p_1=29$ and $p_2=23$, is about $16.7\%$ smaller than the number that were constructed in the check to height $7000$ when using $p_1=23$ and $p_2=19$.
If we had checked to height $10000$ using the smaller pair of primes, the cost would have been about $8.5$ times greater than the effort at $7000$.

This brief analysis ignores reductions in the search space due to the various local checks implemented in \cite{CMSV24}, but it is likely that these will affect the two scenarios similarly, so their effect would simply cancel in the ratios we compute.
Thus, we should be able to check to this substantially larger height with significantly less computation.

We used the new strategy to complete a check to height $10000$, and found that no new primitive symmetric ideal solutions of size $9$ over the integers exist to this height.
Other details of the algorithm remained as in \cite{CMSV24}.
In particular, we used the primes $q_1=13$, $q_2=11$, and $r=31$ for local checks, just as in the prior paper.
We refer the reader there for details on these parameters and their use in the algorithm.

We find that the two solutions of Letac \eqref{eqnPTEKnown9} are the only ones with height at most $10000$.
This completes the proof of Theorem~\ref{thm9Z10k}.
\qed

\section{Symmetric searches over the Gaussian integers}\label{secGaussian}

The algorithms developed in \cite{CMSV24} were employed to search for symmetric ideal solutions of sizes $\leq16$ in the PTE problem over the Gaussian integers $\mathbb{Z}[i]$.
These methods proceeded in a manner similar to the one described in Section~\ref{secInteger9}, using required prime divisors that were deduced for the analogous PTE constant $C_n'(\mathbb{Z}[i])$, corresponding to symmetric solutions over the Gaussian integers.
These searches assumed the same symmetry we employed for the integer case, namely that $A=-A$ and $B=-B$ for the case when $n$ is even.
We describe new searches here that take advantage of additional symmetry that is available in $\mathbb{Z}[i]$, owing to the presence of additional units in this ring.
Here, as well as in Section~\ref{secEisenstein}, we use the norm in place of the absolute value to gauge the size of elements.

\subsection{Size 12}\label{subsecGauss12Alg}
\begin{figure}[tb]
\caption{An ideal PTE solution of size $n=12$ over the Gaussian integers.}\label{figGauss12}
\includegraphics[width=1.5in]{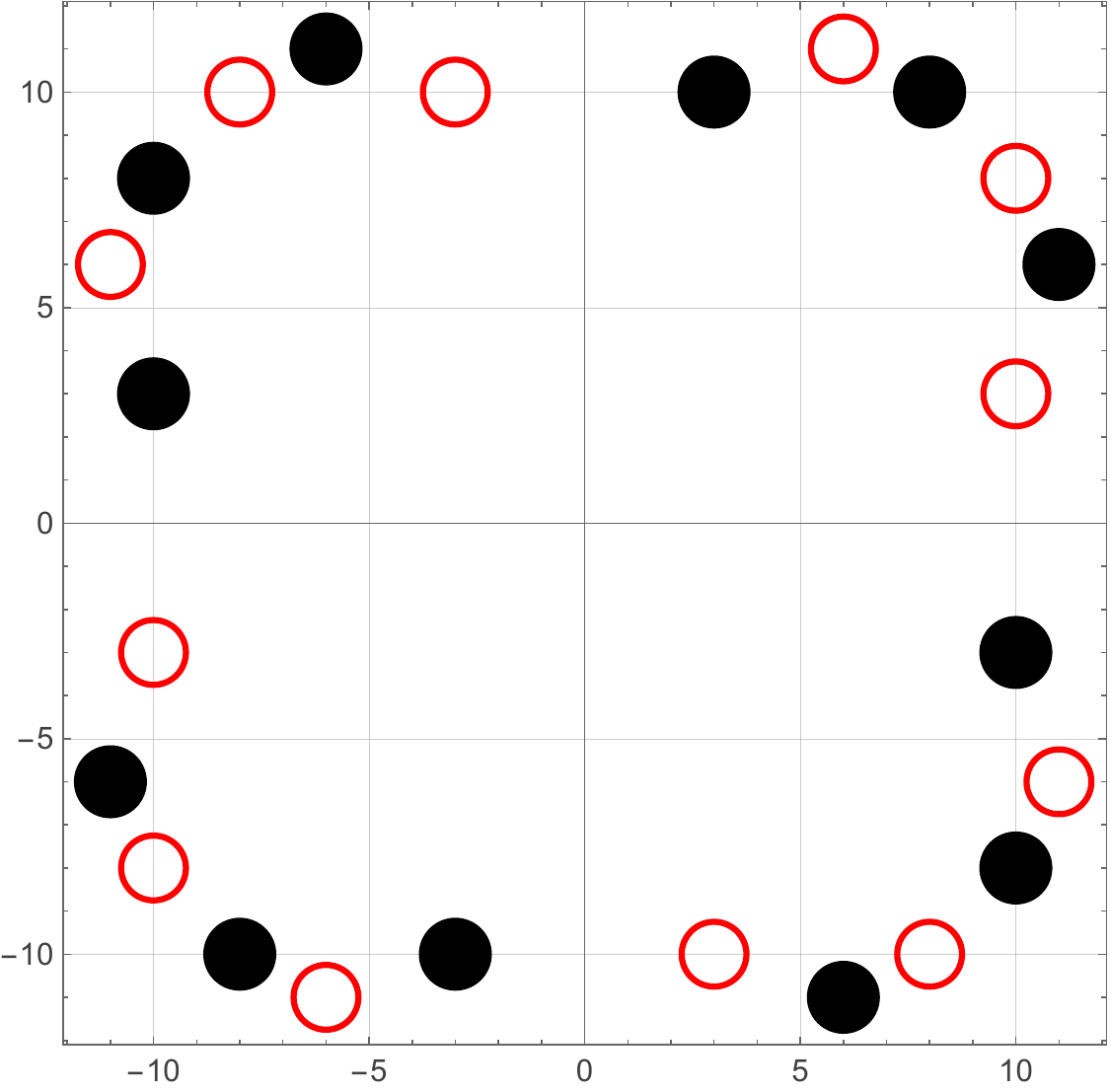}
\end{figure}

One primitive ideal solution over the Gaussian integers was discovered with $n=12$ in \cite{CMSV24}, in a search over elements of norm at most $500$.
While that search required only that $A=-A$ and $B=-B$, in this solution these two sets were each invariant under multiplication by any unit in $\mathbb{Z}[i]$:
\begin{equation}\label{eqnGauss12}
A = \bigcup_{k=0}^3 i^k\{3 + 10i,11 + 6i,8 + 10i\}, \quad B = \overline{A}.
\end{equation}
This solution is depicted in Figure~\ref{figGauss12}.
Here and throughout, solid black disks denote elements of one set, and outlined red circles represent those of the other.

This suggests searching for additional ideal solutions which conform to this symmetry.
Certainly, if $A$ has the form
\[
A = \bigcup_{k=0}^3 i^k\{\alpha_1, \alpha_2, \alpha_3\},
\]
then
\[
\sum_{\alpha\in A} \alpha^k =
\begin{cases}
0, & \textrm{if $4\nmid k$},\\
4(\alpha_1^k + \alpha_2^k + \alpha_3^k), & \textrm{if $4\mid k$}.
\end{cases}
\]
Thus, determining an ideal solution with $n=12$ with this four-fold symmetry reduces to finding disjoint triples of Gaussian integers $(\alpha_1, \alpha_2, \alpha_3)$ and $(\beta_1,\beta_2,\beta_3)$ where
\begin{equation}\label{eqnGaussian12}
\begin{split}
\alpha_1^4 + \alpha_2^4 + \alpha_3^4 &= \beta_1^4 + \beta_2^4 + \beta_3^4,\\
\alpha_1^8 + \alpha_2^8 + \alpha_3^8 &= \beta_1^8 + \beta_2^8 + \beta_3^8.
\end{split}
\end{equation}
In the same way, such a symmetric solution with $n=16$ amounts to finding disjoint quadruples $(\alpha_1, \alpha_2, \alpha_3, \alpha_4)$ and $(\beta_1,\beta_2,\beta_3,\beta_4)$ with the same sum of $4$th, $8$th, and $12$th powers.
We use this observation to guide new searches at these sizes.

Consider first the case $n=12$.
The number of Gaussian integers $x+iy$ with norm $x^2+y^2\leq N$, and which are not related to one another by simple unit multiplication, is approximately $\pi N/4$, so a naive algorithm that simply enumerated all triples $(\alpha_1,\alpha_2,\alpha_3)$ and $(\beta_1,\beta_2,\beta_3)$ would require $O(N^6)$ time.
However, a meet-in-the-middle approach would greatly reduce the time requirement by storing intermediate results.
For example, one could find all the solutions  by enumerating the fourth and eighth moments of Gaussian triples $(\alpha_1,\alpha_2,\alpha_3)$ with norm at most $N$, taking care to keep only one representative with respect to multiplication by units, and then checking for collisions.
This would require $O(N^3)$ time, and $O(N^3\log N)$ space.
Such a scheme would quickly be limited by space constraints, but we can do better by adopting a hashing strategy, and reduce the space requirement to $O(N^2\log N)$.

For a Gaussian integer $\alpha$, we can represent $\alpha^4$ and $\alpha^8$ by the vector
\[
\mathbf{\kappa}(\alpha) = (\Re(\alpha^4),\Im(\alpha^4),\Re(\alpha^8),\Im(\alpha^8))\in\mathbb{Z}^4.
\]
Given a prime $q$ and a vector $\mathbf{c}=(c_1,c_2,c_3,c_4)\in\mathbb{F}_q^\times$, let $h_{\mathbf{c},q} : \mathbb{Z}^4\to\mathbb{F}_q$ denote the linear hash function 
\begin{equation}\label{eqnHash12}
h_{\mathbf{c},q}(\alpha) = \mathbf{c} \cdot \mathbf{\kappa}(\alpha) \bmod q.
\end{equation}
Let $\alpha_1$, \ldots, $\alpha_M$ denote the Gaussian integers with norm at most $N$, taking just one representative with respect to multiplication by units.
The first step in the new search algorithm is computing
\[
h_{\mathbf{c}_0, q_0}(\alpha_j) + h_{\mathbf{c}_0,q_0}(\alpha_k) \bmod q_0
\]
for each $j<k$, for particular choices of $q_0$ and $\mathbf{c}_0$, and inserting the pair $(j,k)$ into a bin indexed by this value in table of size $q_0$.
Here, $q_0$ is selected in accordance with our memory budget for the calculation.
We then sort the pairs in each bin, using the second coordinate as the key.
After this, for each target residue $t\in[0,q_0)$, we perform the following actions.
\begin{enumerate}[label=(\alph*)]
\item\label{stepHash12}
For each $\ell\in(1,M)$, we compute another hash for each pair $(j,k)$ in the bin containing $t-h_{\mathbf{c_0}, q_0}(\alpha_\ell) \bmod q_0$ with $k<\ell$.
This hash consists of two $32$-bit words,
\begin{gather*}
h_{\mathbf{c}_1,q_1}(\alpha_j) + h_{\mathbf{c}_1,q_1}(\alpha_k) + h_{\mathbf{c}_1,q_1}(\alpha_\ell),\\
h_{\mathbf{c}_2,q_2}(\alpha_j) + h_{\mathbf{c}_2,q_2}(\alpha_k) + h_{\mathbf{c}_2,q_2}(\alpha_\ell),
\end{gather*}
whose values are juxtaposed into a single $64$-bit word.
Here $q_1$ and $q_2$ are fixed distinct primes less than $2^{32}$, and each $\mathbf{c}_i$ is a fixed vector in $(\mathbb{F}_{q_i}^\times)^4$.
\item
Sort this list of $64$-bit words.
\item 
If any values are repeated, then step~\ref{stepHash12} is repeated, except this time the values $(j,k,\ell)$ are retained along with the hash value, but only for the values that repeat.
\item
For each triple $(j_1,k_1,\ell_1)$ and $(j_2,k_2,\ell_2)$ whose hashed values matched, the corresponding Gaussian integer triples $(\alpha_{j_1},\alpha_{k_1},\alpha_{\ell_1})$ and $(\alpha_{j_2},\alpha_{k_2},\alpha_{\ell_2})$ are checked using exact arithmetic to test if they satisfy \eqref{eqnGaussian12}, and then if they are primitive.
We output successful pairs of triples.
\end{enumerate}

Omitting the indices $(j,k,\ell)$ in step~\ref{stepHash12} allows for more efficient memory usage in the most common case, when no collisions arise during a check for a particular value $t$.
Also, the procedure for each fixed value of $t$ is independent of any other value, so this presents a natural opportunity for parallelizing the code: in order to run the program simultaneously across $\rho$ cores, we assign each core all of the $t$ values that are congruent to a fixed residue mod $\rho$.

We choose the table size $q_0$ to be the smallest prime larger than $\eta M$, for a parameter $\eta$ that we can use to tune the memory requirement.
The first table, which stores pairs of indices $(j,k)$ according to the hash function $h_{\mathbf{c}_0,q_0}$, holds a total of $\binom{M}{2}$ entries $(j,k)$, so in general it requires $O(M^2 \log M)$ memory.
The second table, which stores hashed triples matching a particular target $t$, has average size $M^3/6q_0\approx M^2/6\eta$, and each entry requires $8$ bytes, so we expect $4M^2/3\eta$ bytes for this table.
If we run $C$ parallel instances of this search on independent cores of the same processor, each with a different set of $t$ values to process, then the memory requirement is $4CM^2/3\eta$, since each core must maintain its own table.
Increasing $\eta$ thus allows us to decrease the total memory requirement, at the cost of increasing the number of targets to process, 

We used $N=150000$, where $M=117808$, and $\eta=64$, so $q_0=7539731$, and ran $C=24$ instances simultaneously on each of three processors.
This kept the memory usage manageable, and allowed us to check for all ideal PTE solutions with this four-fold symmetry over Gaussian integers with norm at most $N$.
We found that no such primitive solutions exist besides \eqref{eqnGauss12}.
The total computation time was $202$ processor-hours, so $202$ core-days.

We record the remaining parameters used in this search:
\begin{equation}\label{eqnGauss12Params}
\begin{split}
q_0&=7539731, \; q_1=4294967291, \; q_2=4294967279,\\
\mathbf{c}_0&=(4129088, 4403417, 1053451, 6360164),\\
\mathbf{c}_1&=(1,\;2654435761,\;2246822519,\;3266489917),\\
\mathbf{c}_2&=(668265263,\;374761393,\;1274126177,\;1431374977).
\end{split}
\end{equation}

\subsection{Size 16}\label{subsecGauss16Alg}
In \cite{CMSV24}, it was shown that no ideal solutions over the Gaussian integers with size $16$ having norm at most $250$ exist, assuming only the symmetry $A=-A$ and $B=-B$.
We can search a wider space if we assume the same four-fold symmetry used in the $n=12$ search.
We now seek disjoint quadruples of Gaussian integers $(\alpha_1, \alpha_2, \alpha_3, \alpha_4)$ and $(\beta_1,\beta_2,\beta_3, \beta_4)$ satisfying
\begin{equation}\label{eqnGaussian16}
\sum_{j=1}^4 \alpha_j^{4k} = \sum_{j=1}^4 \beta_j^{4k}, \quad k=1,\,2,\,3.
\end{equation}
We define hash functions $h_{\mathbf{c},q}$ just as in \eqref{eqnHash12}, changing $\kappa(\alpha)$ and $\mathbf{c}$ to be six-dimensional, and create a table of pairs $(j,k)$ as before, except this time we make two versions of this table: $T_1$, sorted by the first index $j$, and $T_2$, sorted by the second index $k$.

Suppose we now wish to find all tuples $(\alpha_j, \alpha_k, \alpha_\ell, \alpha_m)$ for which
\begin{equation}\label{eqnHash16}
h_{\mathbf{c}_0, q_0}(\alpha_j) + h_{\mathbf{c}_0,q_0}(\alpha_k) +
h_{\mathbf{c}_0, q_0}(\alpha_\ell) + h_{\mathbf{c}_0,q_0}(\alpha_m) = t \bmod q_0,
\end{equation}
for some fixed target $t$.
If the first pair $(j,k)$ sums to $u$ under the hash function, then the second pair $(\ell,m)$ must sum to $t-u\bmod q_0$.
We therefore loop over all $u\in[0,q)$, and then every pair $(j,k)$ in bin $u$ of table $T_2$, and every pair $(\ell,m)$ in bin $t-u\bmod q_0$ of table $T_1$, and keep all quadruples where $k<\ell$.
This produces all $j<k<\ell<m$ which satisfy \eqref{eqnHash16}.
Each of these is hashed using suitably amended functions $h_{\mathbf{c}_1,q_1}$ and $h_{\mathbf{c}_2,q_2}$ into a table of $64$-bit values, which is sorted and checked for duplicates as before.
If any occur, then we reprocess the target $t$ and keep the indices $(j,k,\ell,m)$ only on these duplicate values, and then check if these indices indeed satisfy \eqref{eqnGaussian16}.
The method thus requires $O(N^4)$ time and $O(N^2\log N)$ space. 

Just as with $n=12$, we can check different targets $t$ independently, so we assign different target ranges across multiple processors, again using $C=24$ cores per processor.
Using the norm bound $N=12000$ produces $M=9418$ Gaussian integer representatives, and so $\binom{M}{2}=44344653$ pairs for the tables $T_1$ and $T_2$.
If we want $\phi$ pairs per bin on average, then we should choose $q_0\approx\binom{M}{2}/\phi$, so using $\phi=16$ we pick $q_0=2771563$.
The primes $q_1$ and $q_2$ are the same as those used in the $n=12$ search, and the constants employed in the hash functions are now
\begin{align*}
\mathbf{c}_0 &= (2507014, 969062, 2250229, 935662, 342370, 889898),\\
\mathbf{c}_1 &= (1, 2654435761, 2246822519, 3266489917, 668265263, 374761393),\\
\mathbf{c}_2 &= (1274126177, 1431374977, 42595009, 3267000013, 2654435789, 805459861).
\end{align*}

We completed this search, and no solutions arose, so no PTE solutions with four-fold symmetry of size $n=16$ exist over the Gaussian integers with norm at most $12000$.
The computation time here was $235$ core-days.

\section{Symmetric searches over the Eisenstein integers}\label{secEisenstein}

\begin{figure}[tb]
\caption{An ideal PTE solution of size $n=9$ over the Eisenstein integers, where $A=-A$ and $B=-B$.}\label{figEis9prior}
\includegraphics[width=1.5in]{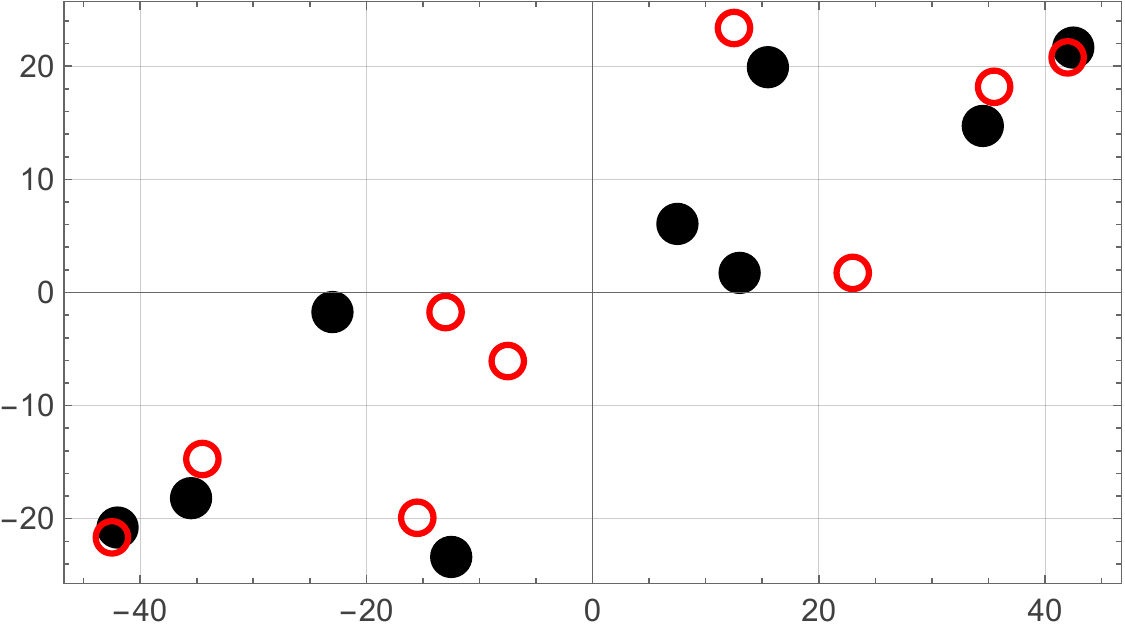}
\end{figure}

Let $\zeta_6$ denote the primitive sixth root of unity $e^{\pi i/3}$, and for convenience let $\omega$ denote the primitive third root of unity $e^{2\pi i/3}$.
In \cite{CMSV24}, the authors searched for ideal PTE solutions over the Eisenstein integers $\mathbb{Z}[\omega]$ of sizes $9\leq n\leq 15$, assuming the original sign symmetry, where $B=-A$ on odd sizes, and $A=-A$, $B=-B$ on even ones.
One solution was found at size $n=9$,
\begin{equation*}\label{eqnEI9a}
\begin{split}
A &= \{-27\omega-26, -24\omega-54, -21\omega-46, -2\omega-24,\\
&\qquad 2\omega+14, 7\omega+11, 17\omega+43, 23\omega+27, 25\omega+55\},
\;\;
B = -A,
\end{split}
\end{equation*}
which is displayed in Figure~\ref{figEis9prior}.
In addition, two were found at $n=12$,
\begin{equation}\label{eqnEI12ab}
\begin{gathered}
A = \bigcup_{j=0}^5 \zeta_6^j \{3, 2\omega+9\},\;B = \bigcup_{j=0}^5 \zeta_6^j \{2\omega+11, 7\omega+11\},\\
A = \bigcup_{j=0}^5 \zeta_6^j \{9(1+2\omega), 22\omega\},\;B = \bigcup_{j=0}^5 \zeta_6^j \{23(1+2\omega), 40\omega\}.
\end{gathered}
\end{equation}
These configurations are displayed in Table~\ref{tblE9} of Appendix~\ref{apdxMenagerie}, in the plots labeled~2 and~5 respectively.
The first of these was found using only the restriction that $A=-A$ and $B=-B$, but in fact exhibits six-fold symmetry, using all of the Eisenstein units.
The second was found using a separate search that assumed six-fold symmetry, but did not implement a meet-in-the-middle approach.
We report on new searches here that use this strategy, and incorporate different symmetries, at sizes $9$, $12$, $18$, and $24$.

\subsection{Size 9}\label{subsecEisenstein9Alg}

For this size, three-fold symmetry using the third roots of unity is much more natural than the sign symmetry employed in \cite{CMSV24}.
Using this new approach, we need disjoint triples of Eisenstein integers $(\alpha_1, \alpha_2, \alpha_3)$ and $(\beta_1,\beta_2,\beta_3)$ satisfying
\begin{equation*}\label{eqnEisenstein9}
\begin{split}
\alpha_1^3 + \alpha_2^3 + \alpha_3^3 &= \beta_1^3 + \beta_2^3 + \beta_3^3,\\
\alpha_1^6 + \alpha_2^6 + \alpha_3^6 &= \beta_1^6 + \beta_2^6 + \beta_3^6.
\end{split}
\end{equation*}
For an Eisenstein integer $\alpha=x+y\omega$, let $\pi_1(\alpha)=x$ and $\pi_\omega(\alpha)=y$ denote its two components.
We represent the pair $\alpha^3$ and $\alpha^6$ by the vector
\[
\mathbf{\lambda}(\alpha) = (\pi_1(\alpha^3),\pi_\omega(\alpha^3),\pi_1(\alpha^6),\pi_\omega(\alpha^6))\in\mathbb{Z}^4,
\]
and then we define a family of linear hash functions in the same way, for a prime $q$ and a constant vector $\mathbf{c}\in\mathbb{Z}^4$:
\begin{equation*}\label{eqnHash9}
h_{\mathbf{c},q}(\alpha) = \mathbf{c} \cdot \mathbf{\lambda}(\alpha) \bmod q.
\end{equation*}
We then follow the same procedure as the algorithm for Gaussian integers described in Section~\ref{subsecGauss12Alg}, setting the norm bound $N=10^5$.
Now the number of Eisenstein representatives $M$ for a given $N$ is approximately $2\pi N/3\sqrt{3}$, and at $N=10^5$ the precise number is $M=120932$.
We set the hash table memory factor $\eta=48$, which produces $q_0=5804737$, and we use
\[
\mathbf{c}_0 = (1536883, 1243371, 1841497, 3670680).
\]
The values of $q_1$, $q_2$, $\mathbf{c}_1$ and $\mathbf{c}_1$ are the same as in \eqref{eqnGauss12Params}.
The total computation time was approximately $228$ core-days.

This strategy was quite productive, yielding $252$ different primitive solutions.
Many of these were the same up to negation or complex conjugation, and pruning this collection to keep just one representative up to these actions produced a final list of $75$ new solutions at $n=9$.
All $75$ solutions are displayed in Table~\ref{tblE9} in Appendix~\ref{apdxMenagerie}\@.

\subsection{Size 12}\label{subsecEisenstein12Alg}
The two solutions \eqref{eqnEI12ab} suggest searching for more solutions with six-fold symmetry.
We therefore seek disjoint pairs of Eisenstein integers $(\alpha_1,\alpha_2)$ and $(\beta_1,\beta_2)$ where
\begin{equation*}\label{eqnEisenstein12}
\alpha_1^6 + \alpha_2^6 = \beta_1^6 + \beta_2^6.
\end{equation*}
We record the sixth power of an Eisenstein integer $\alpha$ with the pair
\[
\lambda(\alpha)=(\pi_1(\alpha^6),\pi_\omega(\alpha^6))\in\mathbb{Z}^2,
\]
and pursue a meet-in-the-middle strategy based on these pairs.
This is much simpler, compared to the requirements of the other problems for Gaussian and Eisenstein integers considered here, as we can compare these pairs directly, and do not need the additional work needed to match sums over triples or quadruples.

Suppose we aim to check for all solutions with norm at most $N$.
There are $M\approx\pi N/3\sqrt{3}$ equivalence classes of Eisenstein integers under the action of multiplication by sixth roots of unity.
Denote these values by $\alpha_1$, \ldots, $\alpha_M$.
A table of values of the form $(j, k,\lambda(\alpha_j)+\lambda(\alpha_k))$ requires $O(N^2\log N)$ space, and then a meet-in-the-middle strategy to search for matching Eisenstein integers $\beta$ requires $O(N^2)$ time.
Given this design, the memory requirement is apt to be much more critical, if we were to store the entire table in memory, as is the case for the other searches over the Gaussian or Eisenstein integers described here. 
We therefore pursue a different strategy, and keep the large table in external storage, using a fast NVMe solid-state drive, organized into components that can be brought into main memory independently.
With $\tau$ components, we reduce the memory requirement by a factor of $\tau$.

Each component of $\lambda(\alpha_j)+\lambda(\alpha_k)$ is hashed using a SplitMix64 function \cite{SLF14}, which produces a more uniform distribution of values across $64$-bit words, and then these are combined into a single $64$-bit hashed value. 
Each value needs to be stored together with the pairs $(j,k)$ as a record of its source.
These records are split into $\tau=2^r$ tables, using the values of the first $r$ bits of the hashed value to determine the destination.
After this, we search for matches against each of these saved components of the table independently.
For each table in turn, we read it into memory, sort it according to the hashed values it contains, and then check for repeated values.
For each repeat that occurs, we use the attached indices $(j_1,k_1)$ and $(j_2,k_2)$ to check if indeed $\alpha_{j_1}^6 + \alpha_{k_1}^6 = \alpha_{j_2}^6 + \alpha_{k_2}^6$, and if so, whether this solution is primitive.
 
We set $N=10^6$ for the norm bound, where $M=604593$, and set $r=7$, so this partitions the table into $128$ components.
The total computation time was about $72$ minutes, and the storage requirement was about $1.2$ TB\@.
This search found $15$ primitive solutions, which reduced to $10$ after removing repeats due to complex conjugation.
These are displayed in Table~\ref{tblE12} in Appendix~\ref{apdxMenagerie}\@.
Two of these are the solutions \eqref{eqnEI12ab}, which appear respectively at positions~2 and~5 in this table.

\subsection{Size 18}\label{subsecEisenstein18Alg}
We assume six-fold symmetry using all of the sixth roots of unity, so we seek disjoint triples of Eisenstein integers $(\alpha_1,\alpha_2,\alpha_3)$ and $(\beta_1,\beta_2,\beta_3)$ with
\begin{equation*}\label{eqnEisenstein18}
\begin{split}
\alpha_1^6 + \alpha_2^6 + \alpha_3^6 &= \beta_1^6 + \beta_2^6 + \beta_3^6,\\
\alpha_1^{12} + \alpha_2^{12} + \alpha_3^{12} &= \beta_1^{12} + \beta_2^{12} + \beta_3^{12}.
\end{split}
\end{equation*}
We can therefore use the method developed for $n=9$ with only minor changes.
We use $N=200000$, where $M=120925$, and $\eta=48$, which produces $q_0=5804413$.
We use $\mathbf{c}_0=(230588, 1094247, 3562966, 4764026)$, leave $q_1$, $q_2$, $\mathbf{c}_1$ and $\mathbf{c}_2$ unchanged, and again run simultaneously on $C=24$ cores per processor.
The total computation time was approximately $218$ core-days.
This computation verified that no ideal PTE solutions with this symmetry, size $n=18$, and norm at most $200000$ exist over the Eisenstein integers.

\subsection{Size 24}\label{subsecEisenstein24Alg}
Again assuming symmetry under the action of multiplication by the sixth roots of unity, we seek disjoint quadruples of Eisenstein integers $(\alpha_1,\alpha_2,\alpha_3,\alpha_4)$ and $(\beta_1,\beta_2,\beta_3,\beta_4)$ with
\begin{equation*}\label{eqnEisenstein24}
\sum_{j=1}^4 \alpha_j^{6k} = \sum_{j=1}^4 \beta_j^{6k}, \quad k=1,\,2,\,3.
\end{equation*}
We adapt the method developed for the size $n=16$ search over the Gaussian integers to this problem in a straightforward manner.
One complication here is the large size of the $18$th powers, these were stored using a $256$-bit integer type available in the Boost library for C++ \cite{Boost}. 
We take $N=15000$, where $M=9068$, $\phi=8$, $q_0=5138747$, and
\[
\mathbf{c}_0 = (2613821, 4658524, 3727414, 5136405, 3575840, 1439432).
\]
The values of $q_1$, $q_2$, $\mathbf{c}_1$ and $\mathbf{c}_2$ were again unchanged, and we maintained $C=24$.
This required $212$ core days, and our computation verified that no ideal PTE solutions with this six-fold symmetry exist with size $n=24$ and norm at most $15000$ over the Eisenstein integers.

\section{Proof of Theorem~\ref{thmE12}: An infinite family of size $12$ over the Eisenstein integers}\label{secInfiniteE}

We wish to find solutions to
\begin{equation}\label{eqnSumPairSixthPowers}
w^6 + x^6 = y^6 + z^6
\end{equation}
with $w$, $x$, $y$, $z\in\mathbb{Z}[\omega]$.
Let $\delta = i\sqrt{3}=1+2\omega$.
Set
\[
\Phi(U,V) = U^3 + 3UV^2 = U(U+\delta V)(U-\delta V),
\]
and
\begin{equation}\label{eqnUpVp}
U' = \frac{-U+\delta V}{2}, \quad V' = \frac{V-\delta U}{2},
\end{equation}
so that
\[
U' + \delta V' = U + \delta  V, \quad
U' - \delta V' = -2U,
\]
and thus
\begin{equation}\label{eqnPhiPhip}
\Phi(U,V) = \Phi(U',V').
\end{equation}
The cubic form $\Phi(U,V)$ is thus an eigenform for the linear transformation \eqref{eqnUpVp}, using the terminology employed by Choudhry \cite{Choudhry04}, who applied maps with this property to study a number of Diophantine equations of the form $f(w,x)=f(y,z)$.
Since $\Phi(a^2-b^2, ab)=a^6-b^6$, we have that if \eqref{eqnUpVp} holds, then from \eqref{eqnPhiPhip} we obtain
\[
w^6 + x^6 = y^6 + z^6.
\]
Thus, it suffices to find $w$, $x$, $y$, $z\in\mathbb{Z}[\omega]$ where \eqref{eqnUpVp} holds under these substitutions.
Equivalently, we need simultaneous solutions to the two equations
\begin{equation*}\label{eqnQuadratics}
\begin{split}
w^2 - y^2 + 2x^2 - 2z^2 - \delta w y &= 0,\\
\delta(w^2-y^2) + 2xz - wy &= 0.
\end{split}
\end{equation*}
Denote these two quadratics by $Q_1$ and $Q_2$.
A quadric intersection such as this is a standard model for a genus one curve, and, following \cite{CFS10}, we may compute its invariants $c_4(Q_1,Q_2)$ and $c_6(Q_1,Q_2)$ by using the following procedure.
Let $M_1$ and $M_2$ denote the matrices corresponding to the quadratics $Q_1$ and $Q_2$, so
\[
M_1 = \begin{bmatrix}
1 & 0 & -\delta/2 & 0\\
0 & 2 & 0 & 0\\
-\delta/2 & 0 & -1 & 0\\
0 & 0 & 0 & -2
\end{bmatrix},
\quad
M_2 = \begin{bmatrix}
\delta & 0 & -1/2 & 0\\
0 & 0 & 0 & 1\\
-1/2 & 0 & -\delta & 0\\
0 & 1 & 0 & 0
\end{bmatrix}.
\]
Let $F(t,u)=\det(t M_1 + u M_2)$, so
\[
F(t,u) = \frac{1}{4}(4t^2-u^2)(t^2+10\delta t u -11u^2).
\]
Then $c_4(Q_1,Q_2) = 2^{-4}c_4(F)$ and $c_6(Q_1,Q_2) = 2^{-6}c_6(F)$, so the discriminant $\Delta(Q_1,Q_2) = 2^{-12} \Delta(F)$.
We compute
\[
\Delta(F) = 680625 = 3^2 5^4 11^2,
\]
and the quadric intersection $(Q_1,Q_2)$ is therefore a smooth curve of genus~$1$.
It has the $\mathbb{Z}[\omega]$ rational point
\begin{equation}\label{eqnE12Example1}
(w,x,y,z) = (6+\omega, -4-7\omega, 1+6\omega, 7+4\omega),
\end{equation}
which in fact corresponds to solution~1 in Table~\ref{tblE12}, so this is an elliptic curve over $\mathbb{Q}(\omega)$.

We compute $c_4(F)=4921$ and $c_6(F)=-316781$, so a Weierstrass model for the quadric intersection $(Q_1,Q_2)$ is
\[
y^2 = x^3 - 27 c_4(Q_1,Q_2) x - 54 c_6(Q_1,Q_2) = x^3 - \frac{132867}{16}x + \frac{8553087}{32}.
\]
Replacing $x$ with $x/4$ and $y$ with $y/8$ and clearing denominators, we obtain the integral model
\[
y^2 = x^3 - 132867x + 17106174 = (x-258)(x-159)(x+417).
\]
Substituting $x \to 9x-129$ and $y \to 27y$ produces the simpler model
\begin{equation}\label{eqnECModel}
y^2 = (x-43)(x-32)(x+32).
\end{equation}
If we further substitute $x\to4x+16$ and $y\to8y+4x$, we obtain the minimal integral model
\[
y^2 + xy = x^3 + x^2 - 102x + 324.
\]
This is the elliptic curve with Cremona label 330e2 in the $L$-functions and modular forms database \cite{lmfdb}: it has rank $1$ and torsion group $(\mathbb{Z}/2\mathbb{Z})^2$ over $\mathbb{Q}$.
Its twist by $-3$ is the curve
\[
y^2 + xy + y = x^3 - x^2 - 923x - 9669,
\]
the elliptic curve with Cremona label 990j2, which has rank~$1$ over $\mathbb{Q}$, so it follows that the curve \eqref{eqnECModel} has rank~$2$ over $\mathbb{Q}(\delta)$.
Its torsion remains $(\mathbb{Z}/2\mathbb{Z})^2$ over this field, generated by the points $(\pm32,0)$.
Since $\mathbb{Z}[\omega]$ is a UFD, each projective point $(w : x : y : z)$ on the curve has a primitive representation, and a disallowed condition like $w = \zeta_6^k y$ for some $k$ (which would produce identical elements in the PTE multisets $A$ and $B$) corresponds to a hyperplane in the ambient space, which can intersect our curve in only finitely many points.
This curve thus produces infinitely many primitive solutions over the Eisenstein integers.
This completes the proof of Theorem~\ref{thmE12}.
\qed

\vskip\baselineskip
We add that half of the solutions of size $12$ exhibited in Table~\ref{tblE12} lie on this quadric intersection $(Q_1,Q_2)$: the ones indexed $1$, $2$, $4$, $7$, and $10$.
The first of these was listed in \eqref{eqnE12Example1}, the others have respective $(w,x,y,z)$ values
\begin{gather*}
(3, 4+11\omega, -2+9\omega, -7-9\omega),\\
(41+3\omega, 18-11\omega, -40-3\omega, -35-20\omega),\\
(116+\omega, 1+116\omega, -29+52\omega, -52+29\omega),\\
(306+117\omega, 128+697\omega, -257+513\omega, -437-621\omega).
\end{gather*}
Nine new solutions generated from this curve (sorted by maximum norm) are listed below.
{\small%
\begin{gather*}
(-1194-221\omega, 1390+799\omega, -221-1194\omega, -799-1390\omega),\\
(-1487+801\omega, -334+1705\omega, -630-363\omega, 587+1872\omega),\\
(-5061-2465\omega, 4611+2410\omega, -2410-4611\omega, -2465-5061\omega),\\
(-2543+4270\omega, -7428+839\omega, 5665+2325\omega, 7329-730\omega),\\
(-28937-16089\omega, 21351+21881\omega, 20726-8367\omega, 9259-18956\omega),\\
(-50151-51693\omega, 121855+24381\omega, 23782-121095\omega, 89438-55007\omega),\\
(-2629+455731\omega, -196174+96317\omega, -96317+196174\omega, 455731-2629\omega),\\
(-292209-691998\omega, -1979651+351916\omega, -23105-2666153\omega, -1576946+1384907\omega),\\
(-177804-4351433\omega, 2383465-3366506\omega, 5633191+3517602\omega, -5698849-1419229\omega).
\end{gather*}
}%
These are displayed in Table~\ref{tblE12E} of Appendix~\ref{apdxMenagerie}, using an alternative normalization for the generating terms of the sets $A$ and $B$.

We also remark that in 1974 Brudno and Kaplansky \cite{BK74} showed that an analogue of \eqref{eqnSumPairSixthPowers} for finding equal sums of three cubes of rational integers reduces to a single elliptic curve.

\section{Questions for future research}\label{secFuture}

We conclude with a few questions and potential directions for future research.
\begin{enumerate}[label=\arabic*.]
\item Is there a third ideal PTE solution of size $n=9$ over $\mathbb{Z}$, not equivalent to either of the Letac solutions~\eqref{eqnPTEKnown9}?
More generally, are there only finitely many such solutions?
\item Are there infinitely many primitive ideal solutions to the PTE problem of size $n=9$ over the Eisenstein integers?
The symmetric formulation appears promising.
If this is the case, and if the second question in the previous item is answered positively, then the solution set for the size $n=9$ problem over $\mathbb{Z}[\omega]$ would be qualitatively different from those over $\mathbb{Z}$.
\item Ideal solutions in the PTE problem over $\mathbb{Z}$ are known for sizes $n\leq10$ and for size $n=12$, but none is known for $n=11$.
Is there an ideal PTE solution of size $11$ over the integers?
This question is not considered here, but was treated in \cite{CMSV24}.
\item Is there an ideal solution with size larger than $12$ over either the Gaussian or Eisenstein integers?
Size $16$ was investigated here over $\mathbb{Z}[i]$, and sizes $18$ and $24$ over $\mathbb{Z}[\omega]$, but perhaps additional efforts can find success.
Note that in this work, we did not take advantage of required divisors in the PTE constant $C_n(\mathbb{Z}[i])$ or  $C_n(\mathbb{Z}[\omega])$, or their analogues for symmetric solutions, as we did in \cite{CMSV24}.
\end{enumerate}

\subsection*{AI Statement}

GPT-5.6 Sol was used interactively for assistance with code development for work described in Sections~\ref{secGaussian} and~\ref{secEisenstein}, with detailed and specific prompts regarding the design of the algorithm.
The model suggested the hashing strategies employed in Sections~\ref{secGaussian} and~\ref{secEisenstein}.
All code was verified and tested by the author.
GPT-5.6 Sol also assisted in Section~\ref{secInfiniteE} with establishing the infinite class of solutions at $n=12$ over the Eisenstein integers, by deriving the elliptic curve used to prove this.
AI did not assist with the work of Section~\ref{secInteger9}, nor with the writing of the manuscript.

\bibliographystyle{amsplain}

\appendix

\section{A menagerie of solutions over the Eisenstein integers}\label{apdxMenagerie}

We display the primitive, ideal, symmetric PTE solutions found in this paper, in three tables: the $75$ solutions found with three-fold symmetry using the computational strategy of Section~\ref{subsecEisenstein9Alg}, the ten found at $n=12$ with six-fold symmetry from the computations of Section~\ref{subsecEisenstein12Alg}, and nine new solutions generated using the elliptic curve of Section~\ref{secInfiniteE}.

{\tiny%
\begin{longtable}{|c|c|c|}
\caption{Symmetric PTE solutions of size $n=9$ over the Eisenstein integers.
For each solution, we display an index, a plot of the elements of $A$ and $B$ in the complex plane, and a list of three generating elements each of $A$ and $B$: multiply each element $\omega$ and $\omega^2$ for the other six in each set.}\label{tblE9}\\\hline\TS
1 & 2 & 3\\*
\includegraphics[width=\figwidth]{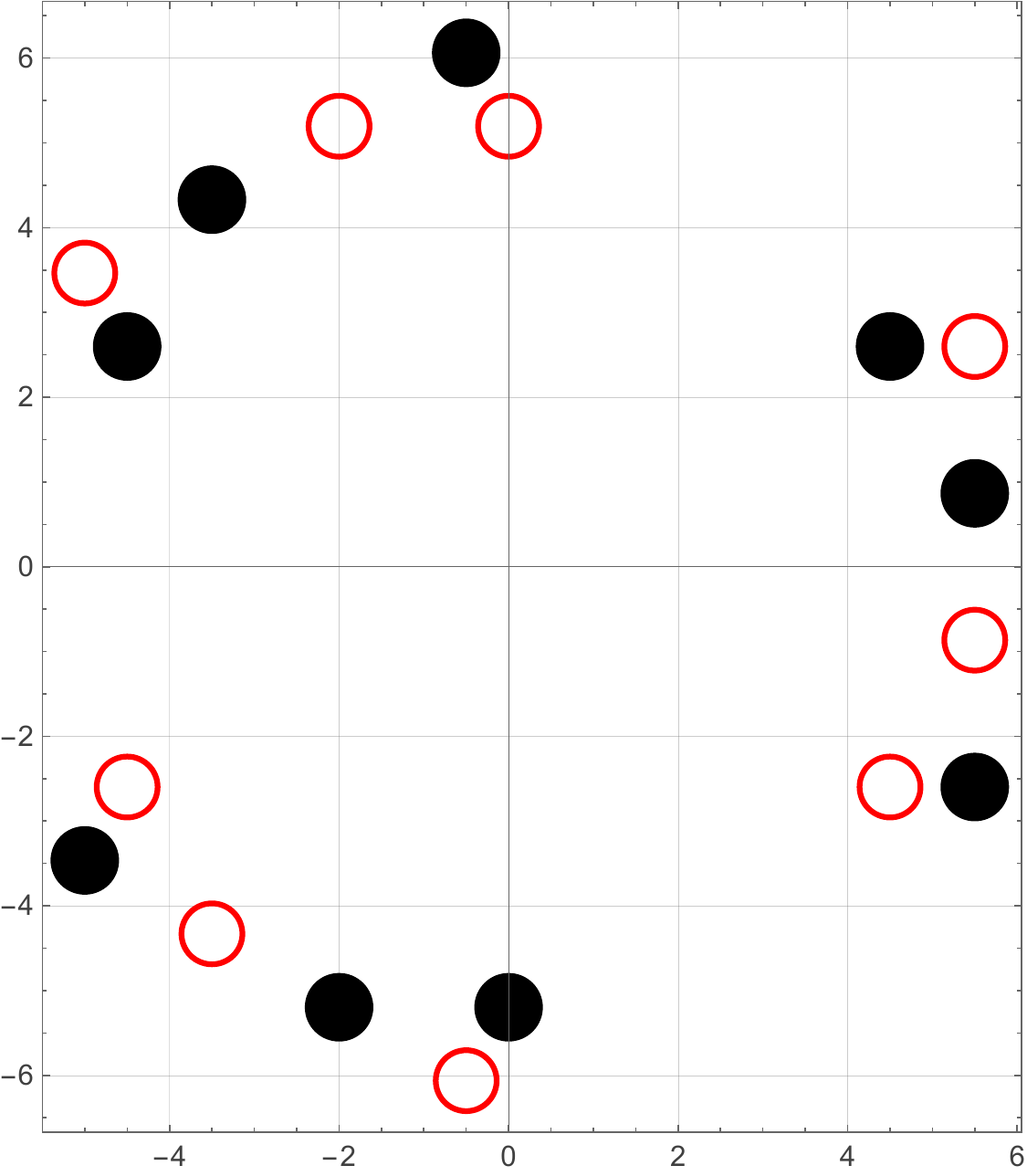} &
\includegraphics[width=\figwidth]{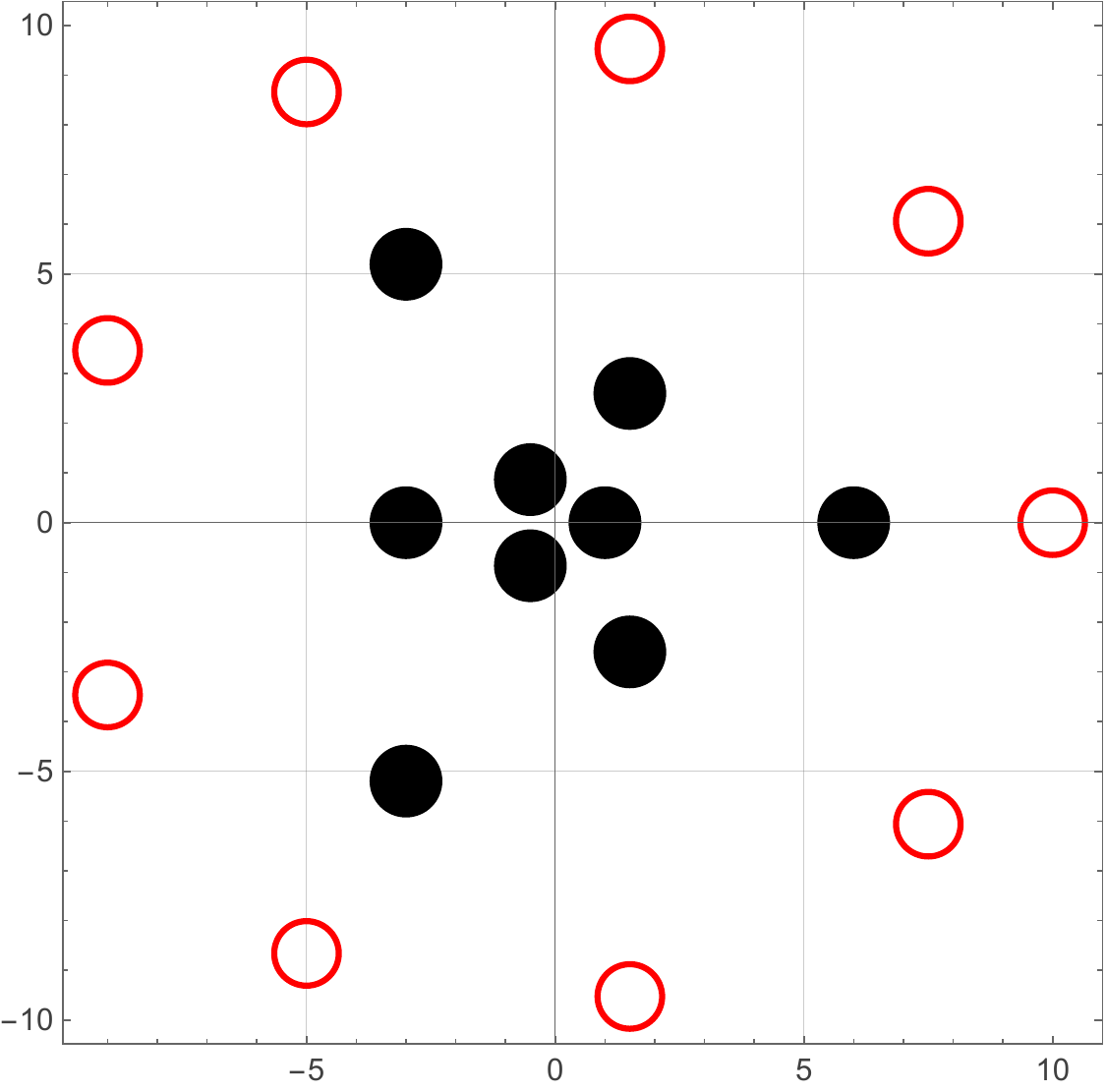} &
\includegraphics[width=\figwidth]{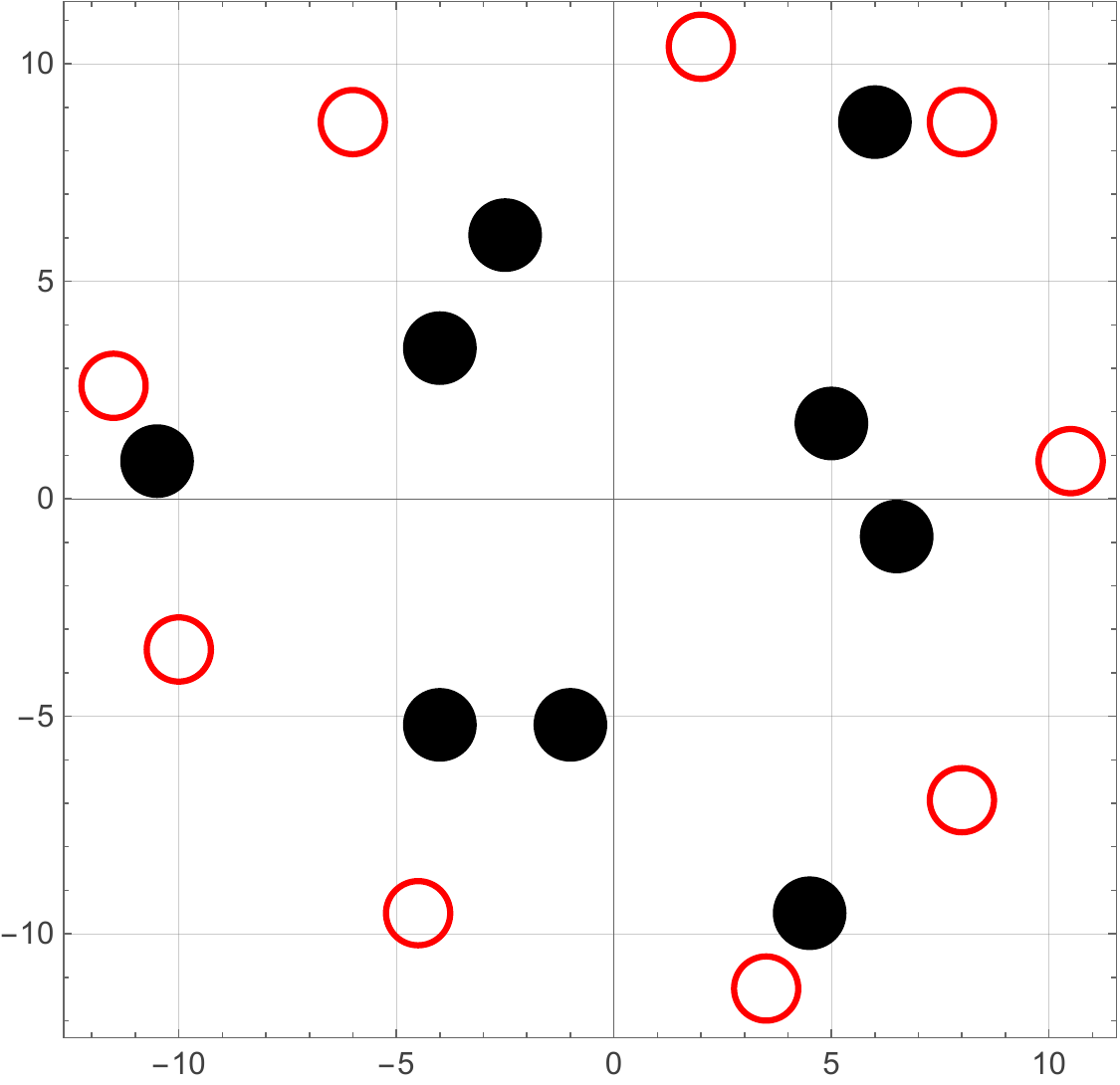}\\*
% 1
\begin{tabular}{c}
$-3 - 6 \omega, 6 + \omega, 4 - 3 \omega$\\
$3 + 6 \omega, 5 - \omega, 7 + 3 \omega$
\end{tabular} &
% 2
\begin{tabular}{c}
$-3, 1, 6$\\*
$10, -11 - 4 \omega, -7 + 4 \omega$
\end{tabular} &
% 3
\begin{tabular}{c}
$6 - \omega, -10 + \omega, 6 + 2 \omega$\\
$11 + \omega, -10 + 3 \omega, -12 - 4 \omega$
\end{tabular}\\[\figjump]\hline\TS
4 & 5 & 6\\*
\includegraphics[width=\figwidth]{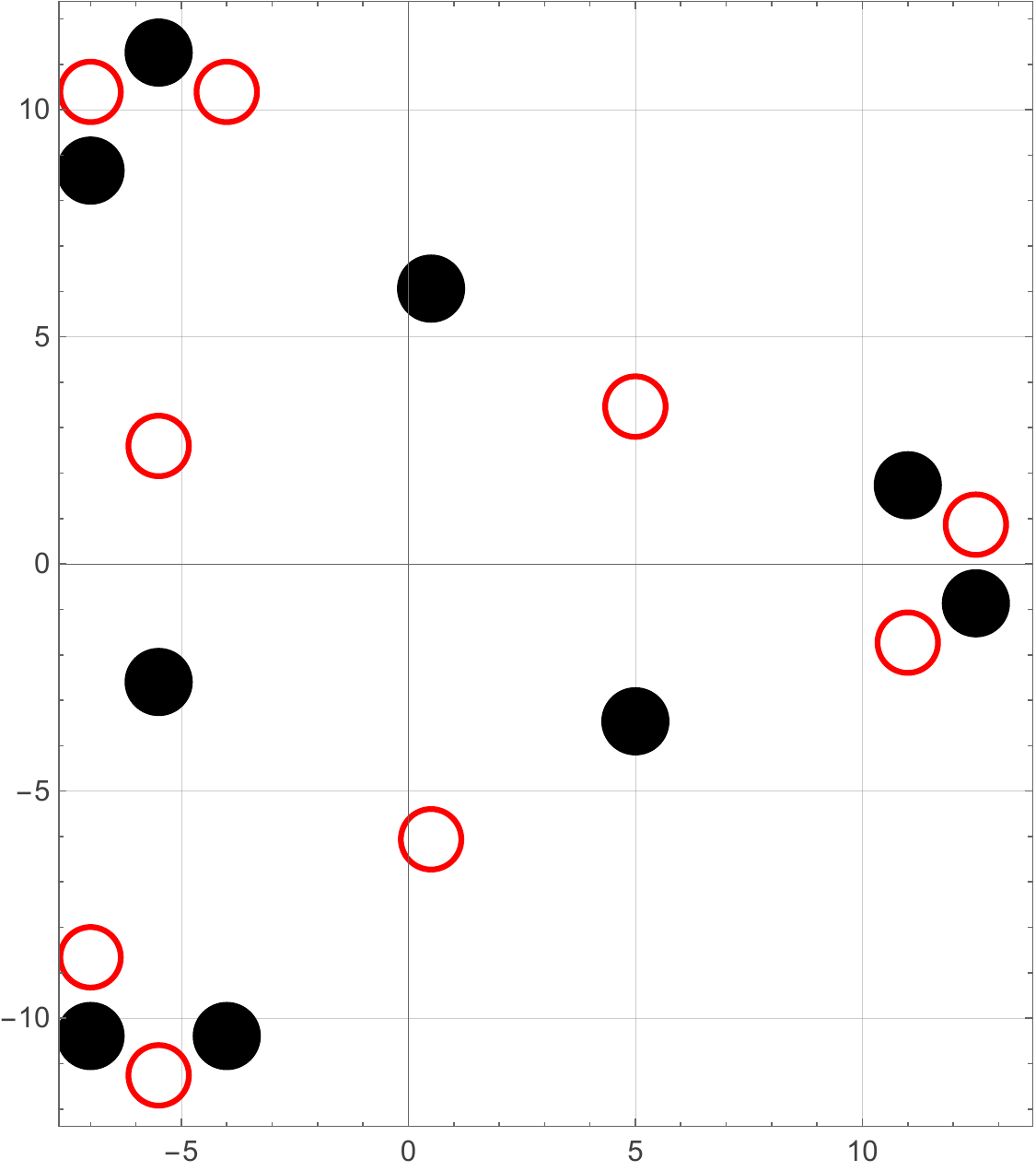} &
\includegraphics[width=\figwidth]{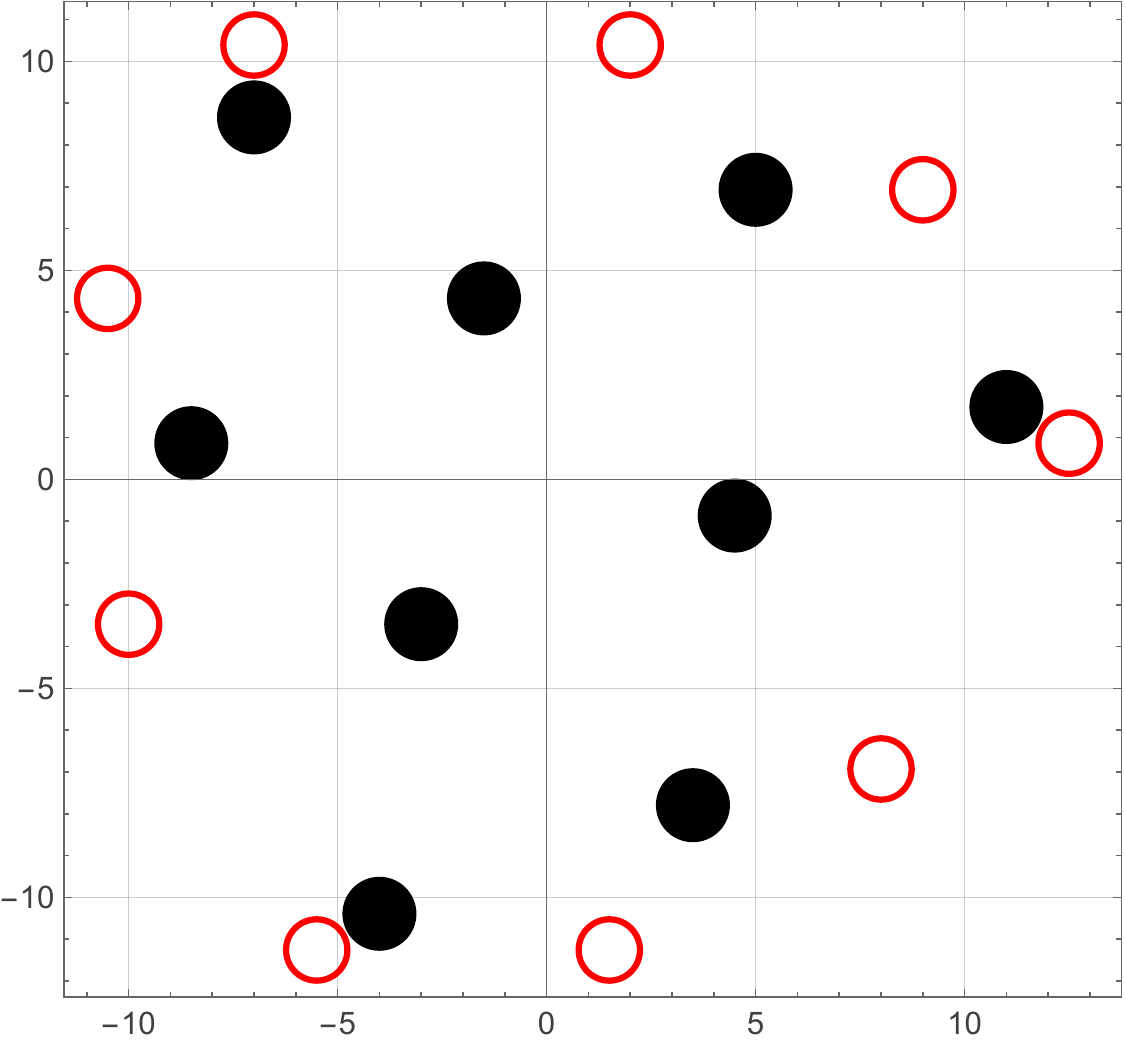} &
\includegraphics[width=\figwidth]{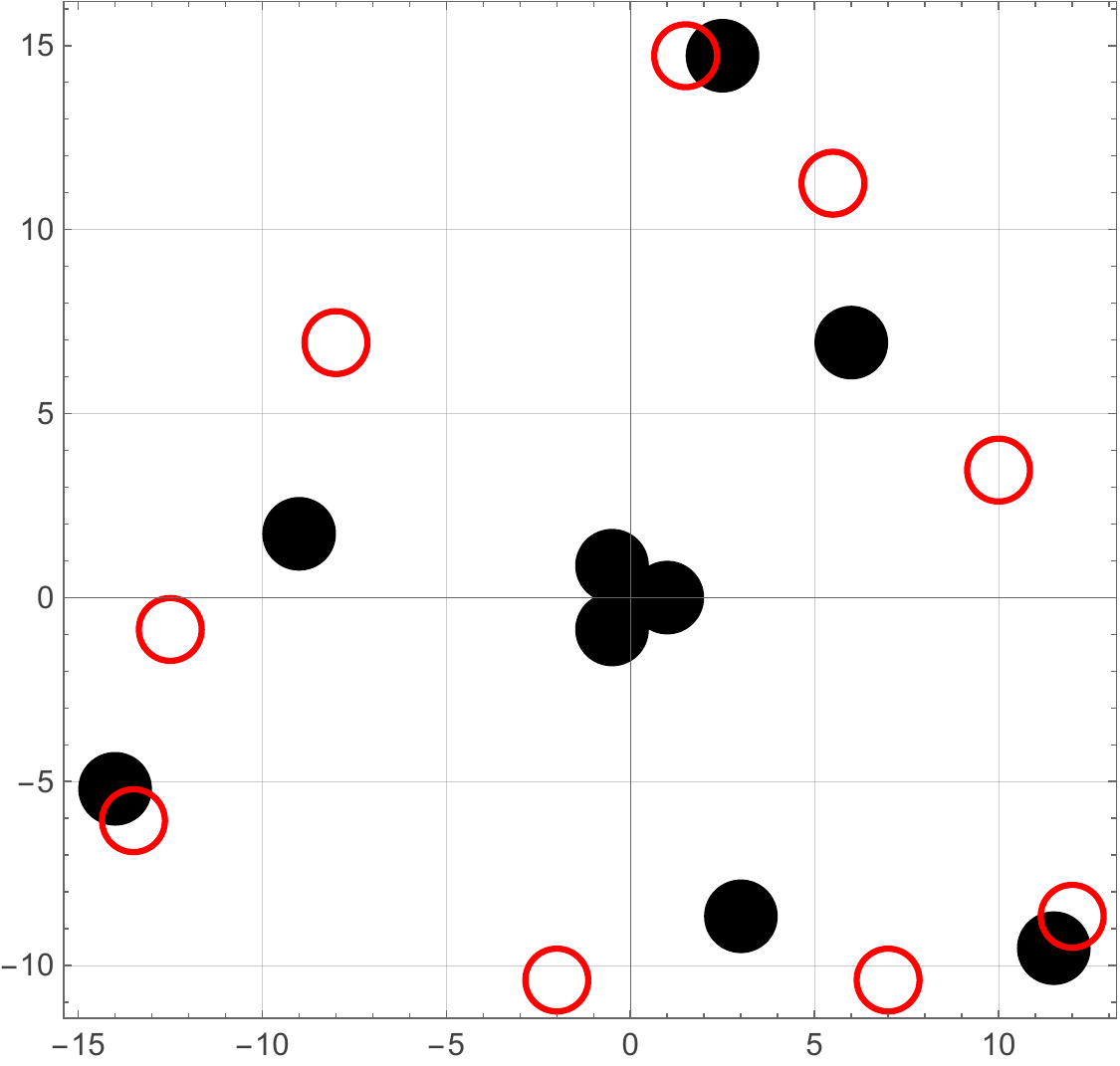}\\*
% 4
\begin{tabular}{c}
$12 - \omega, 12 + 2 \omega, -7 - 3 \omega$\\
$13 + \omega, 10 - 2 \omega, -4 + 3 \omega$
\end{tabular} &
% 5
\begin{tabular}{c}
$4 - \omega, -8 + \omega, 12 + 2 \omega$\\
$13 + \omega, -12 - 4 \omega, -8 + 5 \omega$
\end{tabular} &
% 6
\begin{tabular}{c}
$1,-8+2 w,-17-6 w$\\
$-13-w,12+4 w,-17-7 w$
\end{tabular}\\[\figjump]\hline\TS
7 & 8 & 9\\*
\includegraphics[width=\figwidth]{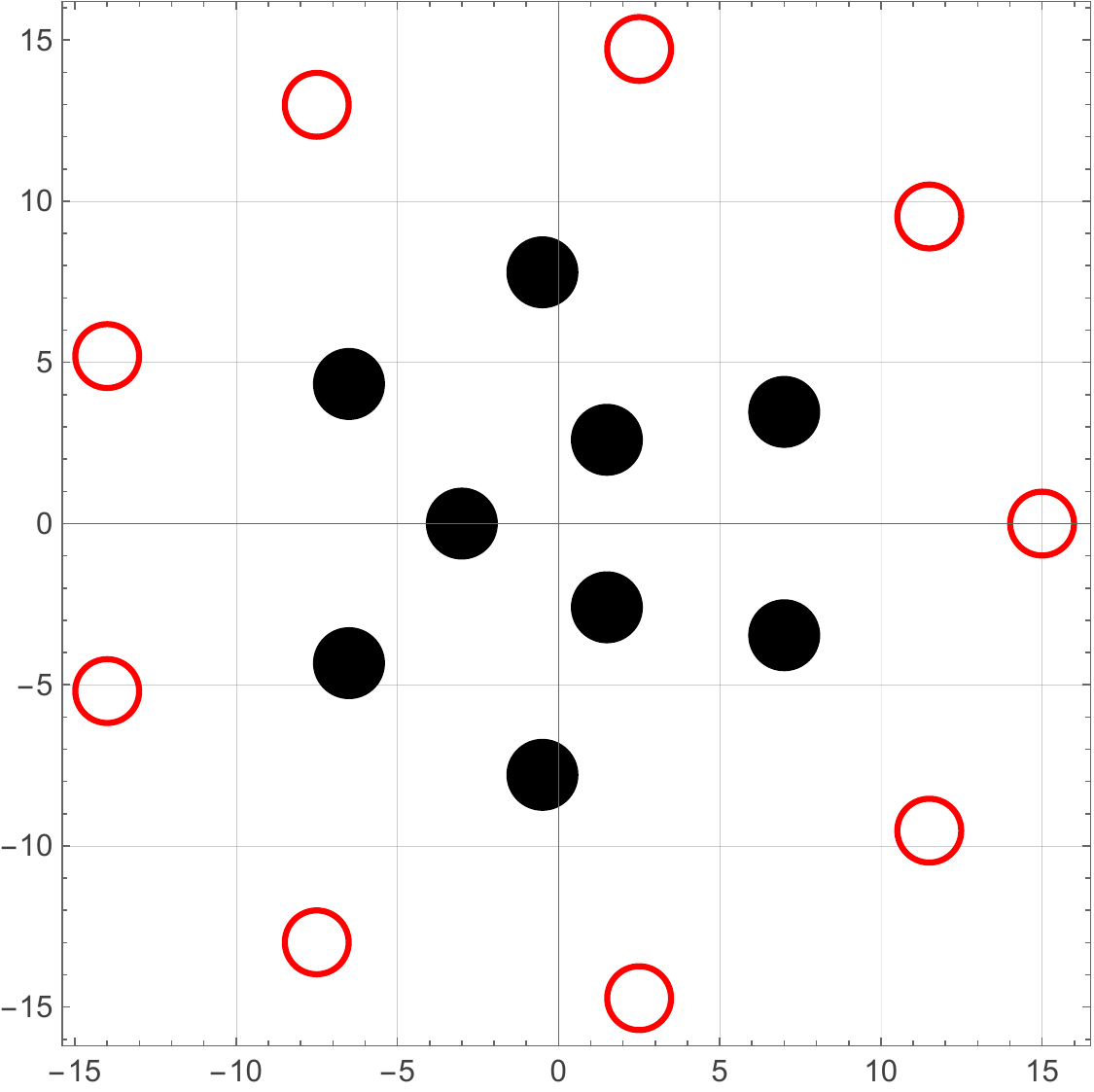} &
\includegraphics[width=\figwidth]{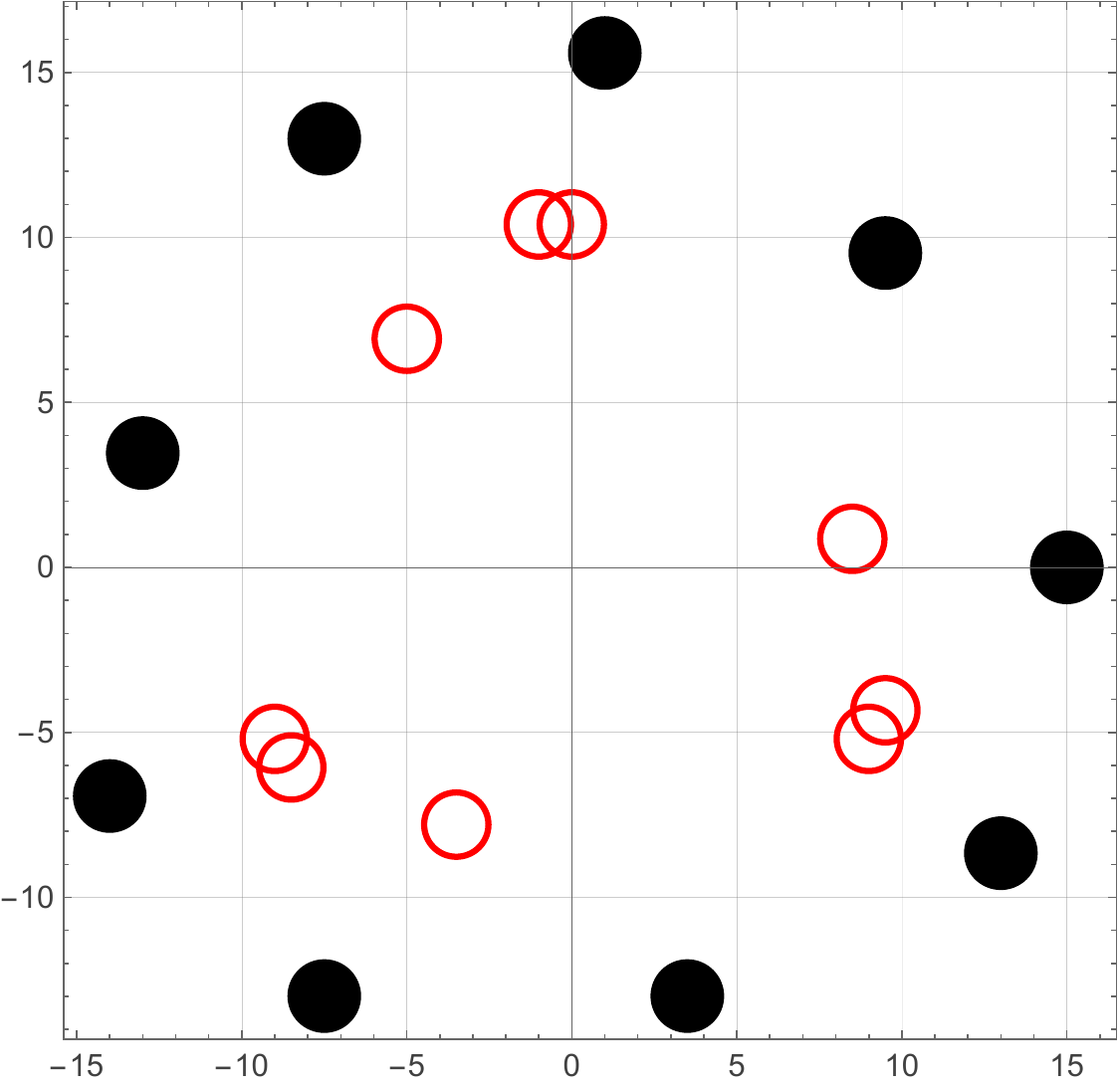} &
\includegraphics[width=\figwidth]{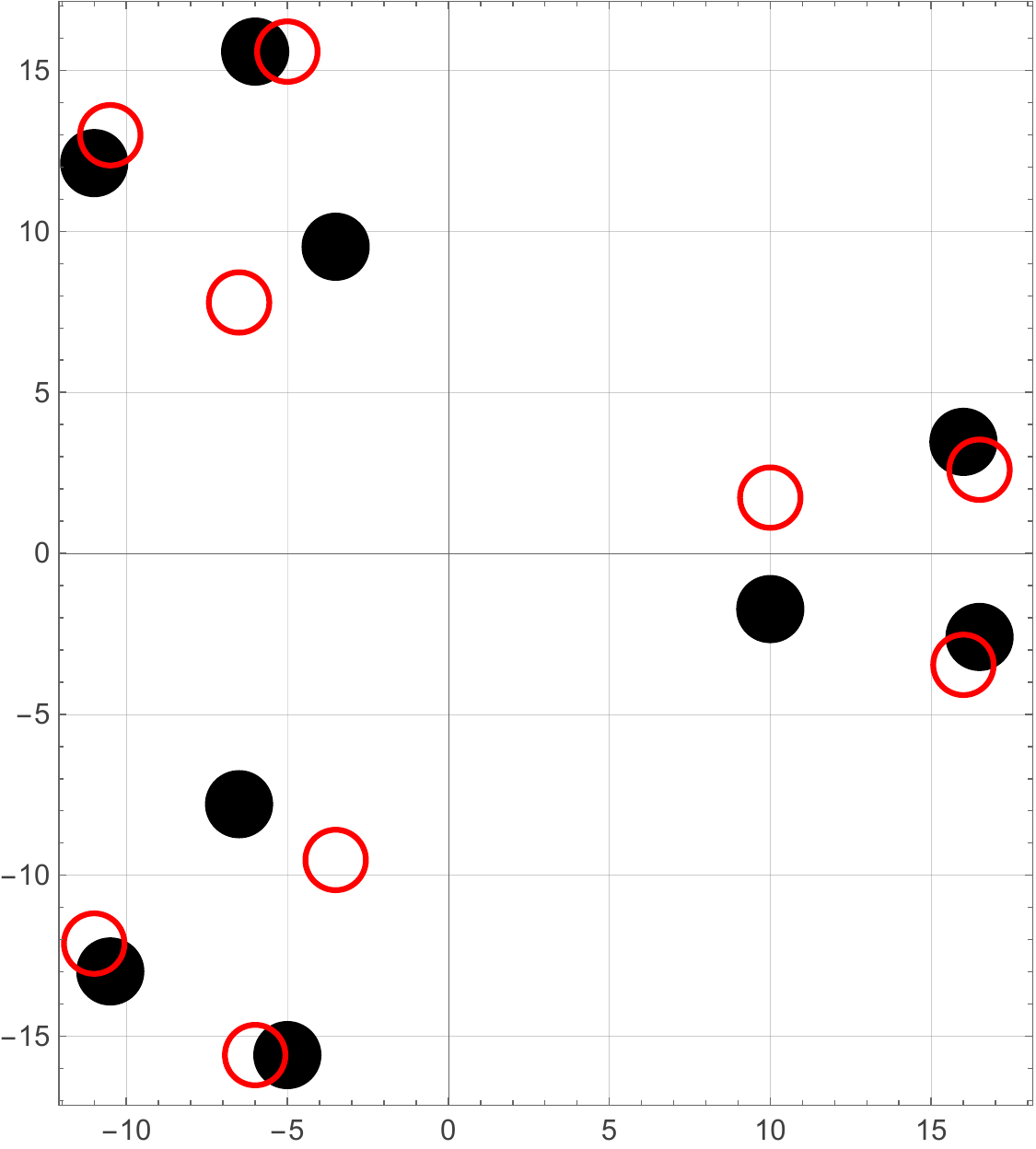}\\*
% 7
\begin{tabular}{c}
$-3,5-4 \omega,9+4 \omega$\\
$15,-17-6 \omega,-11+6 \omega$
\end{tabular} &
% 8
\begin{tabular}{c}
$15,-11+4 \omega,-18-8 \omega$\\
$6+12 \omega,9+\omega,7-5 \omega$
\end{tabular} &
% 9
\begin{tabular}{c}
$9-2 \omega,15-3 \omega,18+4 \omega$\\
$11+2 \omega,18+3 \omega,14-4 \omega$
\end{tabular}\\[\figjump]\hline\TS
10 & 11 & 12\\*
\includegraphics[width=\figwidth]{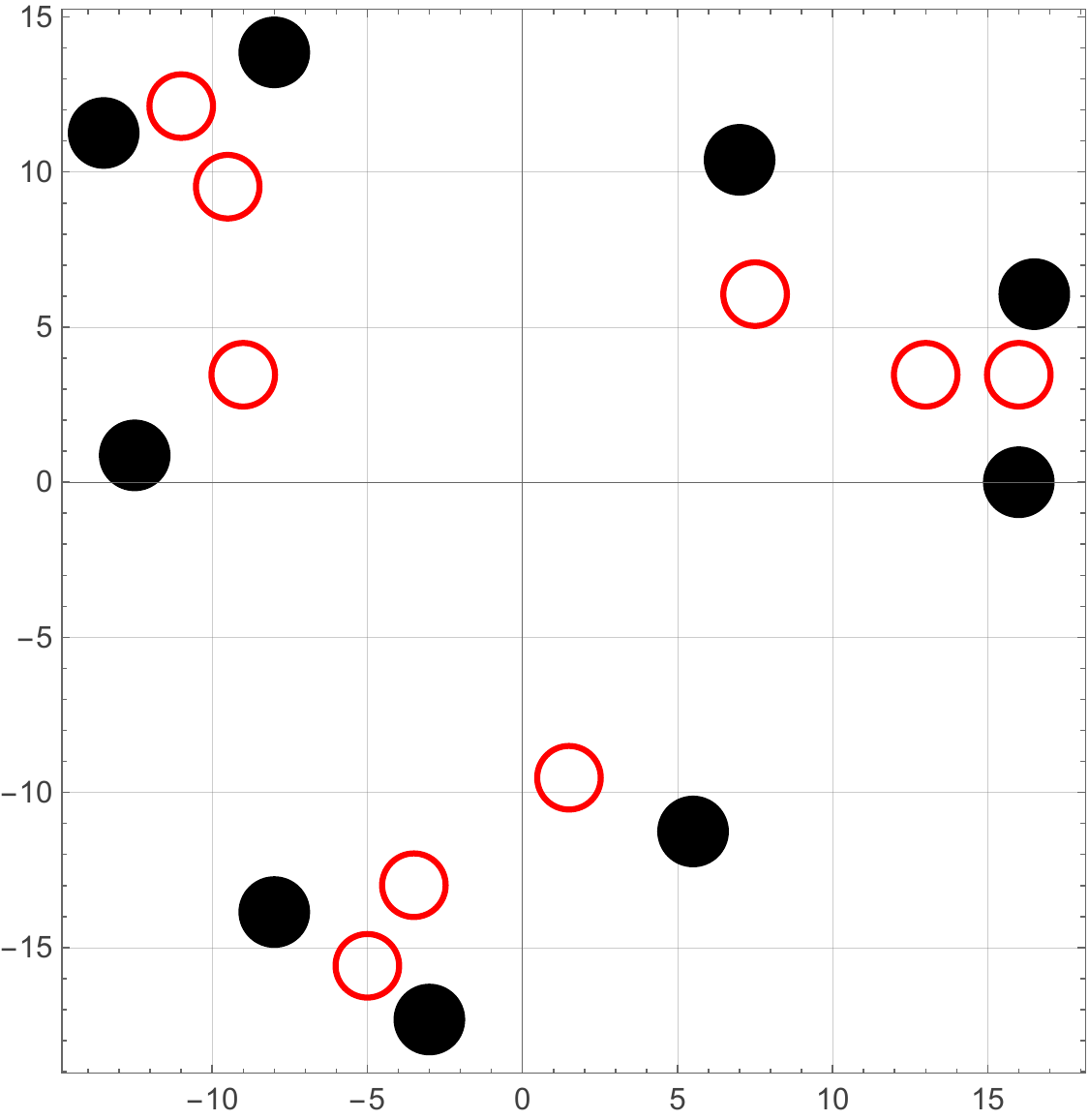} &
\includegraphics[width=\figwidth]{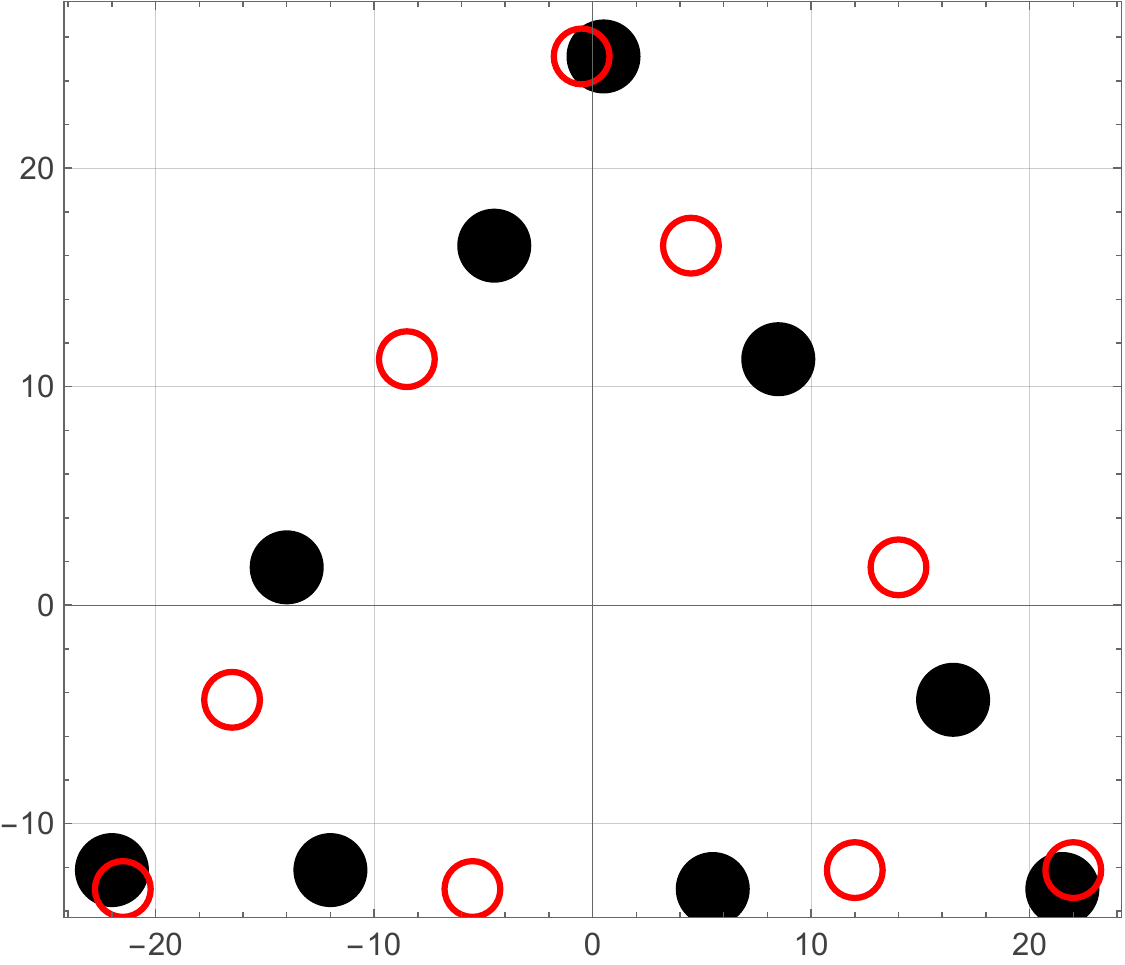} &
\includegraphics[width=\figwidth]{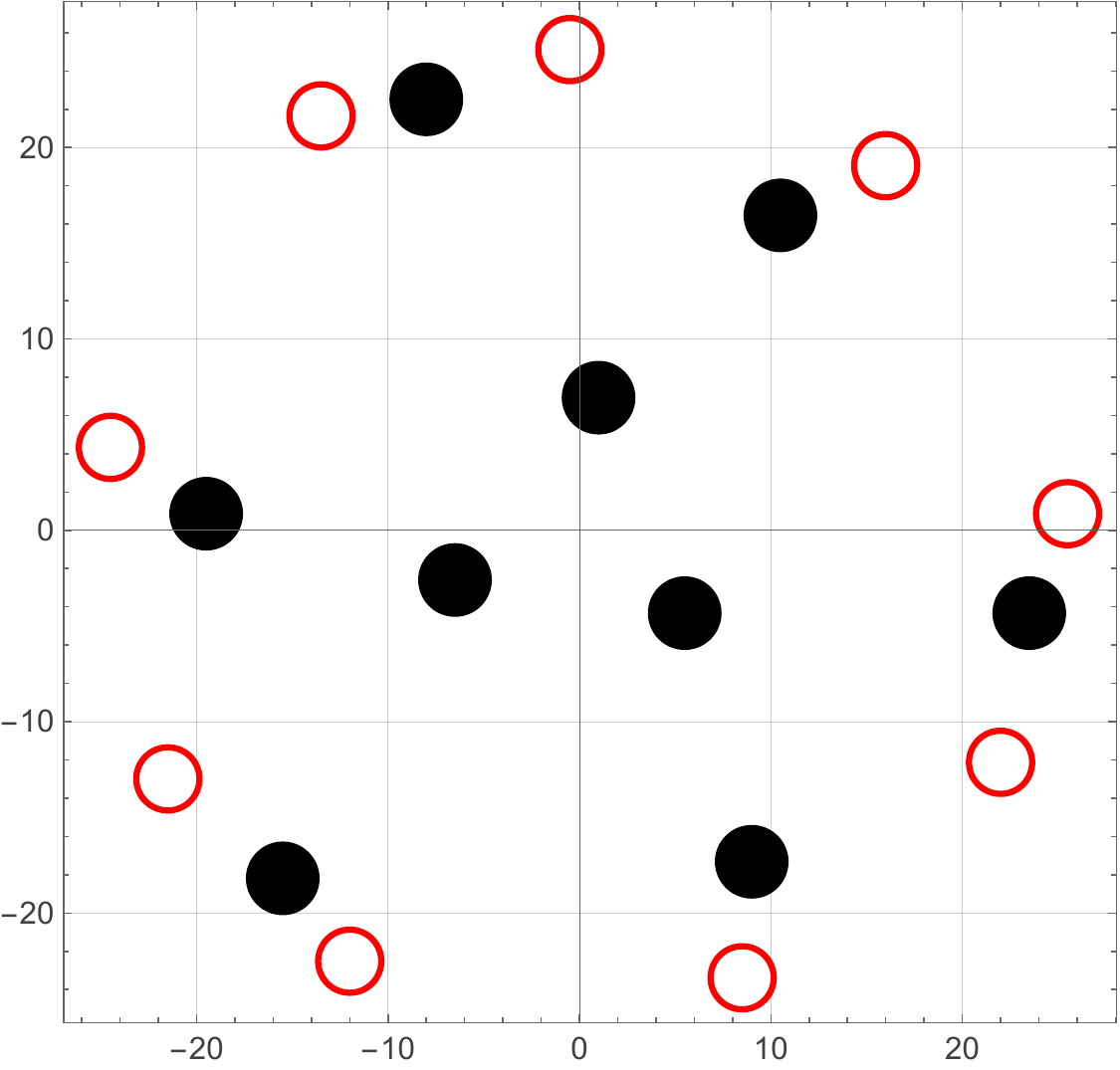}\\*
% 10
\begin{tabular}{c}
$16,-12+\omega,20+7 \omega$\\
$-7+4 \omega,15+4 \omega,18+4 \omega$
\end{tabular} &
% 11
\begin{tabular}{c}
$-13+2 \omega,14-5 \omega,-29-14 \omega$\\
$15+2 \omega,-19-5 \omega,15-14 \omega$
\end{tabular} &
% 12
\begin{tabular}{c}
$-19+\omega,-8-3 \omega,21-5 \omega$\\
$26+\omega,-22+5 \omega,15-14 \omega$
\end{tabular}\\[\figjump]\hline\TS
13 & 14 & 15\\*
\includegraphics[width=\figwidth]{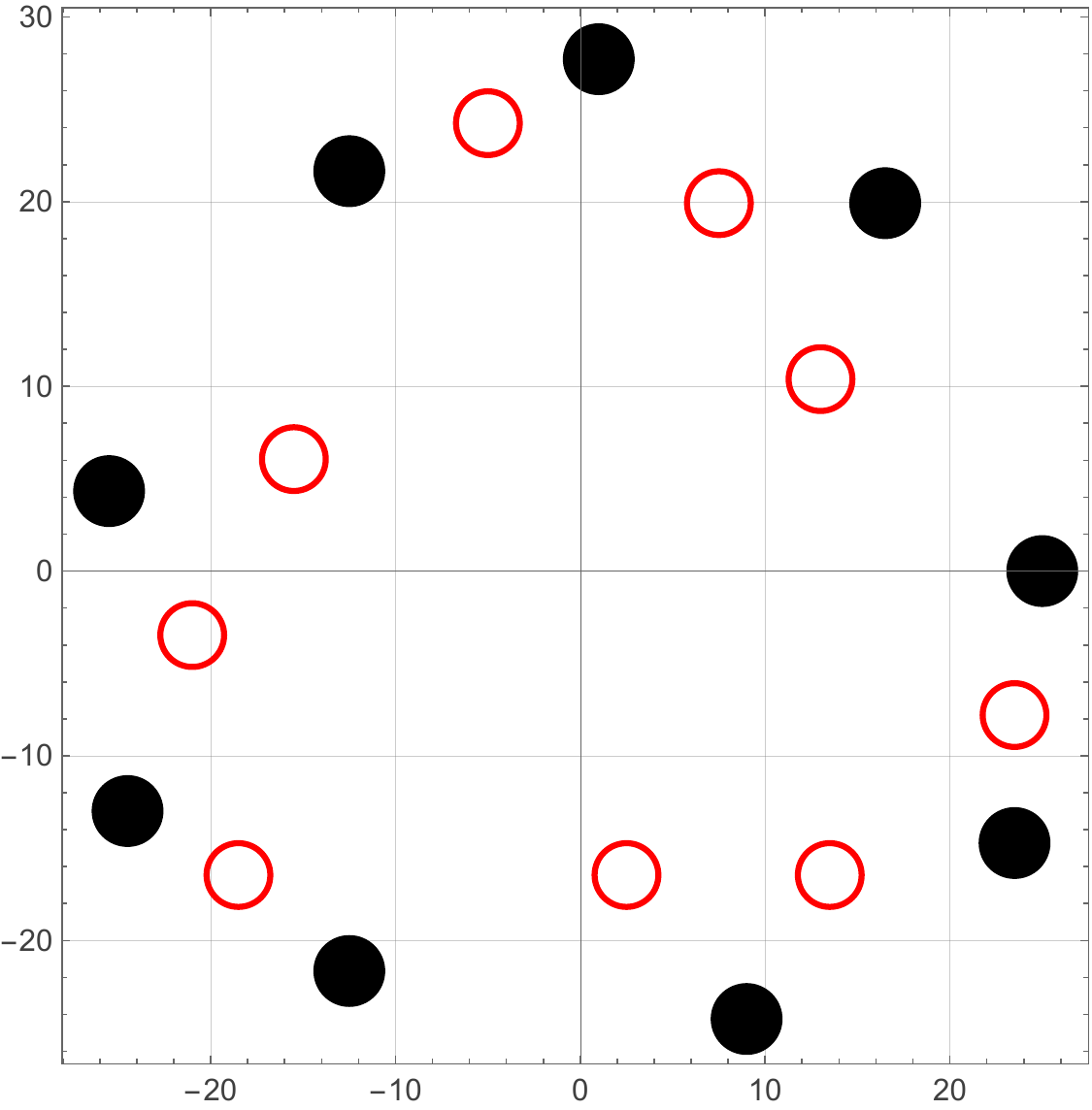} &
\includegraphics[width=\figwidth]{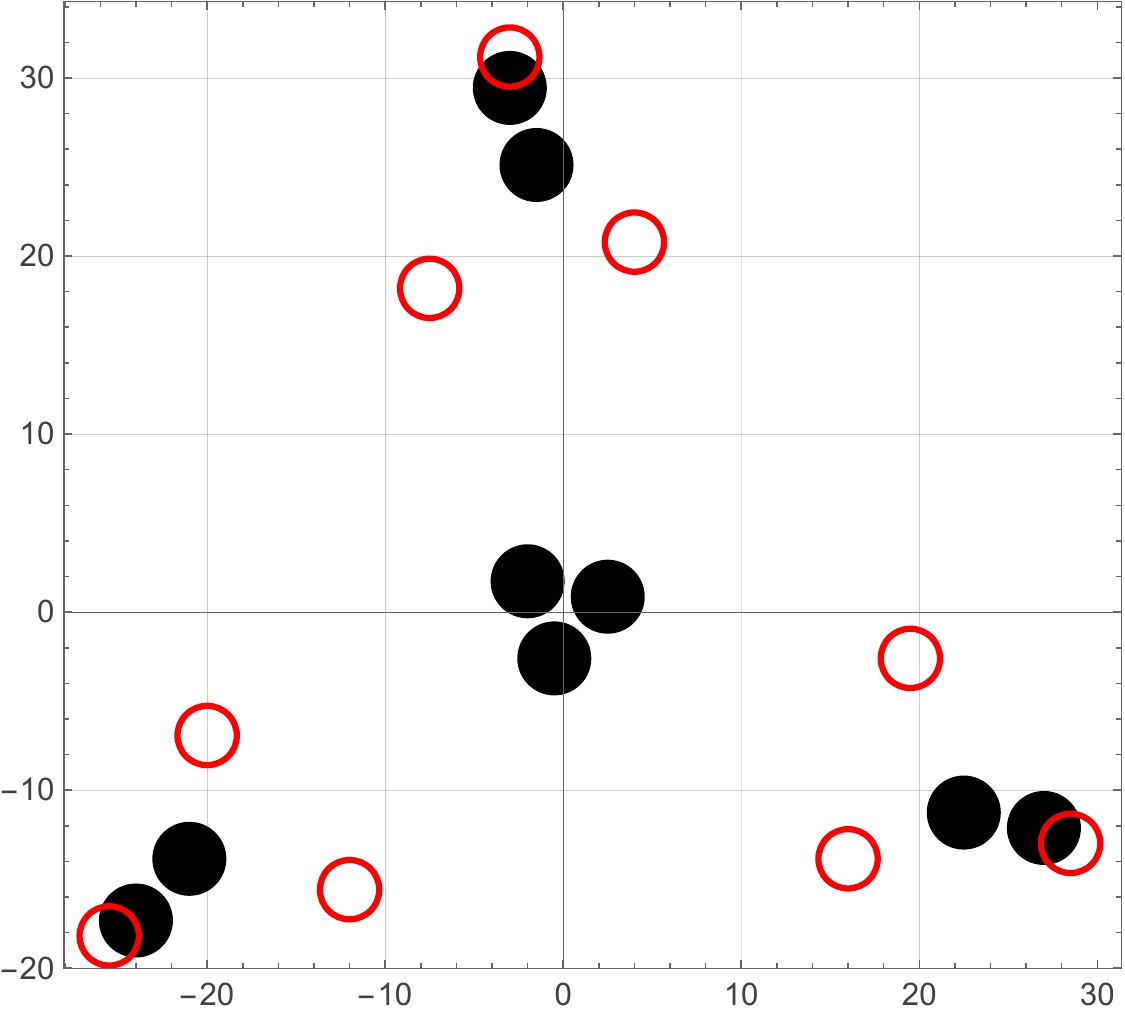} &
\includegraphics[width=\figwidth]{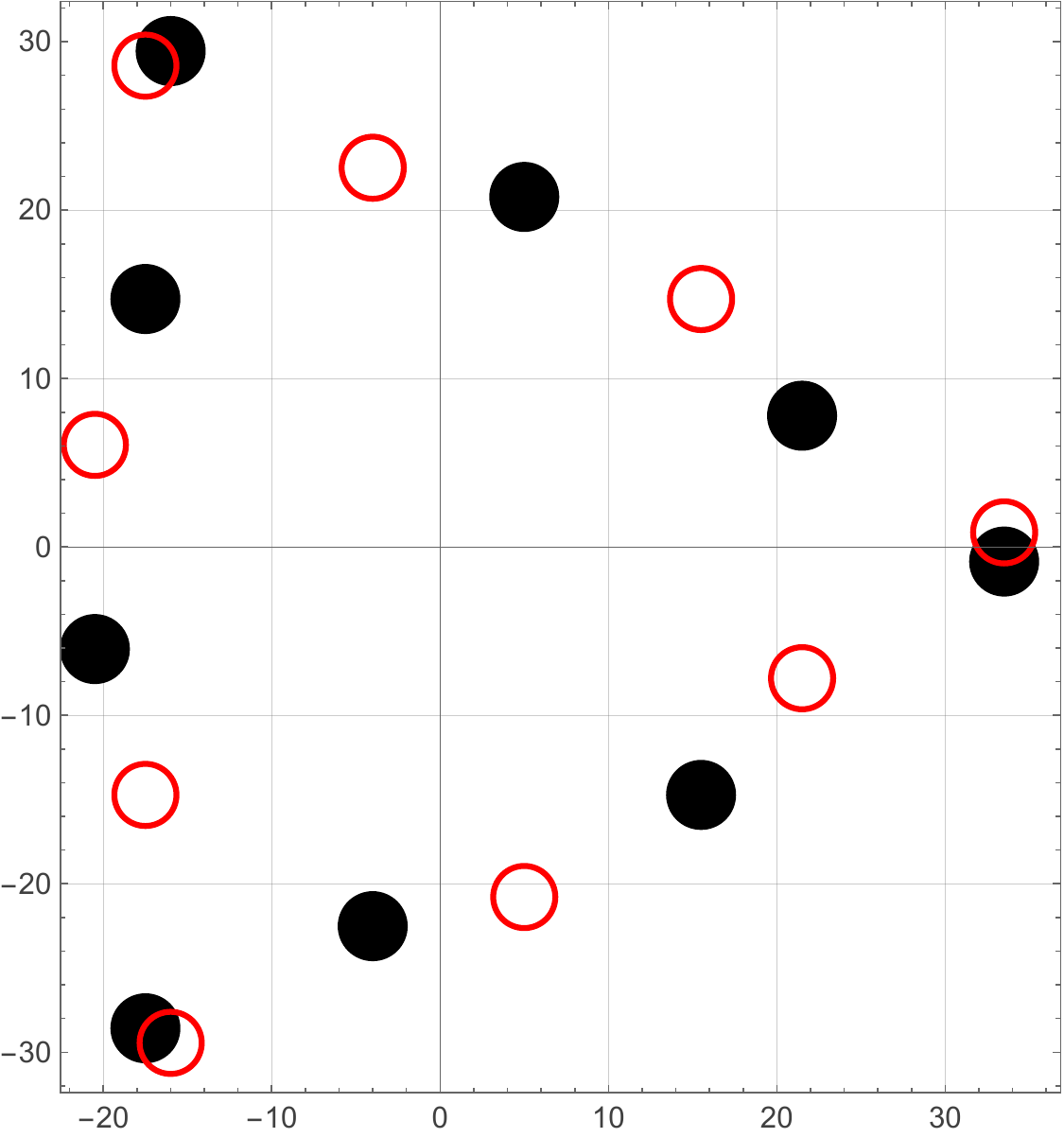}\\*
% 13
\begin{tabular}{c}
$25,-23+5 \omega,-32-15 \omega$\\
$-23-4 \omega,-12+7 \omega,19-9 \omega$
\end{tabular} &
% 14
\begin{tabular}{c}
$3+\omega,16-13 \omega,20-14 \omega$\\
$18-3 \omega,-24-8 \omega,21-15 \omega$
\end{tabular} &
% 15
\begin{tabular}{c}
$33-\omega,-24-7 \omega,26+9 \omega$\\
$34+\omega,-17+7 \omega,17-9 \omega$
\end{tabular}\\[\figjump]\hline\TS
16 & 17 & 18\\*
\includegraphics[width=\figwidth]{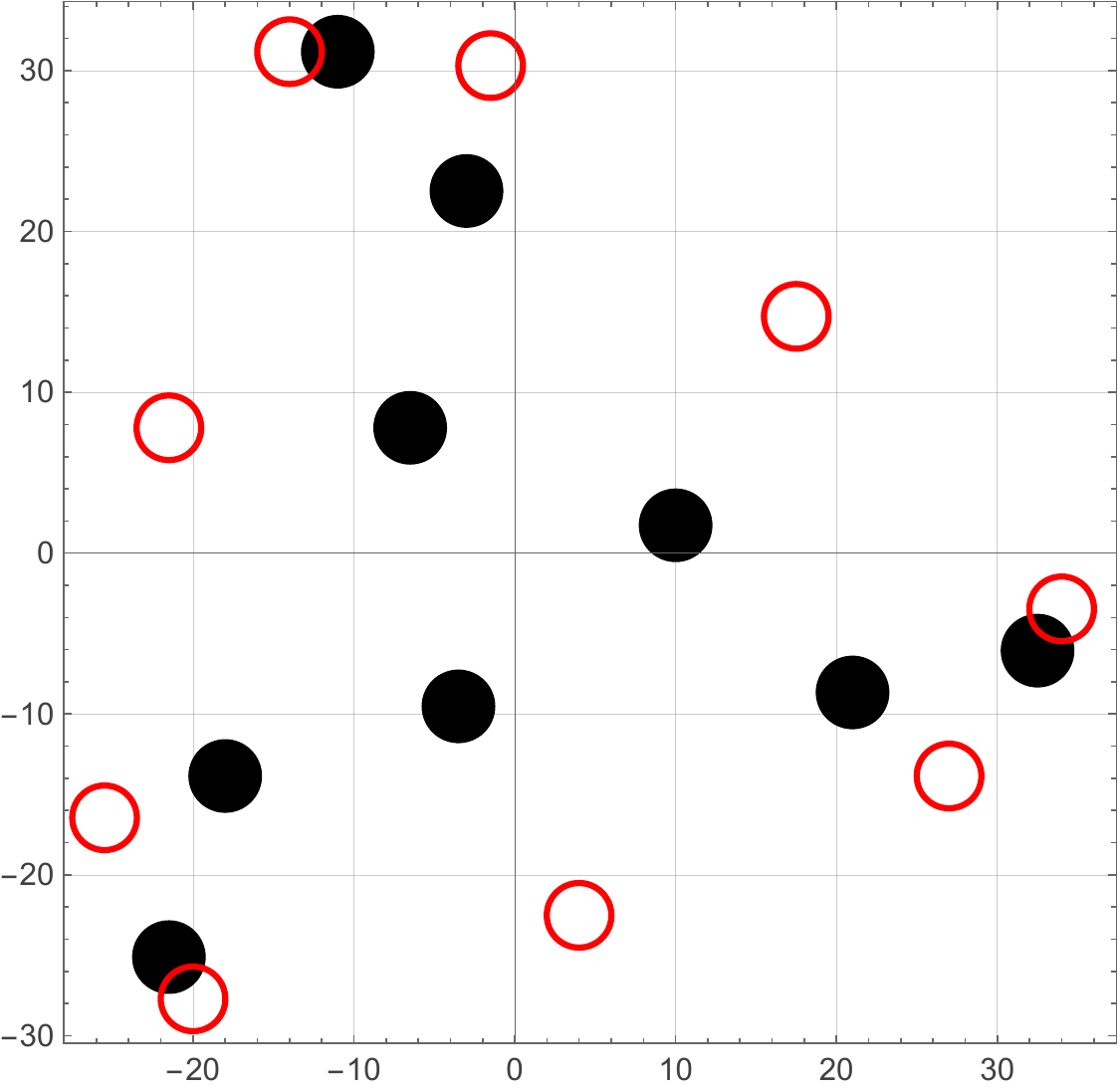} &
\includegraphics[width=\figwidth]{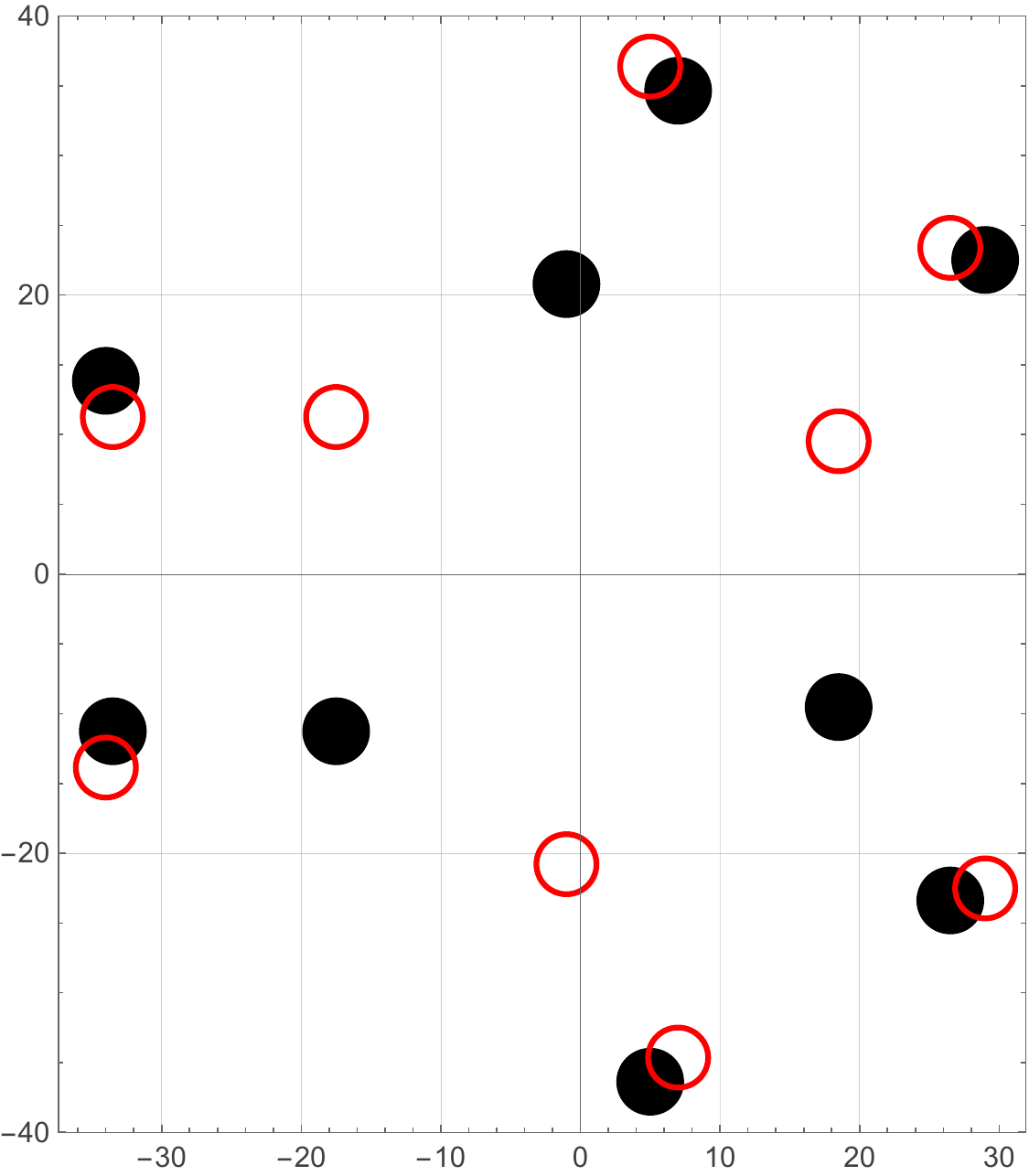} &
\includegraphics[width=\figwidth]{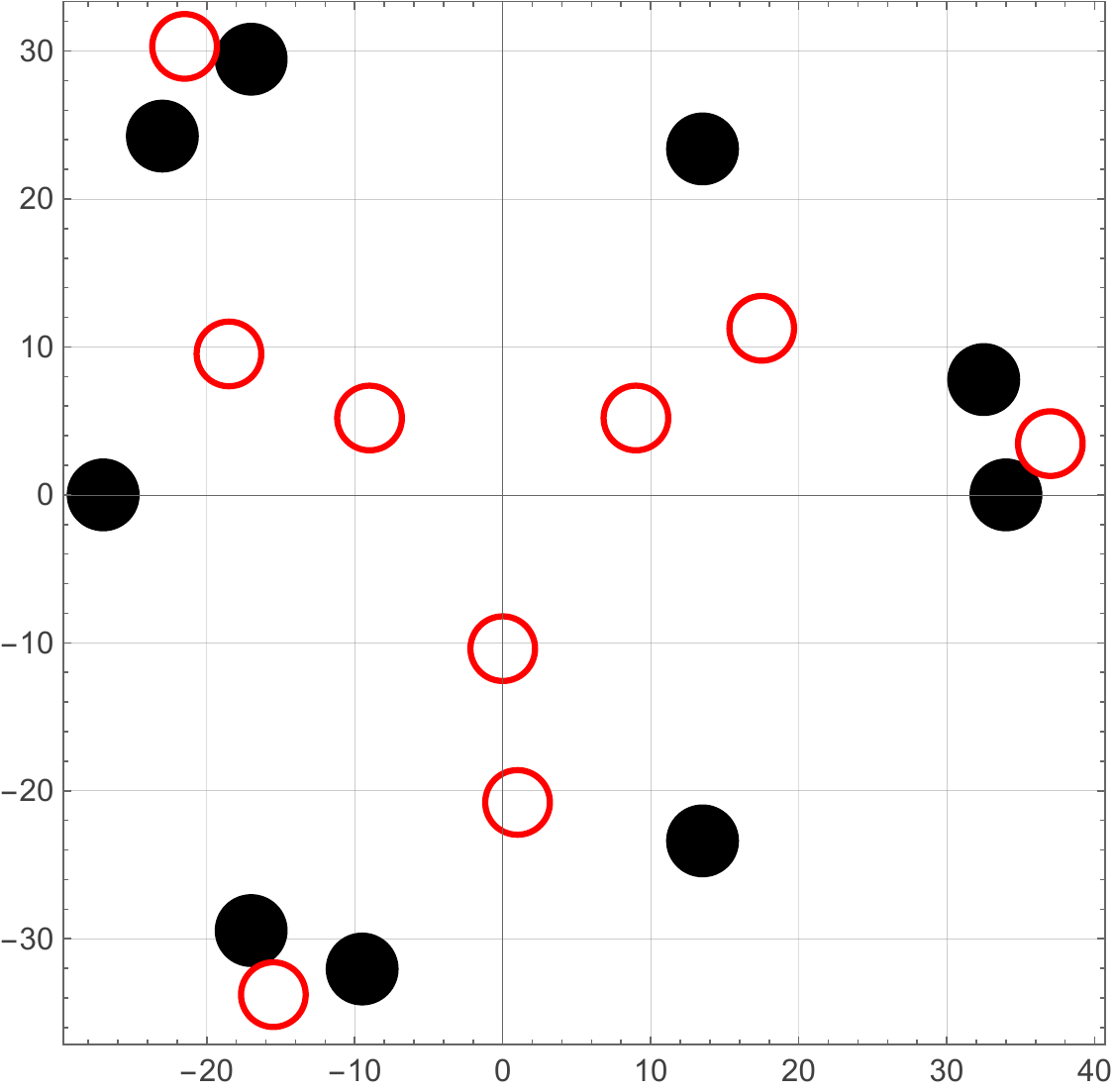}\\*
% 16
\begin{tabular}{c}
$11+2 \omega,29-7 \omega,16-10 \omega$\\
$32-4 \omega,-17+9 \omega,19-16 \omega$
\end{tabular} &
% 17
\begin{tabular}{c}
$13-11 \omega,-40-13 \omega,-26+16 \omega$\\
$24+11 \omega,-27+13 \omega,-42-16 \omega$
\end{tabular} &
% 18
\begin{tabular}{c}
$-27,34,37+9 \omega$\\
$-6-12 \omega,39+4 \omega,-13+11 \omega$
\end{tabular}\\[\figjump]\hline\TS
19 & 20 & 21\\*
\includegraphics[width=\figwidth]{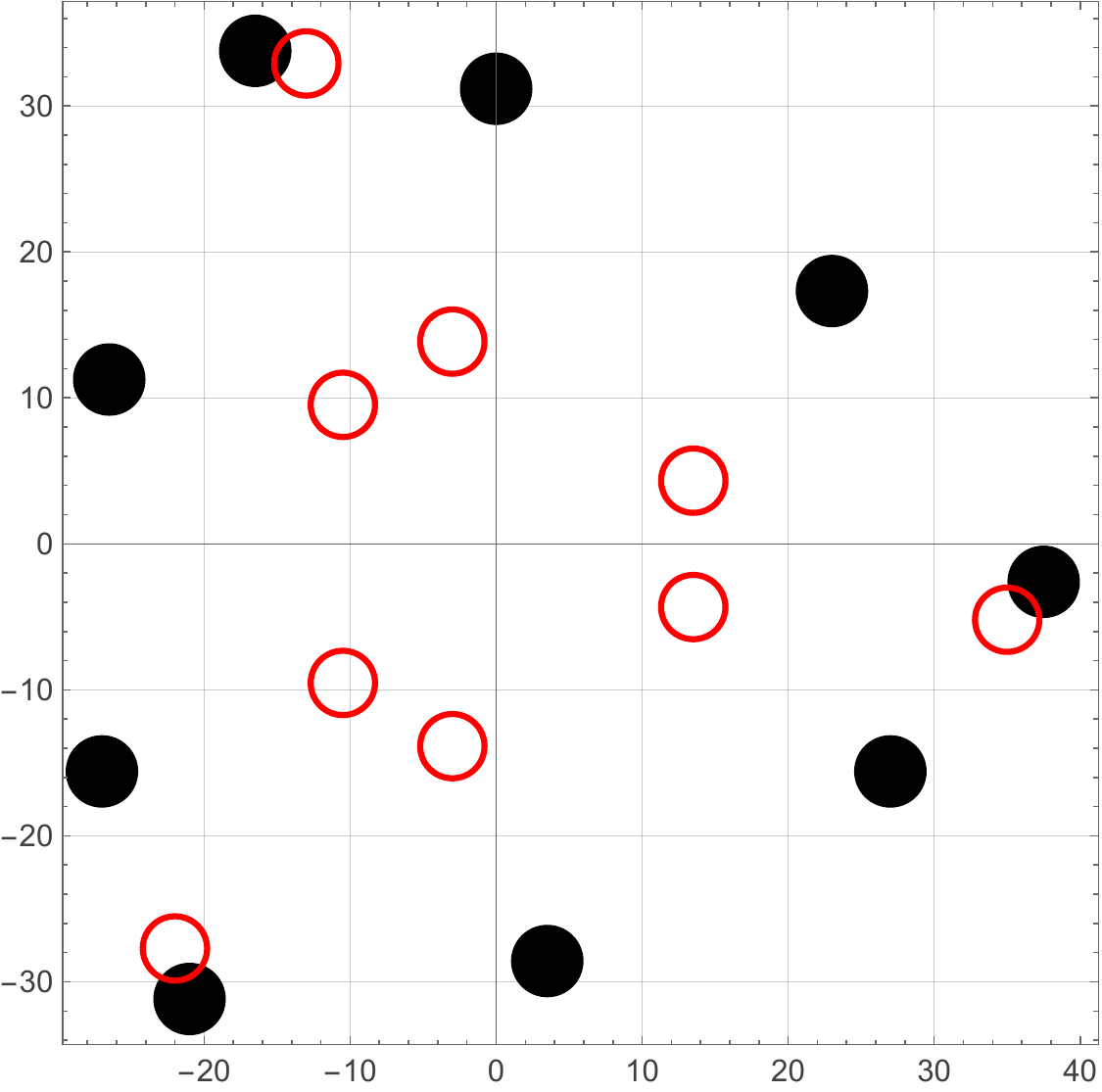} &
\includegraphics[width=\figwidth]{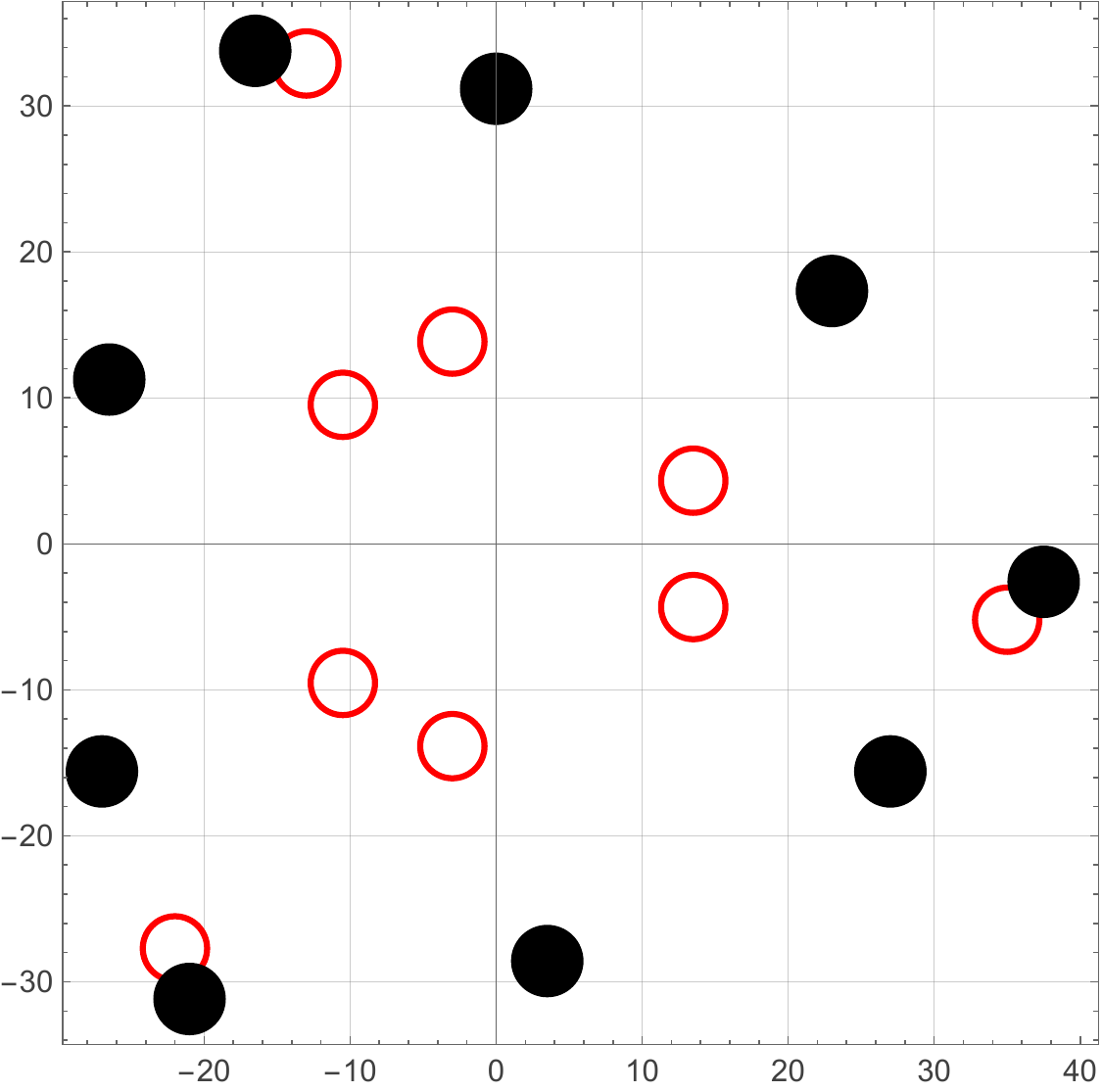} &
\includegraphics[width=\figwidth]{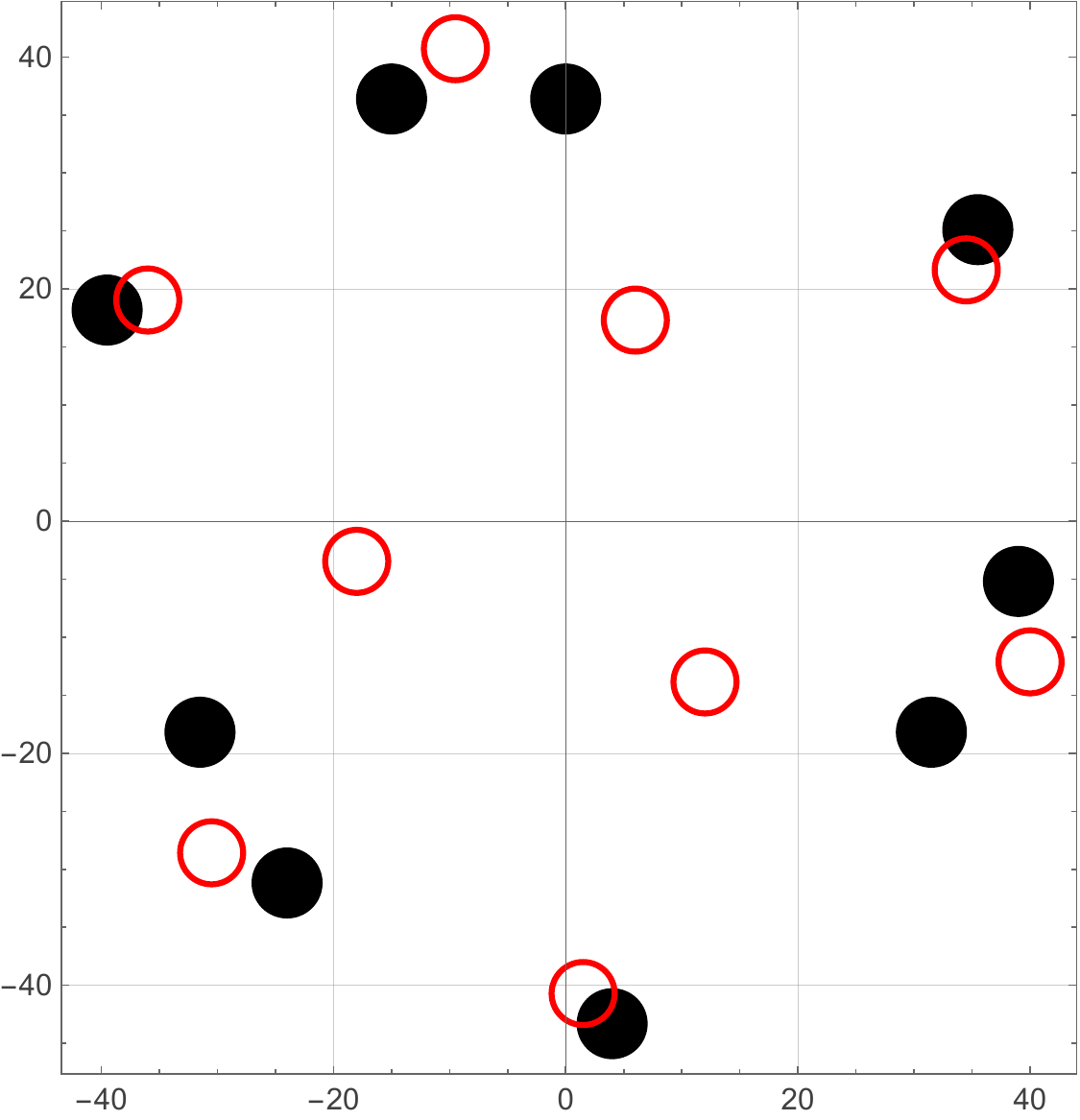}\\*
% 19
\begin{tabular}{c}
$28-\omega,3+\omega,36+10 \omega$\\
$35-4 \omega,-32-6 \omega,43+17 \omega$
\end{tabular} &
% 20
\begin{tabular}{c}
$18+36 \omega,36-3 \omega,-20+13 \omega$\\
$11-5 \omega,16+5 \omega,32-6 \omega$
\end{tabular} &
% 21
\begin{tabular}{c}
$21+42 \omega,36-6 \omega,-29+21 \omega$\\
$-20-4 \omega,33-14 \omega,-25+22 \omega$
\end{tabular}\\[\figjump]\hline\TS
22 & 23 & 24\\*
\includegraphics[width=\figwidth]{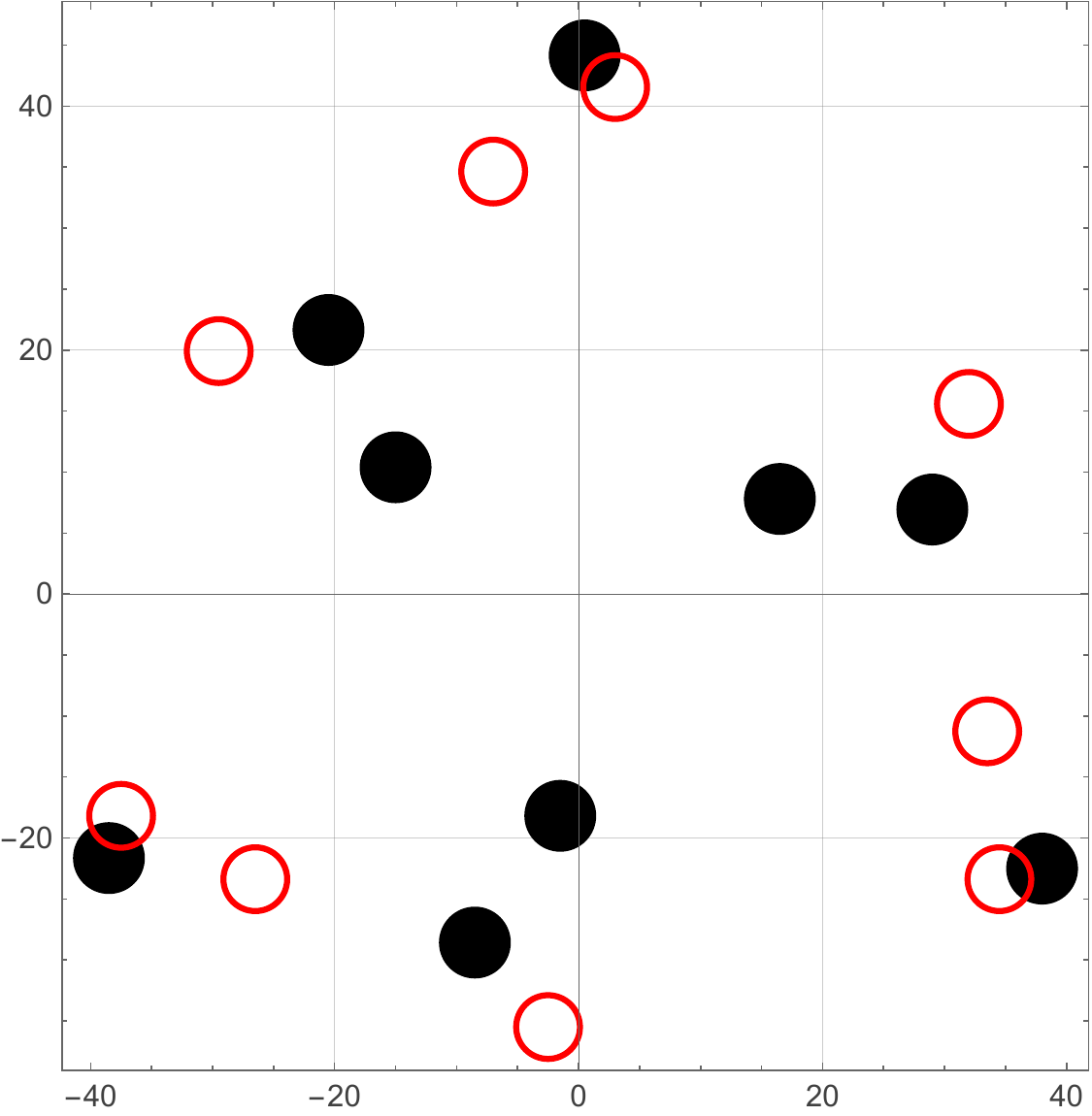} &
\includegraphics[width=\figwidth]{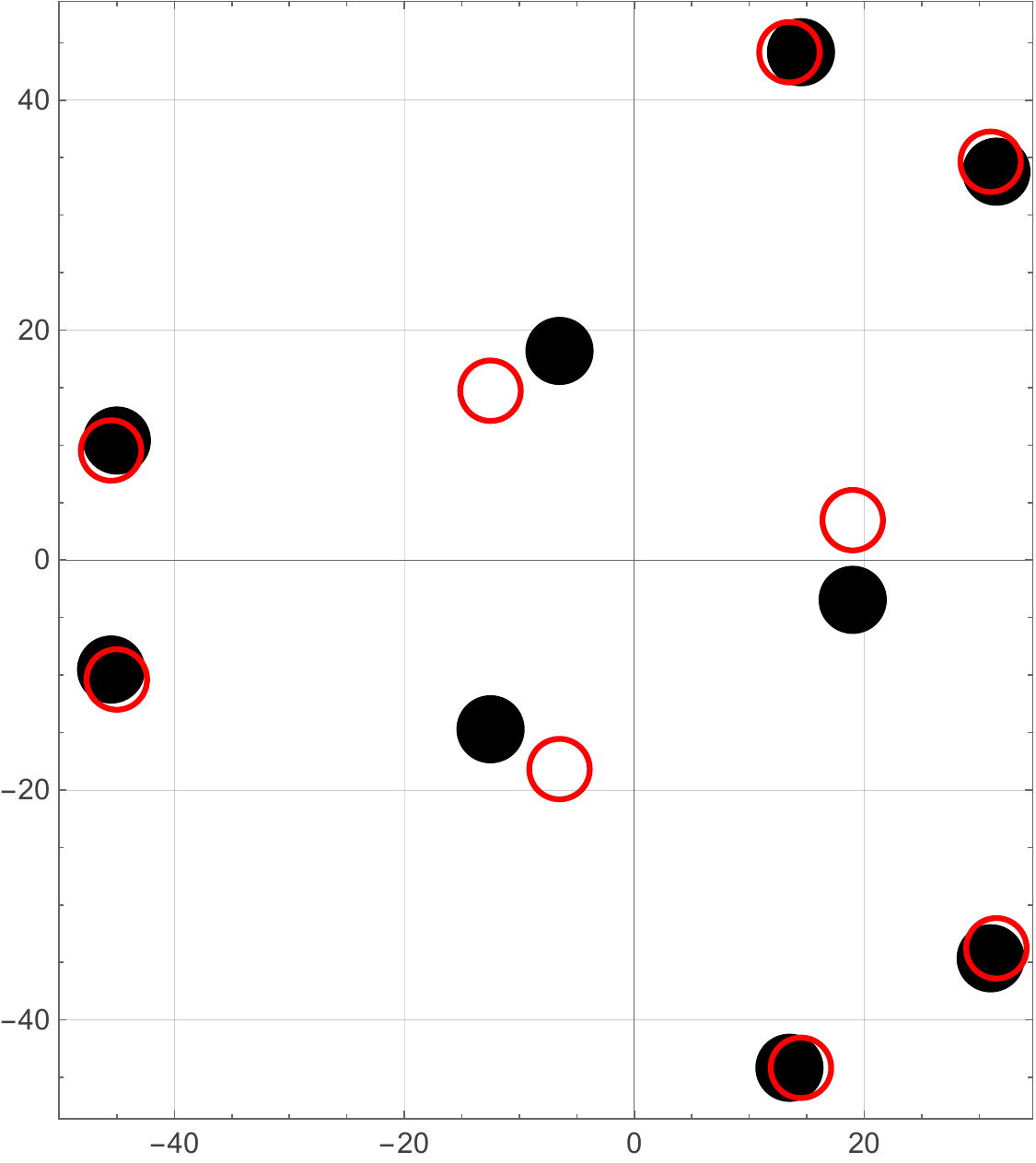} &
\includegraphics[width=\figwidth]{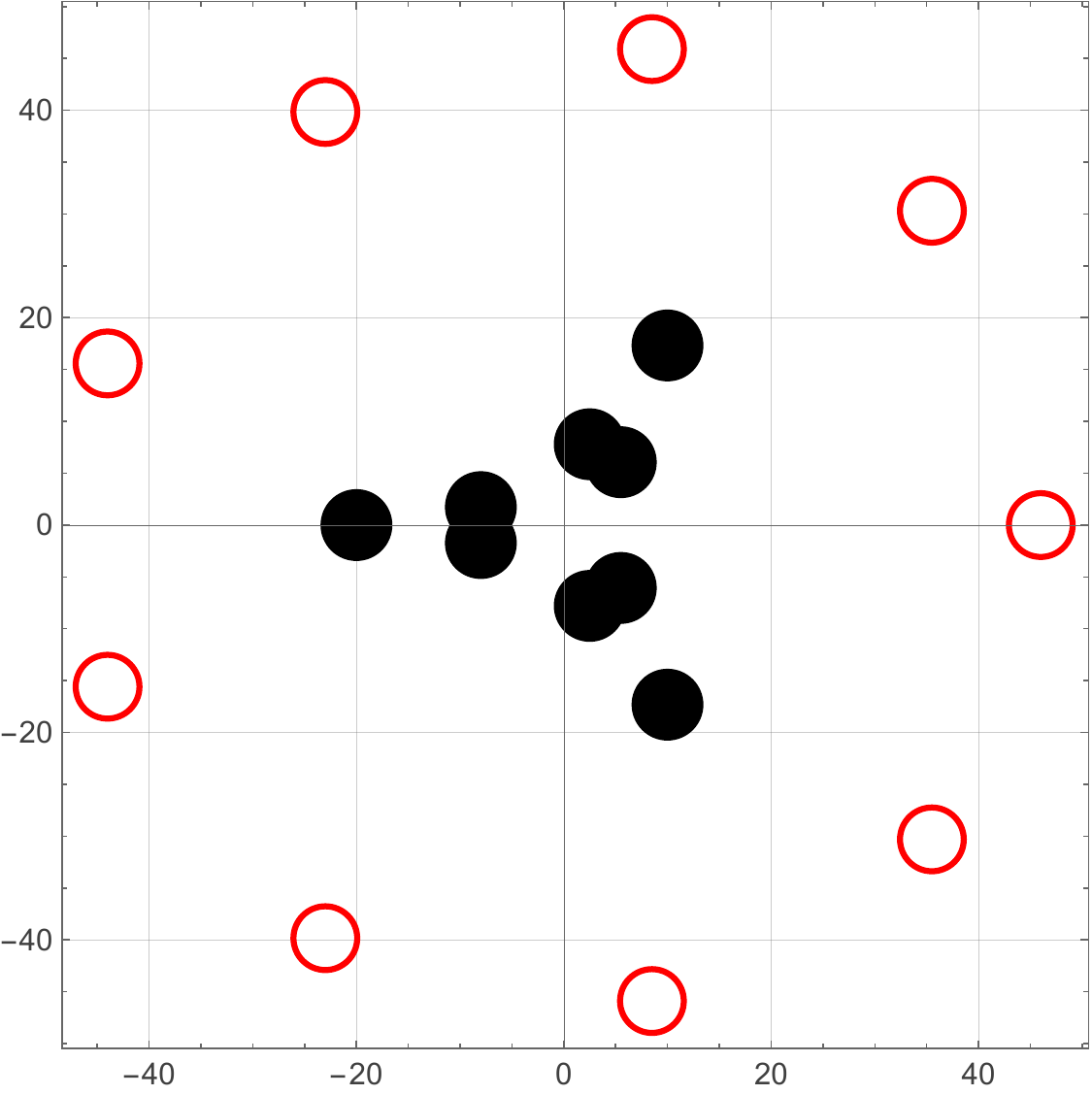}\\*
% 22
\begin{tabular}{c}
$33+8 \omega,21+9 \omega,-51-25 \omega$\\
$27-13 \omega,41+18 \omega,-48-21 \omega$
\end{tabular} &
% 23
\begin{tabular}{c}
$17-4 \omega,-51-11 \omega,-39+12 \omega$\\
$21+4 \omega,-40+11 \omega,-51-12 \omega$
\end{tabular} &
% 24
\begin{tabular}{c}
$-20,-9-2 \omega,-7+2 \omega$\\
$46,-53-18 \omega,-35+18 \omega$
\end{tabular}\\[\figjump]\hline\TS
25 & 26 & 27\\*
\includegraphics[width=\figwidth]{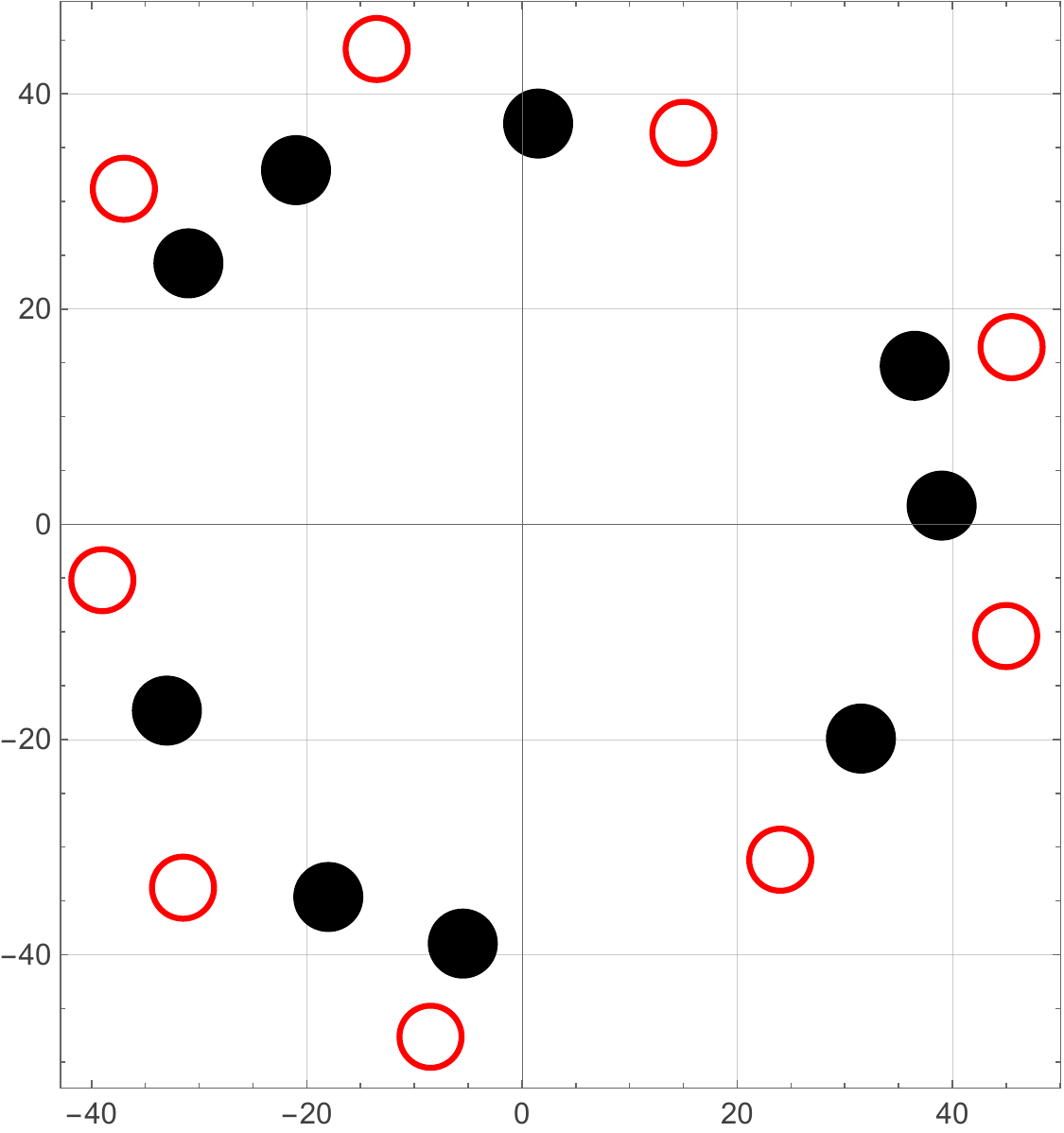} &
\includegraphics[width=\figwidth]{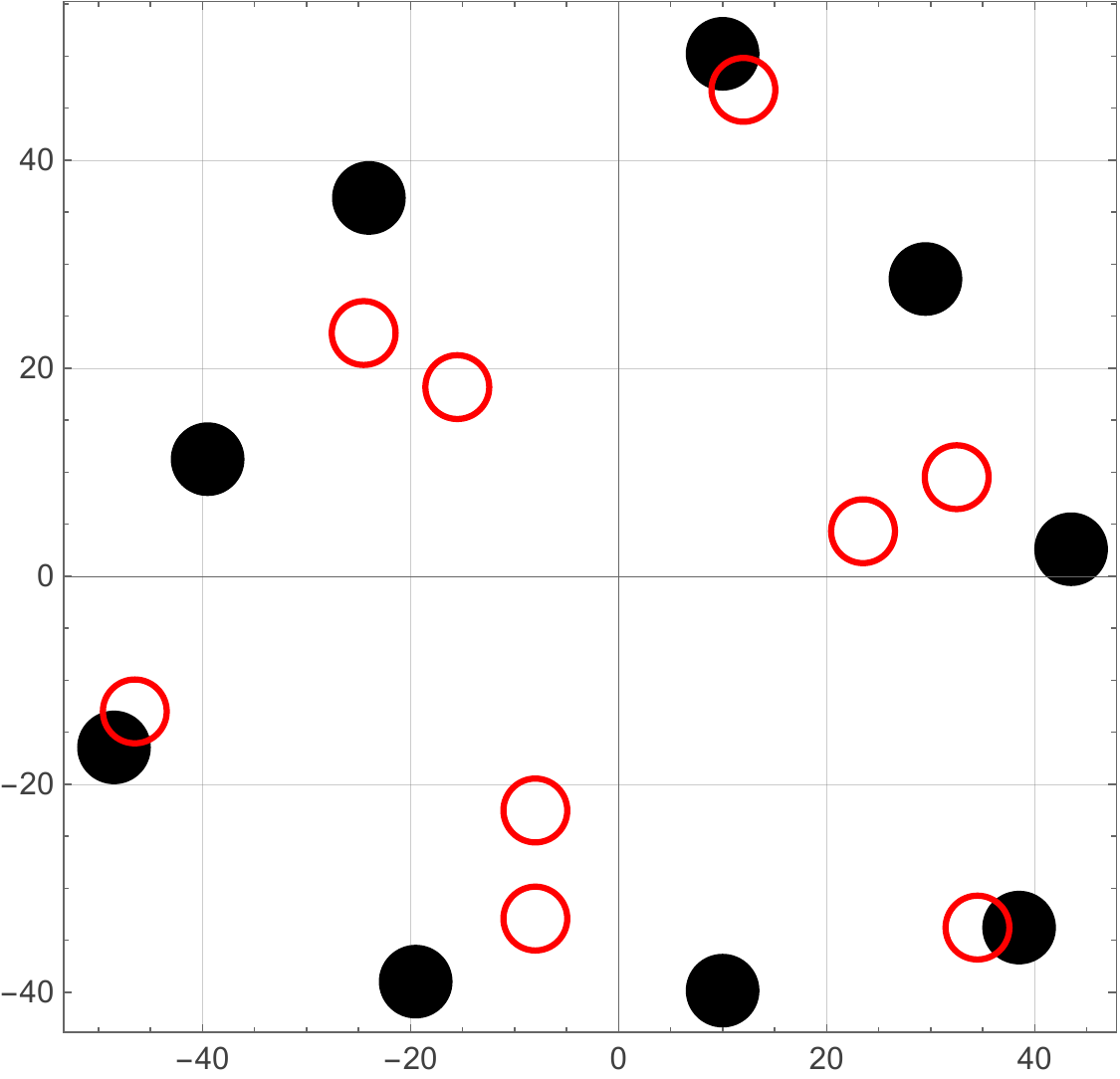} &
\includegraphics[width=\figwidth]{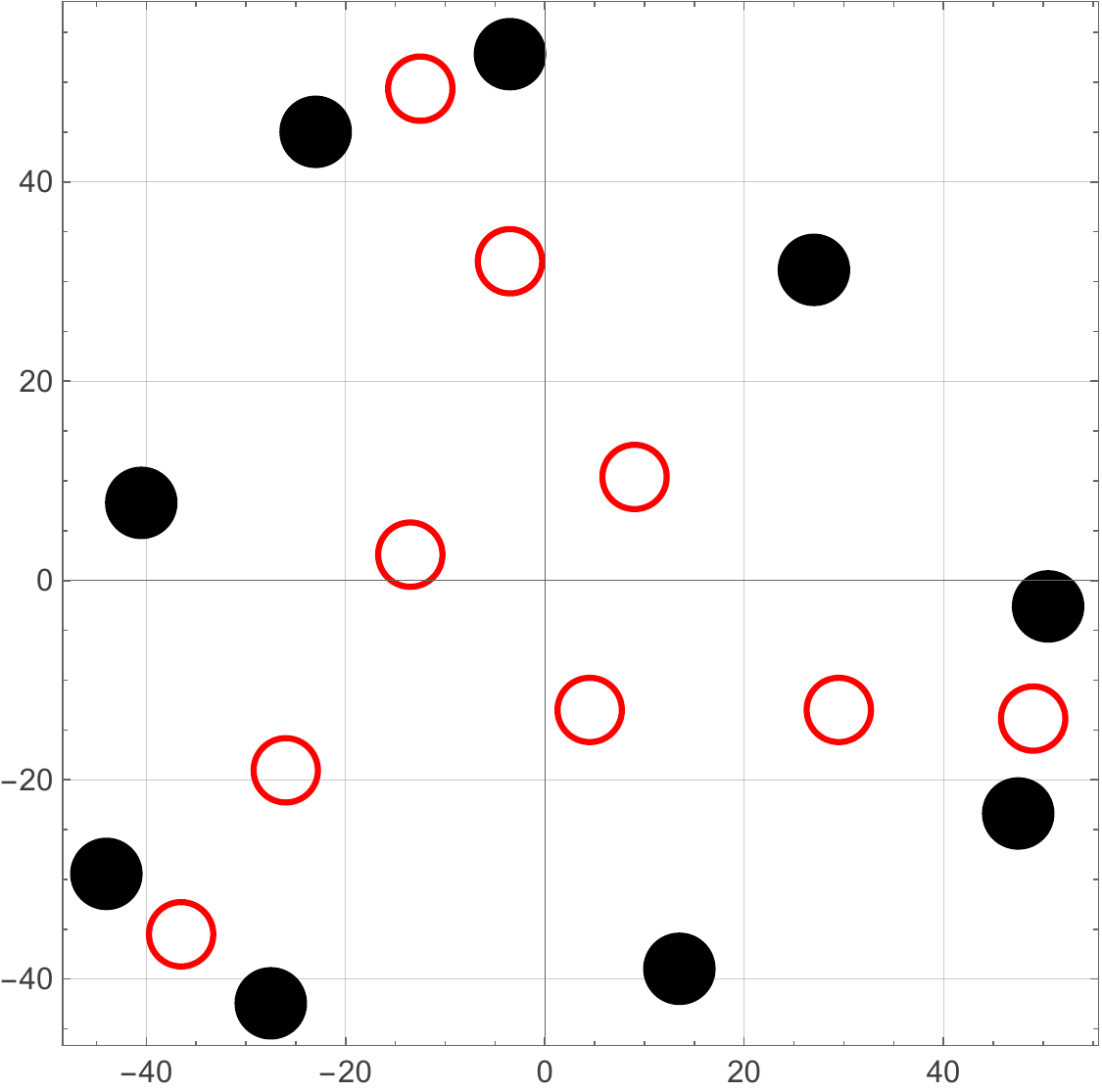}\\*
% 25
\begin{tabular}{c}
$40+2 \omega,45+17 \omega,-43-20 \omega$\\
$-42-6 \omega,39-12 \omega,55+19 \omega$
\end{tabular} &
% 26
\begin{tabular}{c}
$45+3 \omega,-33+13 \omega,-58-19 \omega$\\
$26+5 \omega,38+11 \omega,-54-15 \omega$
\end{tabular} &
% 27
\begin{tabular}{c}
$49-3 \omega,-36+9 \omega,34-27 \omega$\\
$-12+3 \omega,22-15 \omega,41-16 \omega$
\end{tabular}\\[\figjump]\hline\TS
28 & 29 & 30\\*
\includegraphics[width=\figwidth]{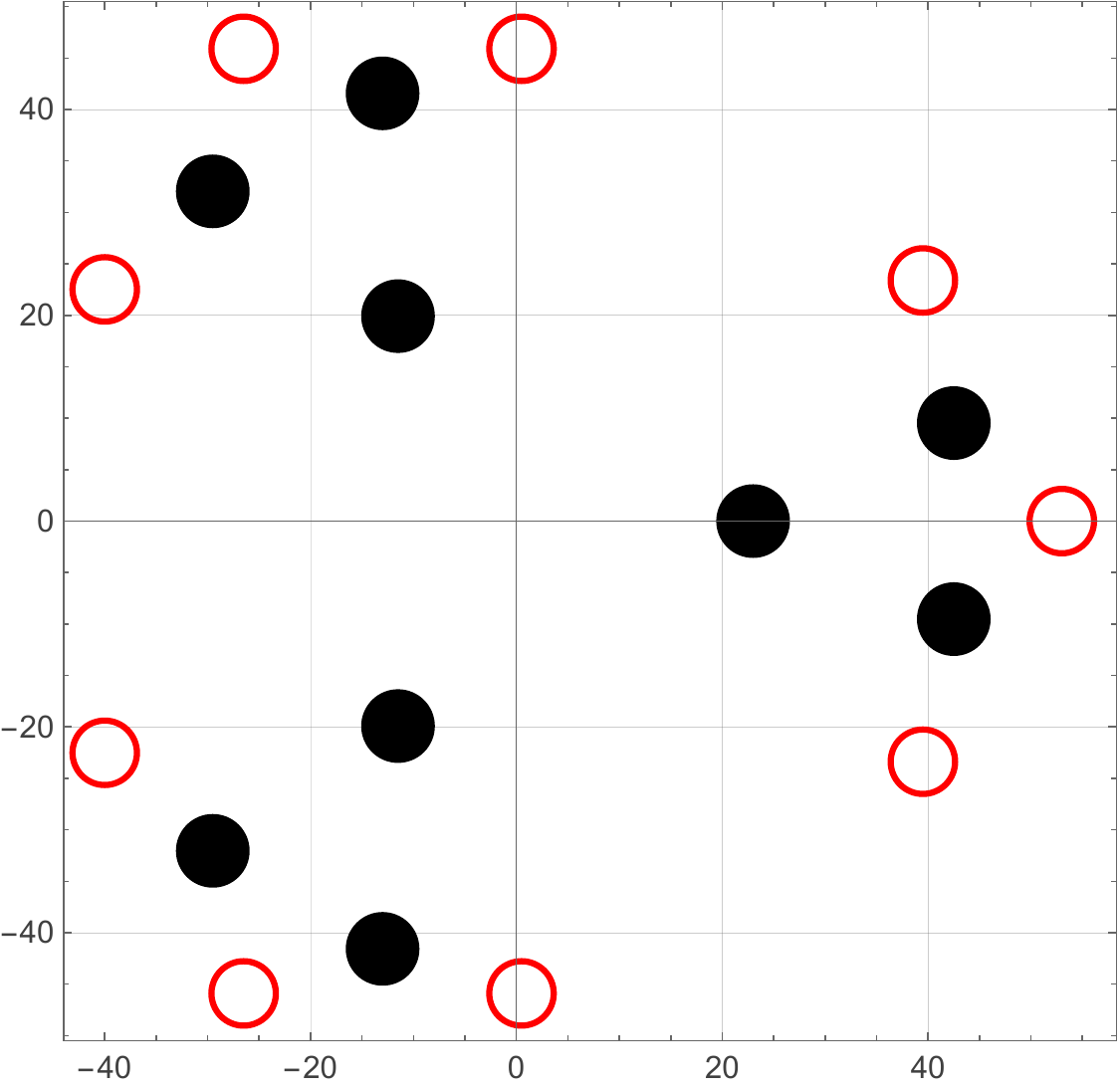} &
\includegraphics[width=\figwidth]{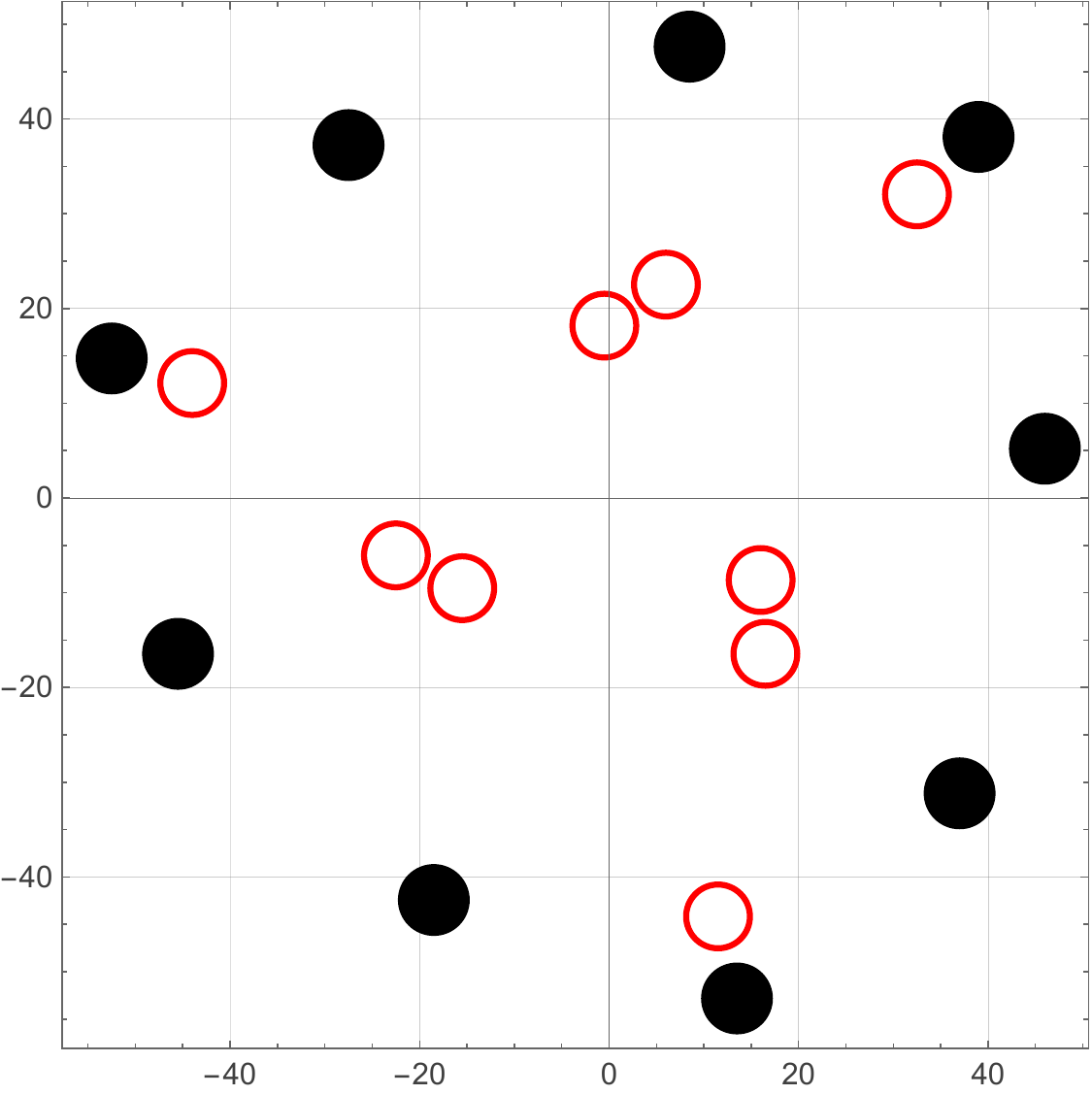} &
\includegraphics[width=\figwidth]{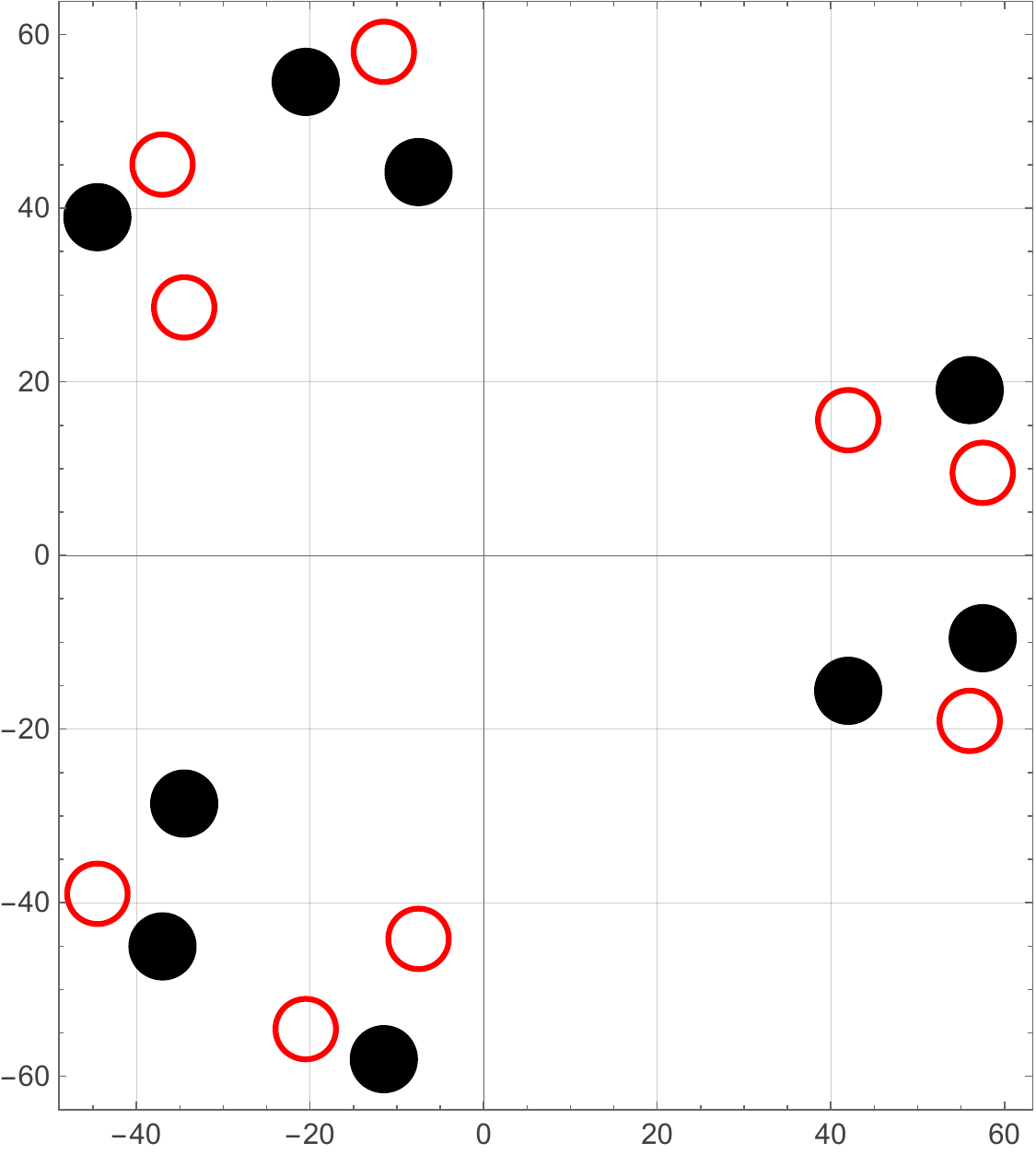}\\*
% 28
\begin{tabular}{c}
$23,37-11 \omega,48+11 \omega$\\
$53,-53-26 \omega,-27+26 \omega$
\end{tabular} &
% 29
\begin{tabular}{c}
$49+6 \omega,-44+17 \omega,-55-19 \omega$\\
$-26-7 \omega,11-10 \omega,-37+14 \omega$
\end{tabular} &
% 30
\begin{tabular}{c}
$52-11 \omega,33-18 \omega,67+22 \omega$\\
$63+11 \omega,51+18 \omega,45-22 \omega$
\end{tabular}\\[\figjump]\hline\TS
31 & 32 & 33\\*
\includegraphics[width=\figwidth]{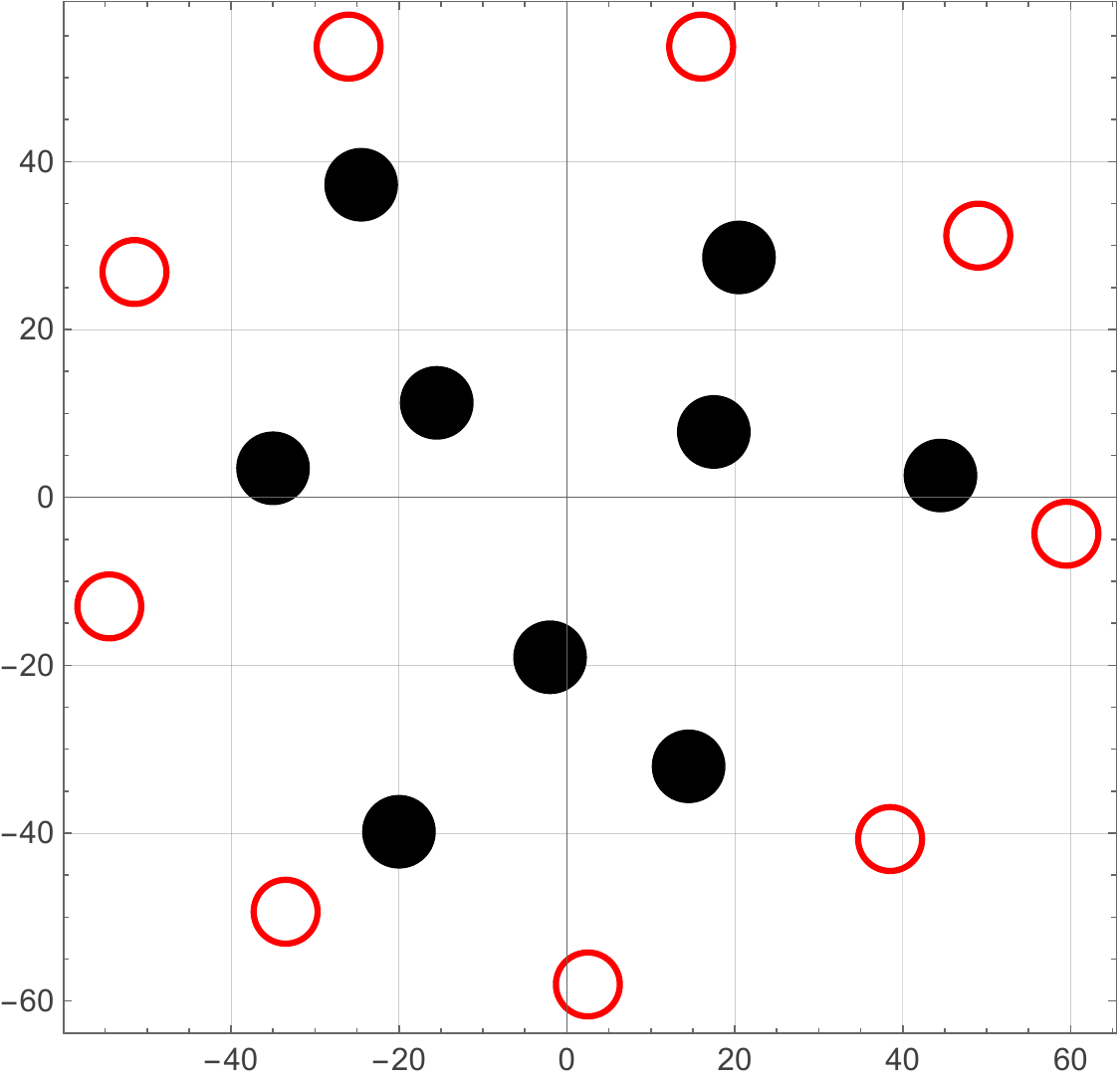} &
\includegraphics[width=\figwidth]{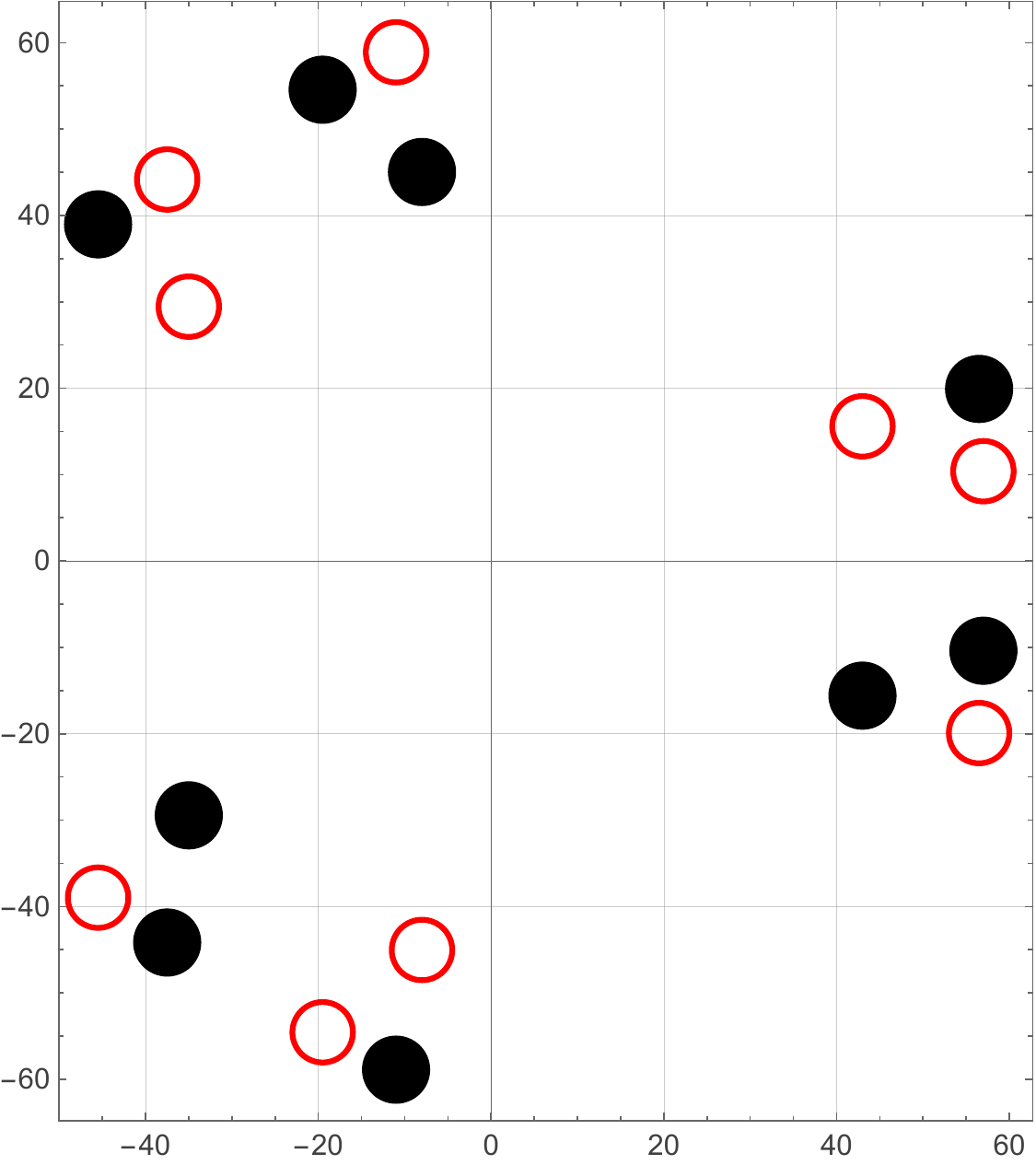} &
\includegraphics[width=\figwidth]{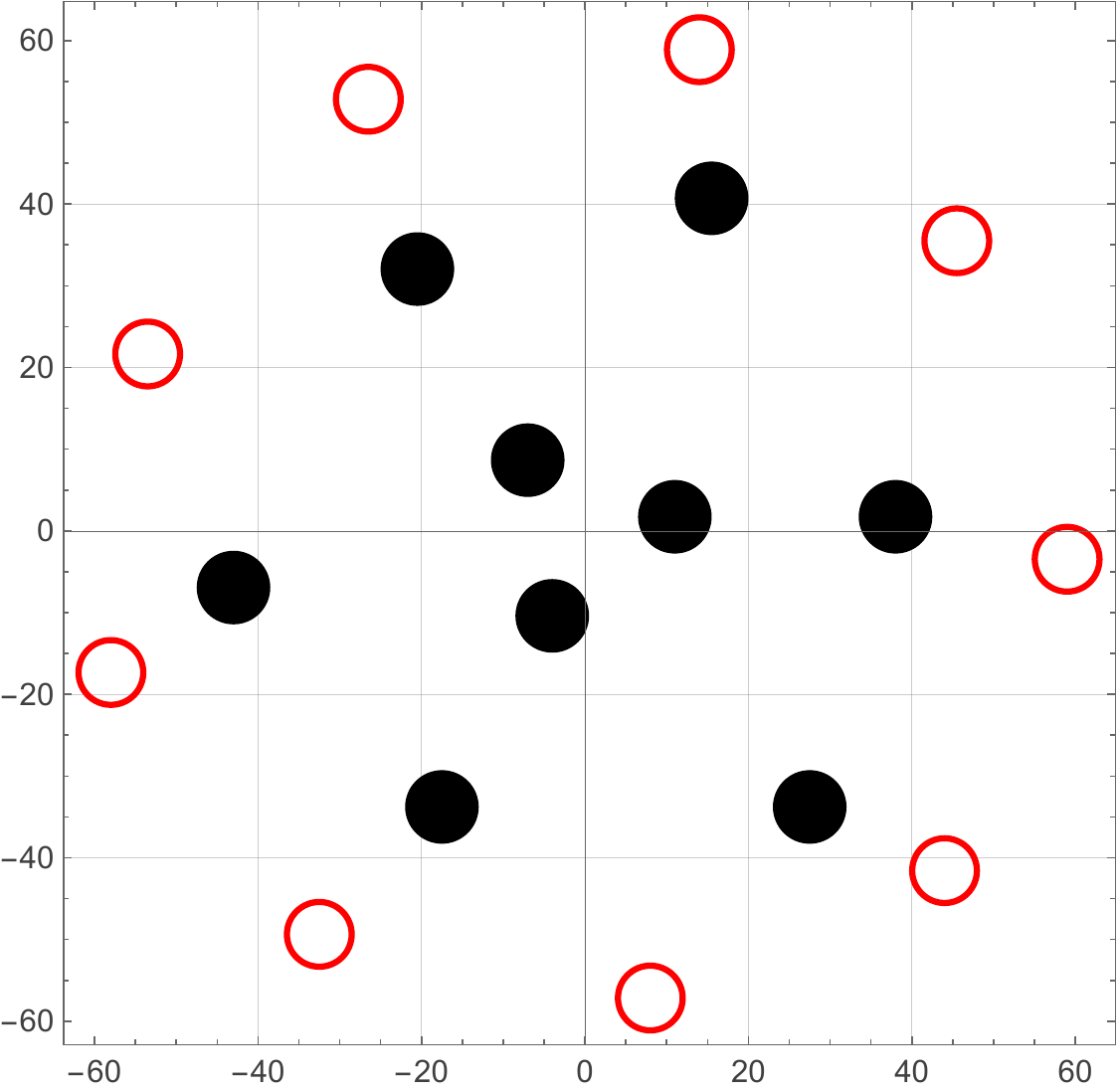}\\*
% 31
\begin{tabular}{c}
$46+3 \omega,-33+4 \omega,22+9 \omega$\\
$57-5 \omega,-62-15 \omega,-36+31 \omega$
\end{tabular} &
% 32
\begin{tabular}{c}
$51-12 \omega,34-18 \omega,68+23 \omega$\\
$63+12 \omega,52+18 \omega,45-23 \omega$
\end{tabular} &
% 33
\begin{tabular}{c}
$12+2 \omega,39+2 \omega,-47-8 \omega$\\
$57-4 \omega,-68-20 \omega,-41+25 \omega$
\end{tabular}\\[\figjump]\hline\TS
34 & 35 & 36\\*
\includegraphics[width=\figwidth]{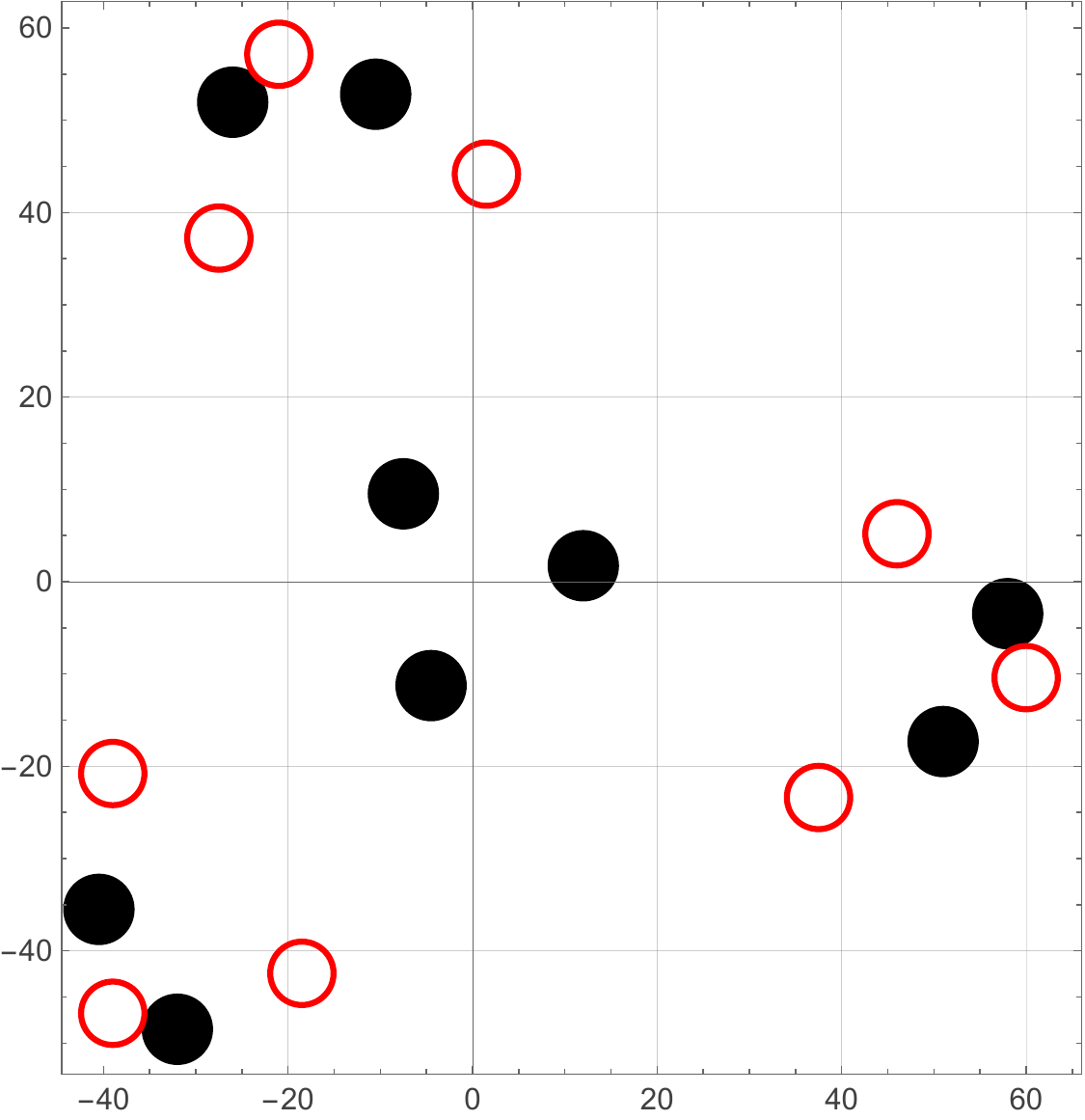} &
\includegraphics[width=\figwidth]{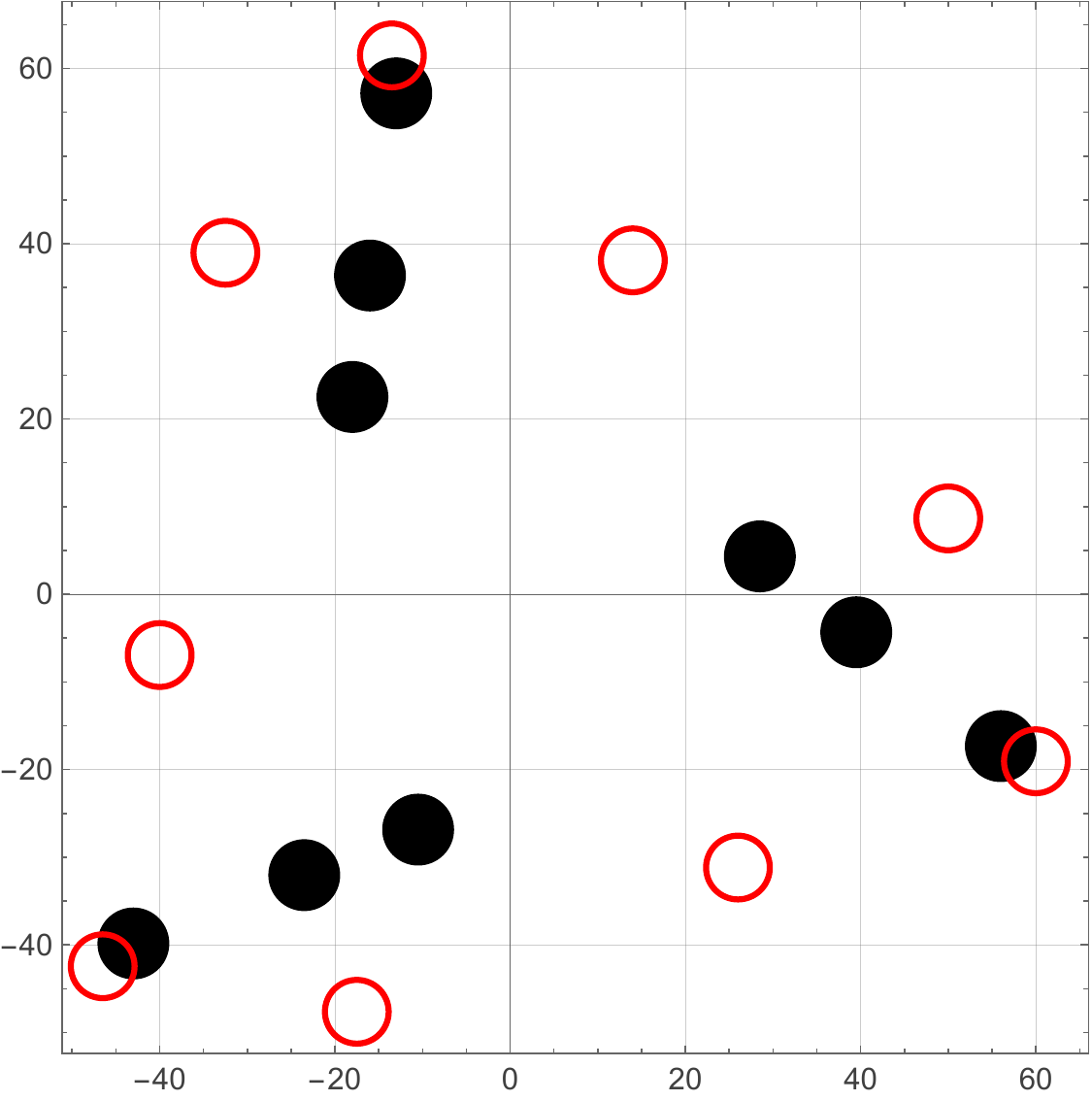} &
\includegraphics[width=\figwidth]{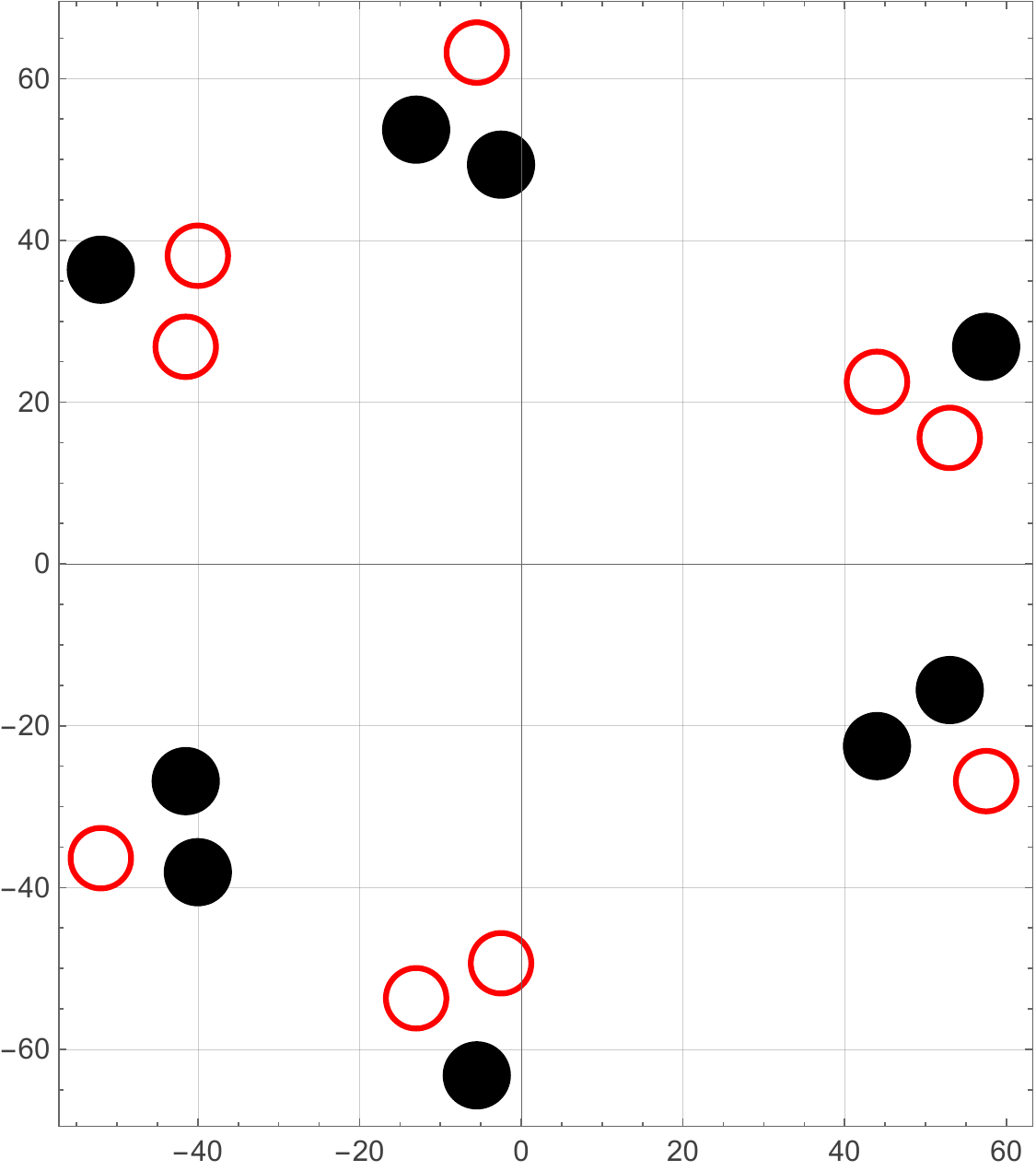}\\
% 34
\begin{tabular}{c}
$13+2 \omega,56-4 \omega,41-20 \omega$\\*
$49+6 \omega,54-12 \omega,-51-24 \omega$
\end{tabular} &
% 35
\begin{tabular}{c}
$37-5 \omega,31+5 \omega,46-20 \omega$\\
$-44-8 \omega,55+10 \omega,49-22 \omega$
\end{tabular} &
% 36
\begin{tabular}{c}
$44-18 \omega,31-26 \omega,73+31 \omega$\\
$62+18 \omega,57+26 \omega,42-31 \omega$
\end{tabular}\\[\figjump]\hline\TS
37 & 38 & 39\\*
\includegraphics[width=\figwidth]{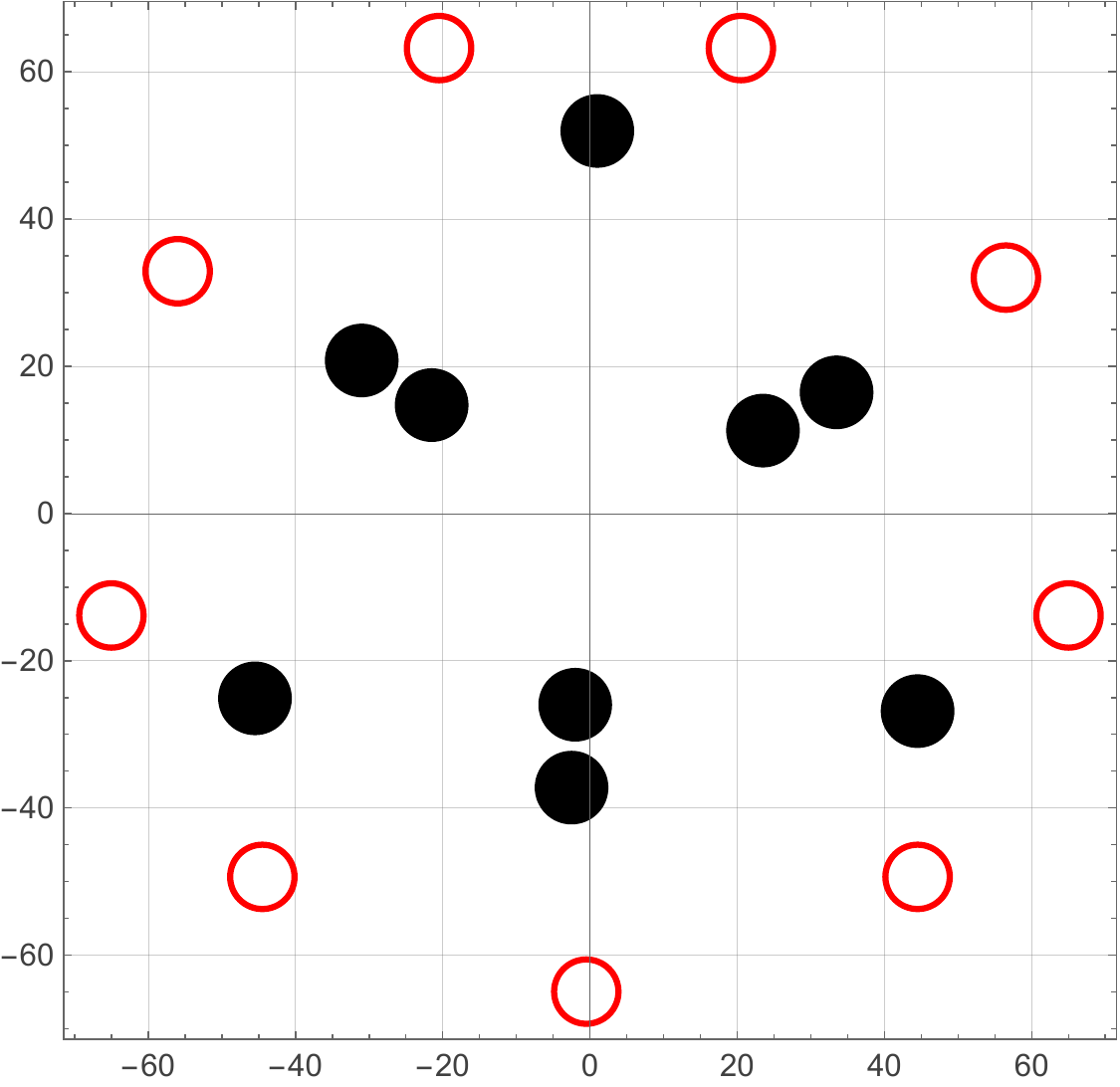} &
\includegraphics[width=\figwidth]{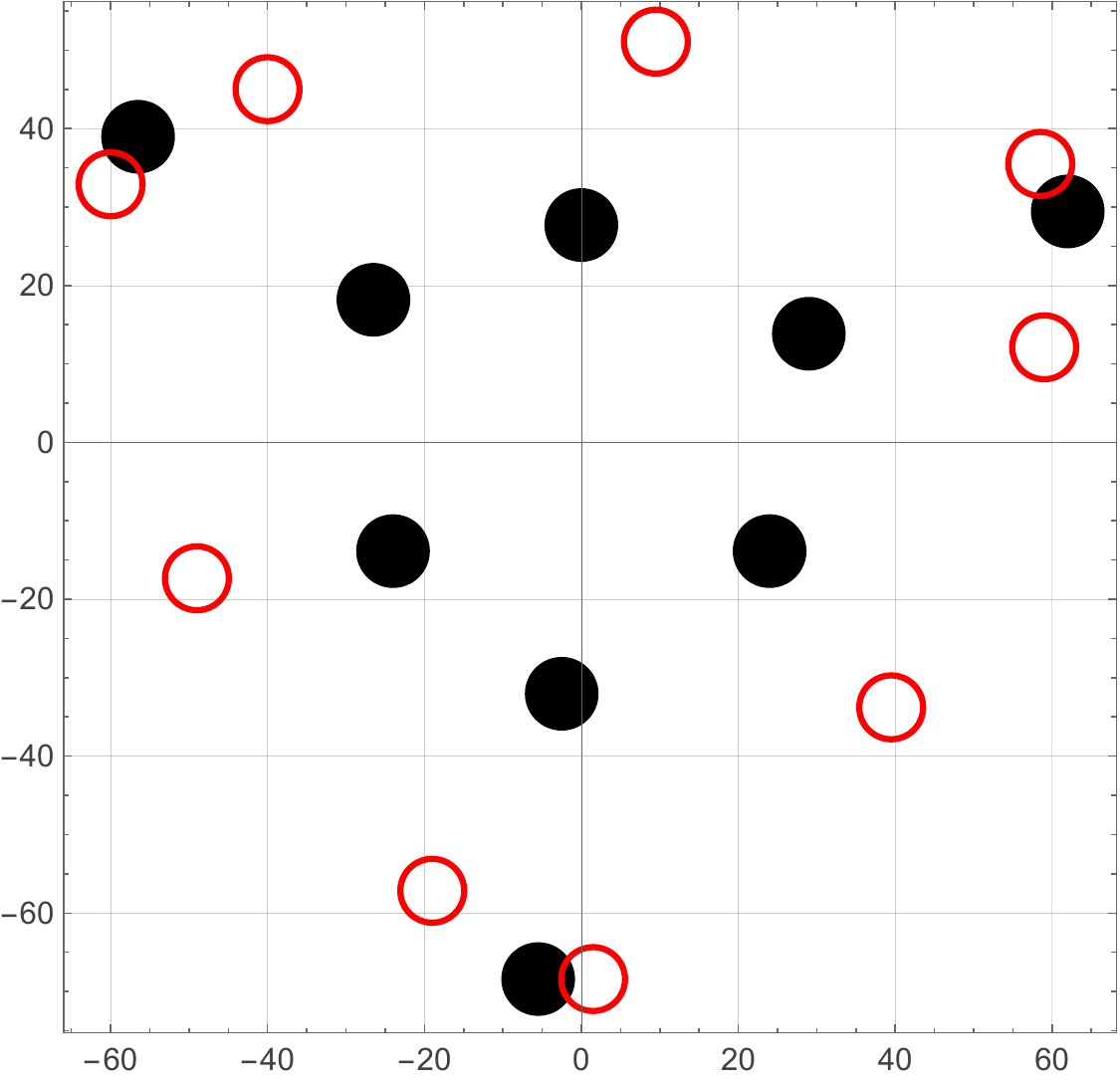} &
\includegraphics[width=\figwidth]{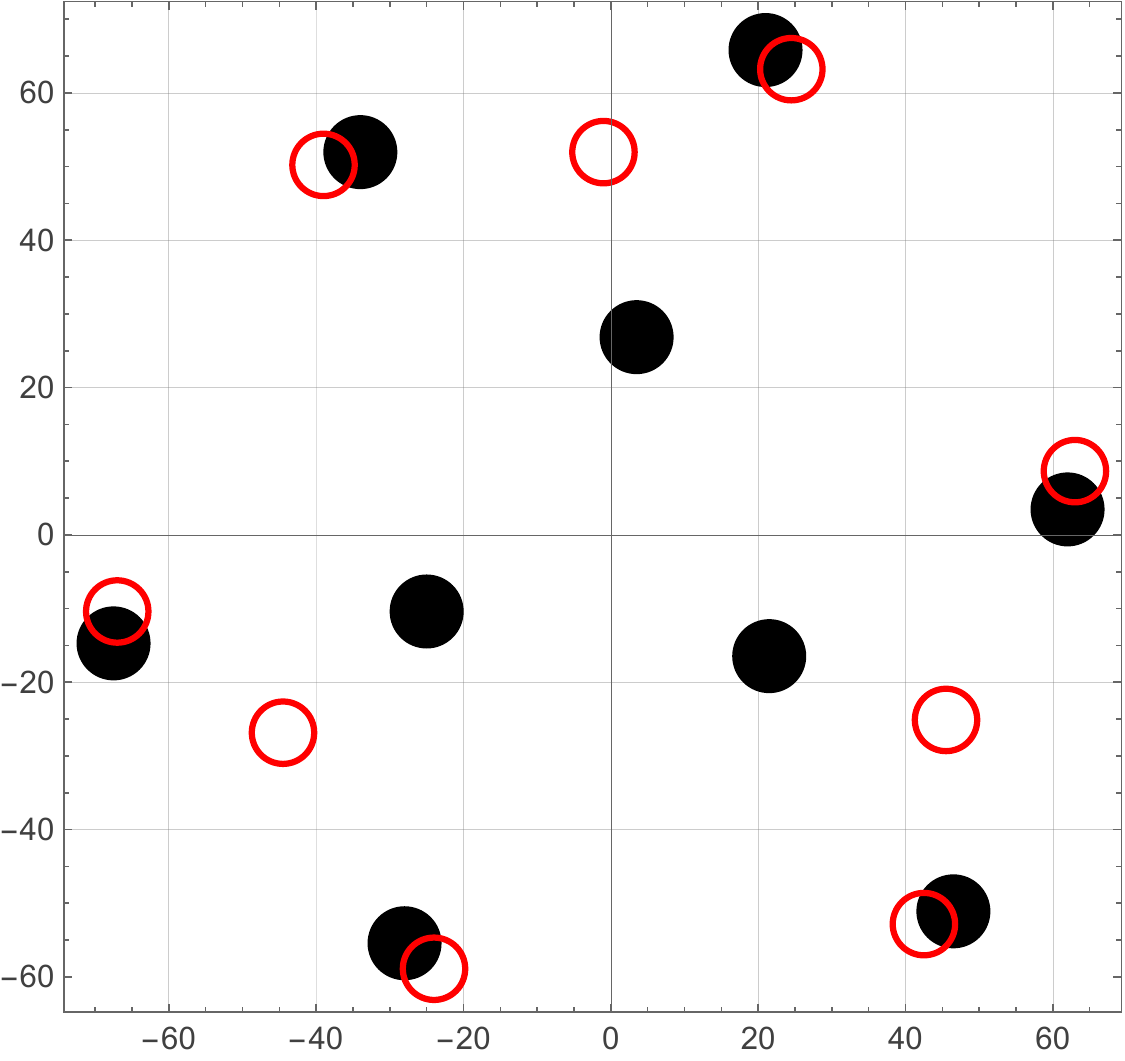}\\*
% 37
\begin{tabular}{c}
$30+13 \omega,43+19 \omega,-60-29 \omega$\\
$-73-16 \omega,57-16 \omega,75+37 \omega$
\end{tabular} &
% 38
\begin{tabular}{c}
$16+32 \omega,37+16 \omega,79+34 \omega$\\
$66+14 \omega,-59-20 \omega,-41+38 \omega$
\end{tabular} &
% 39
\begin{tabular}{c}
$64+4 \omega,-31-12 \omega,-76-17 \omega$\\
$68+10 \omega,-73-12 \omega,31-29 \omega$
\end{tabular}\\[\figjump]\hline\TS
40 & 41 & 42\\*
\includegraphics[width=\figwidth]{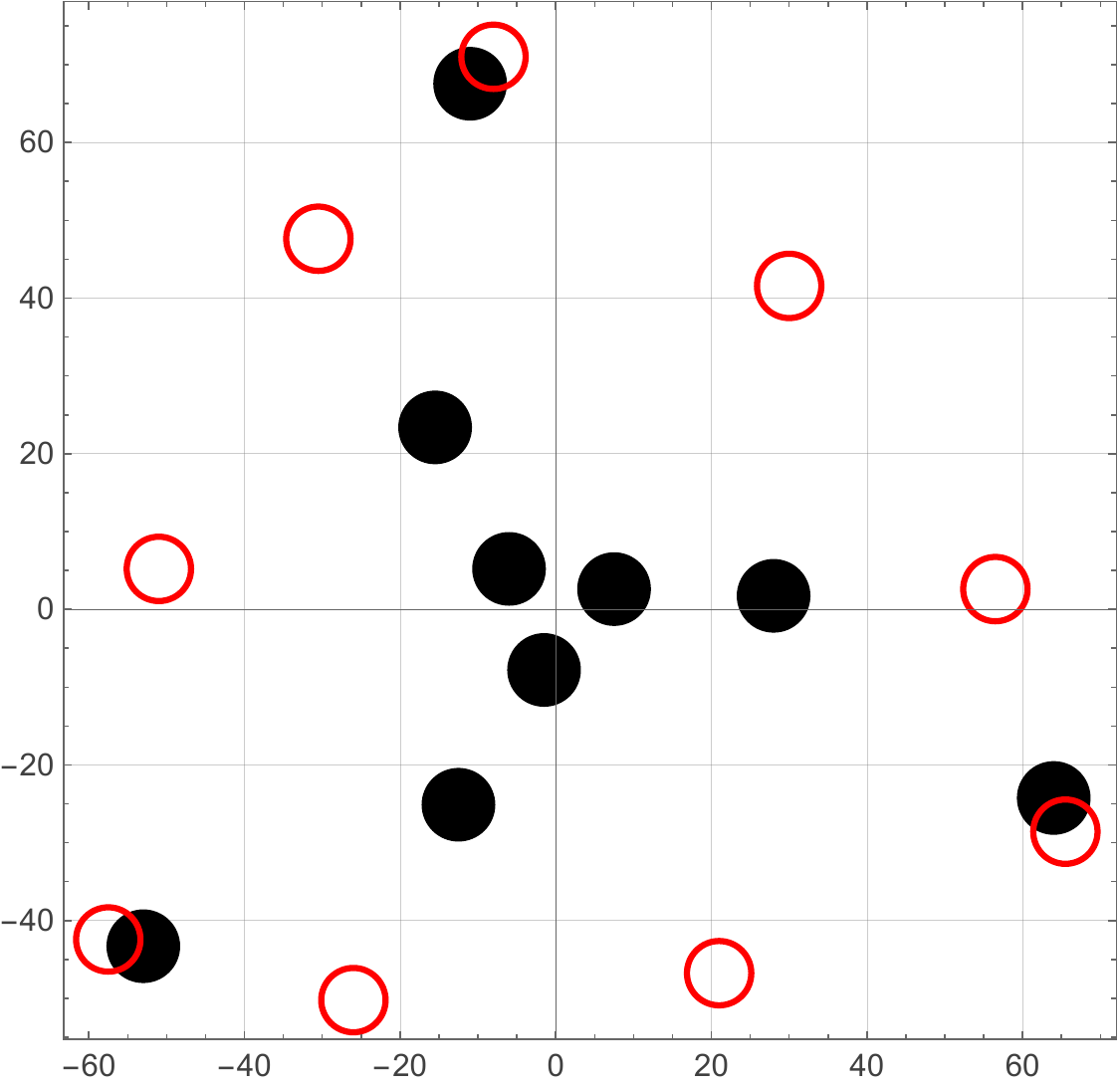} &
\includegraphics[width=\figwidth]{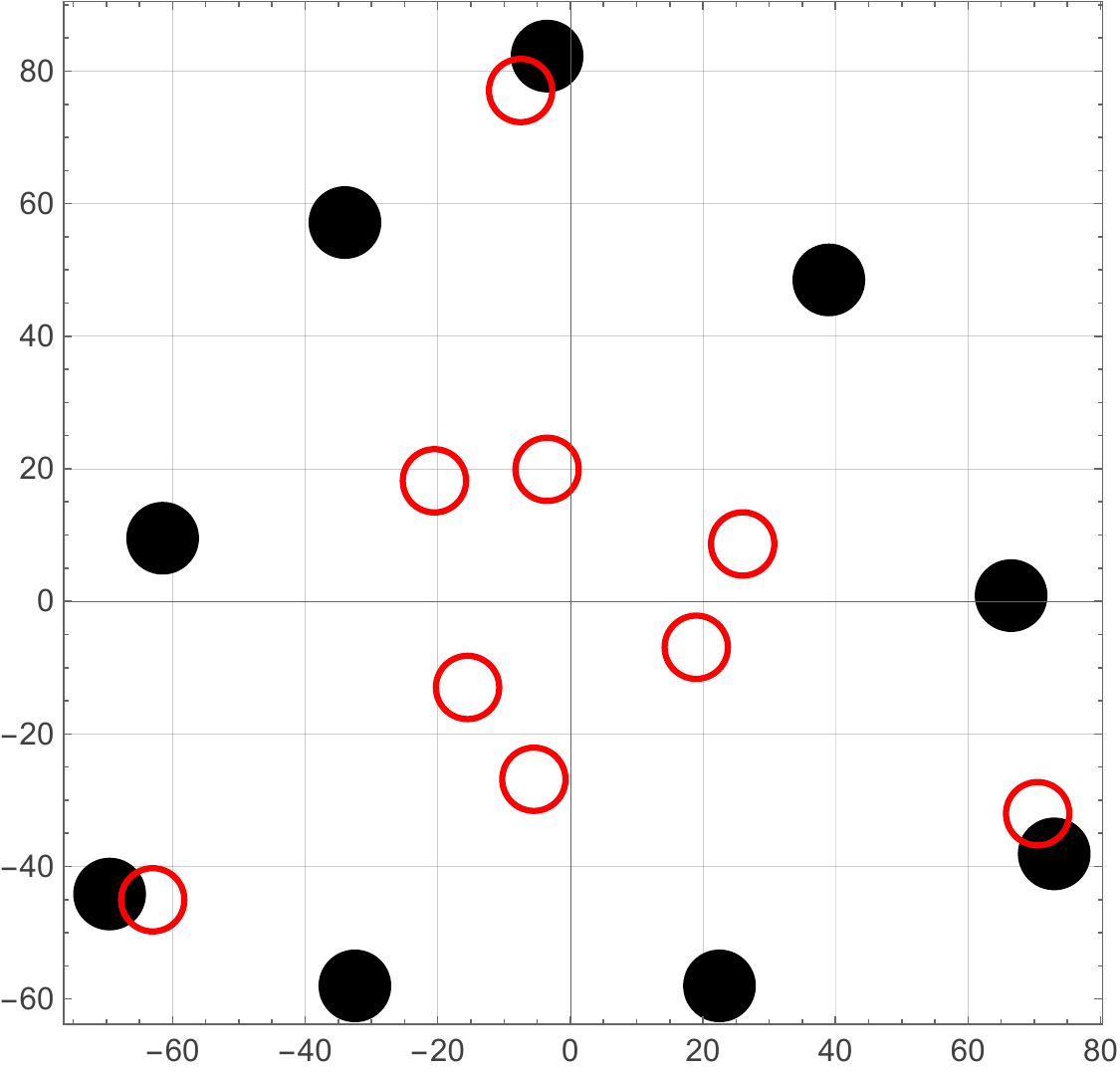} &
\includegraphics[width=\figwidth]{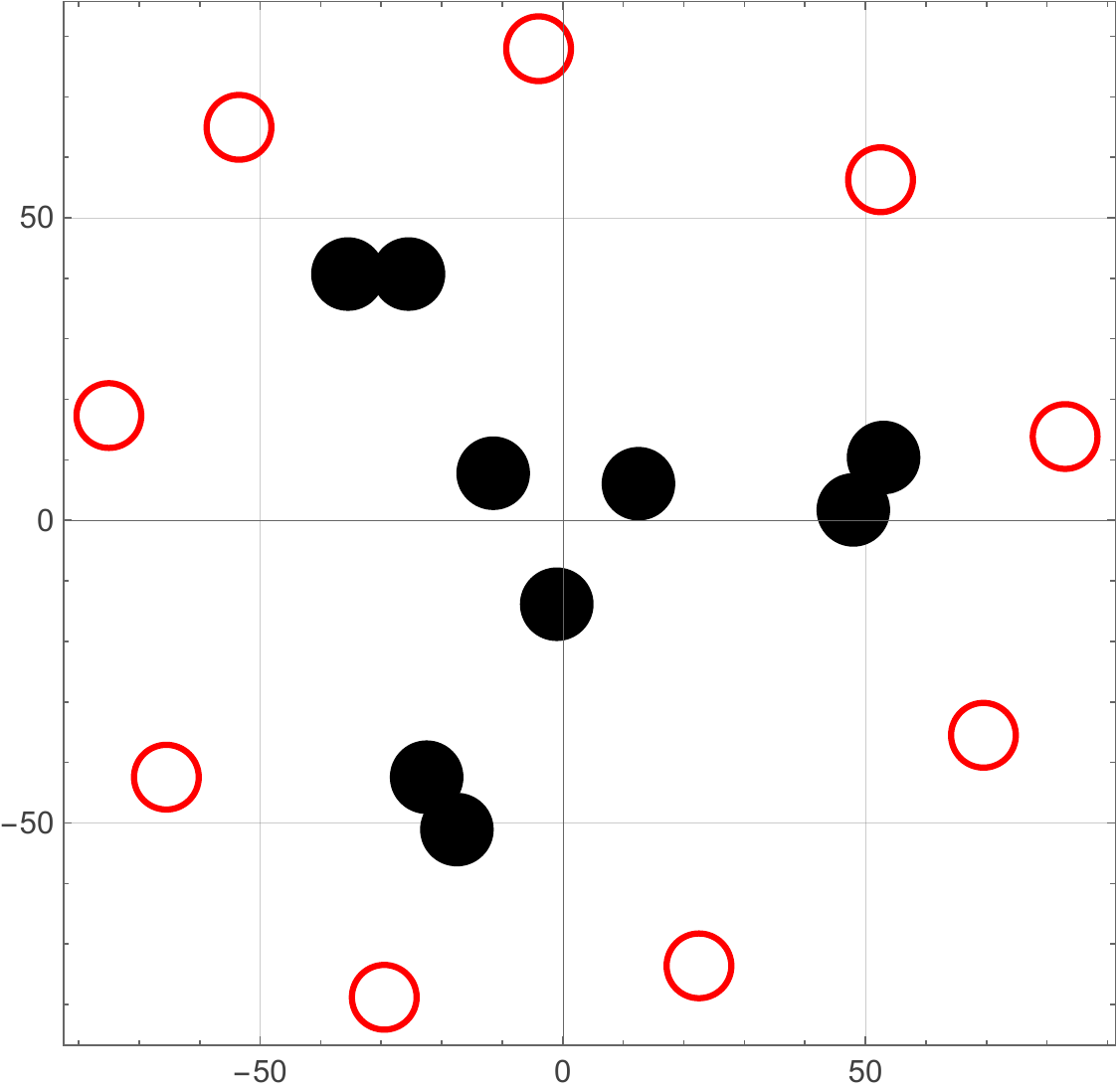}\\*
% 40
\begin{tabular}{c}
$29+2 \omega,9+3 \omega,50-28 \omega$\\
$58+3 \omega,-48+6 \omega,49-33 \omega$
\end{tabular} &
% 41
\begin{tabular}{c}
$67+\omega,-56+11 \omega,51-44 \omega$\\
$15-8 \omega,31+10 \omega,52-37 \omega$
\end{tabular} &
% 42
\begin{tabular}{c}
$49+2 \omega,16+7 \omega,59+12 \omega$\\
$91+16 \omega,-65+20 \omega,49-41 \omega$
\end{tabular}\\[\figjump]\hline\TS
43 & 44 & 45\\*
\includegraphics[width=\figwidth]{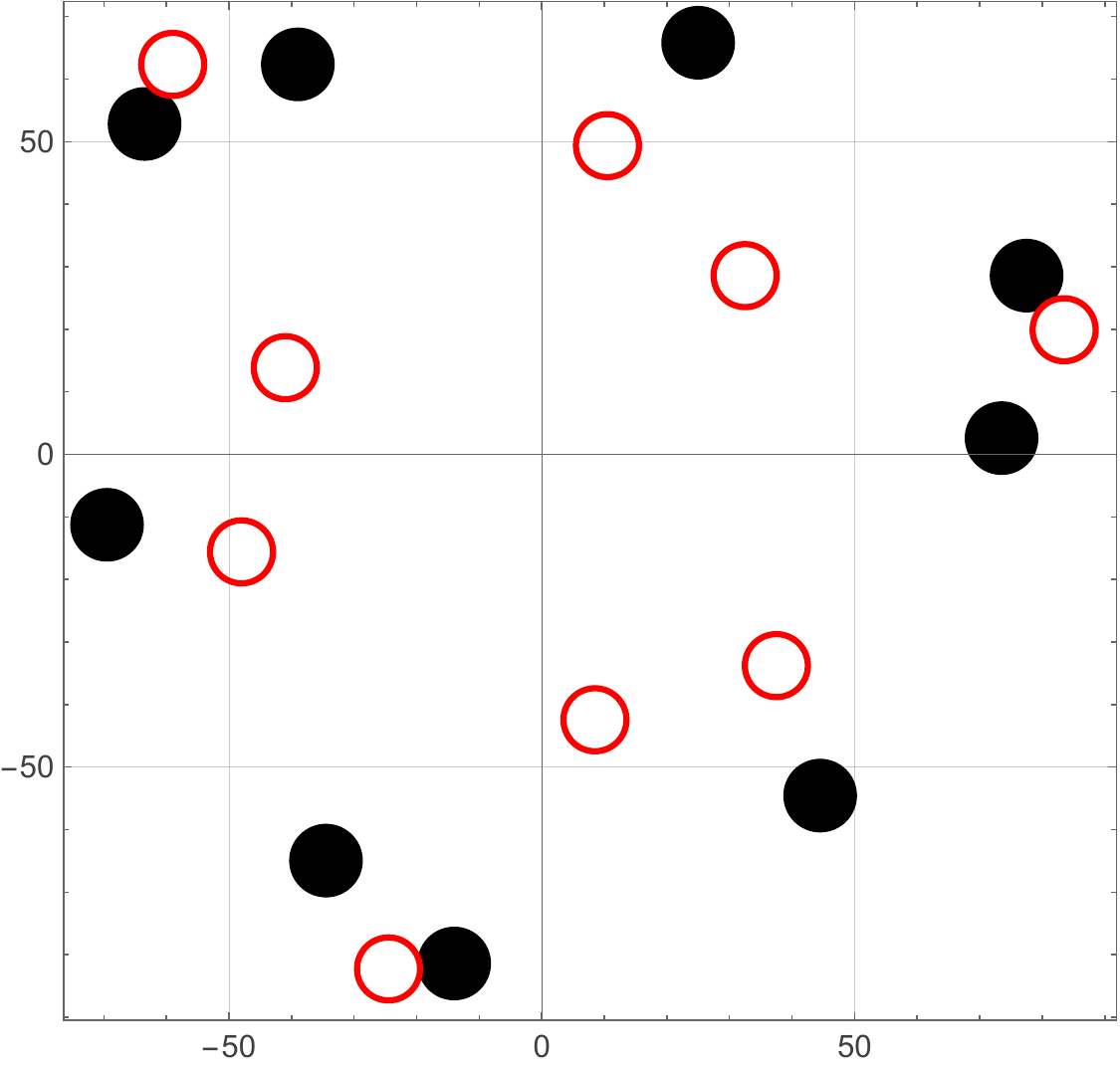} &
\includegraphics[width=\figwidth]{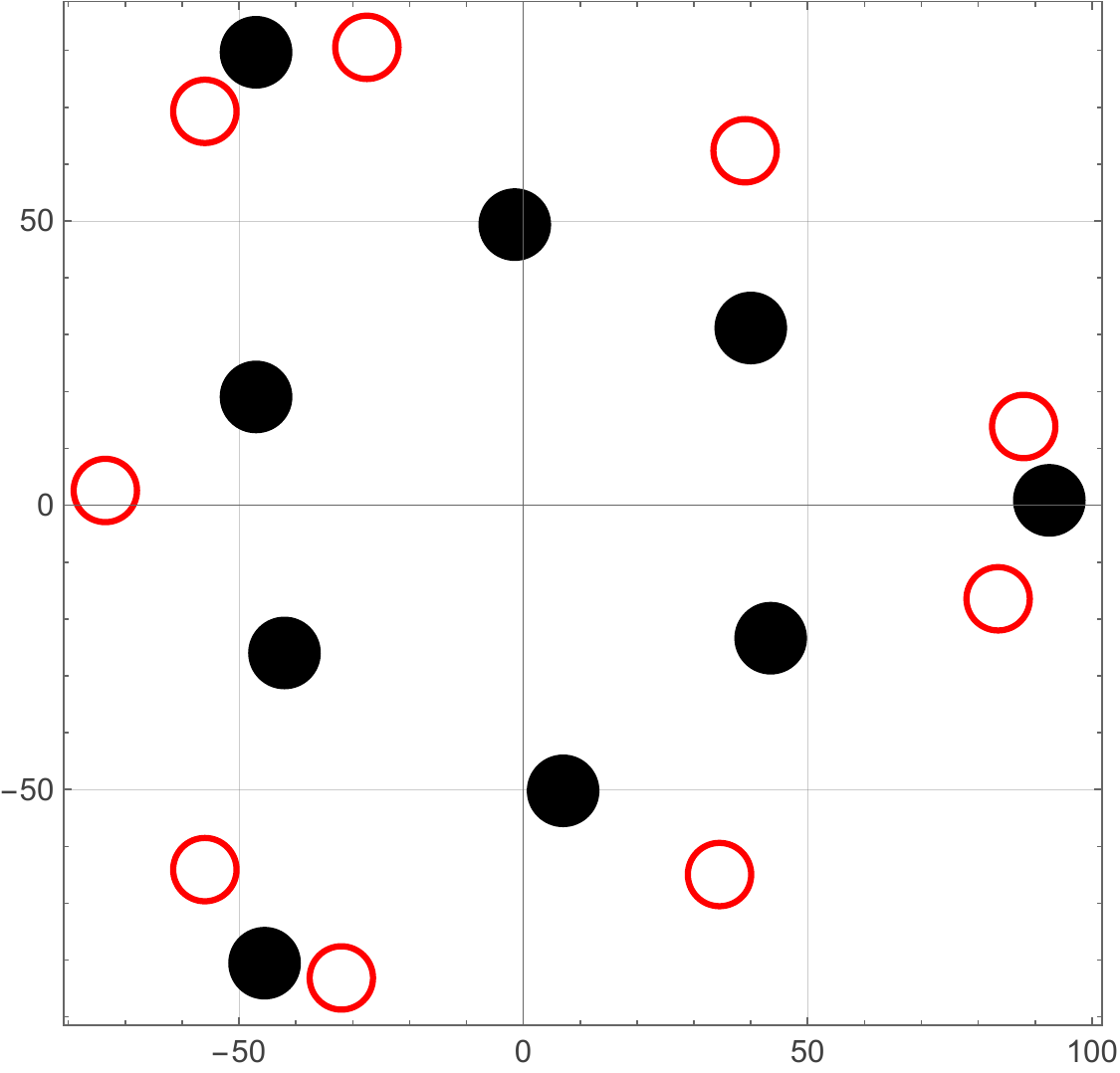} &
\includegraphics[width=\figwidth]{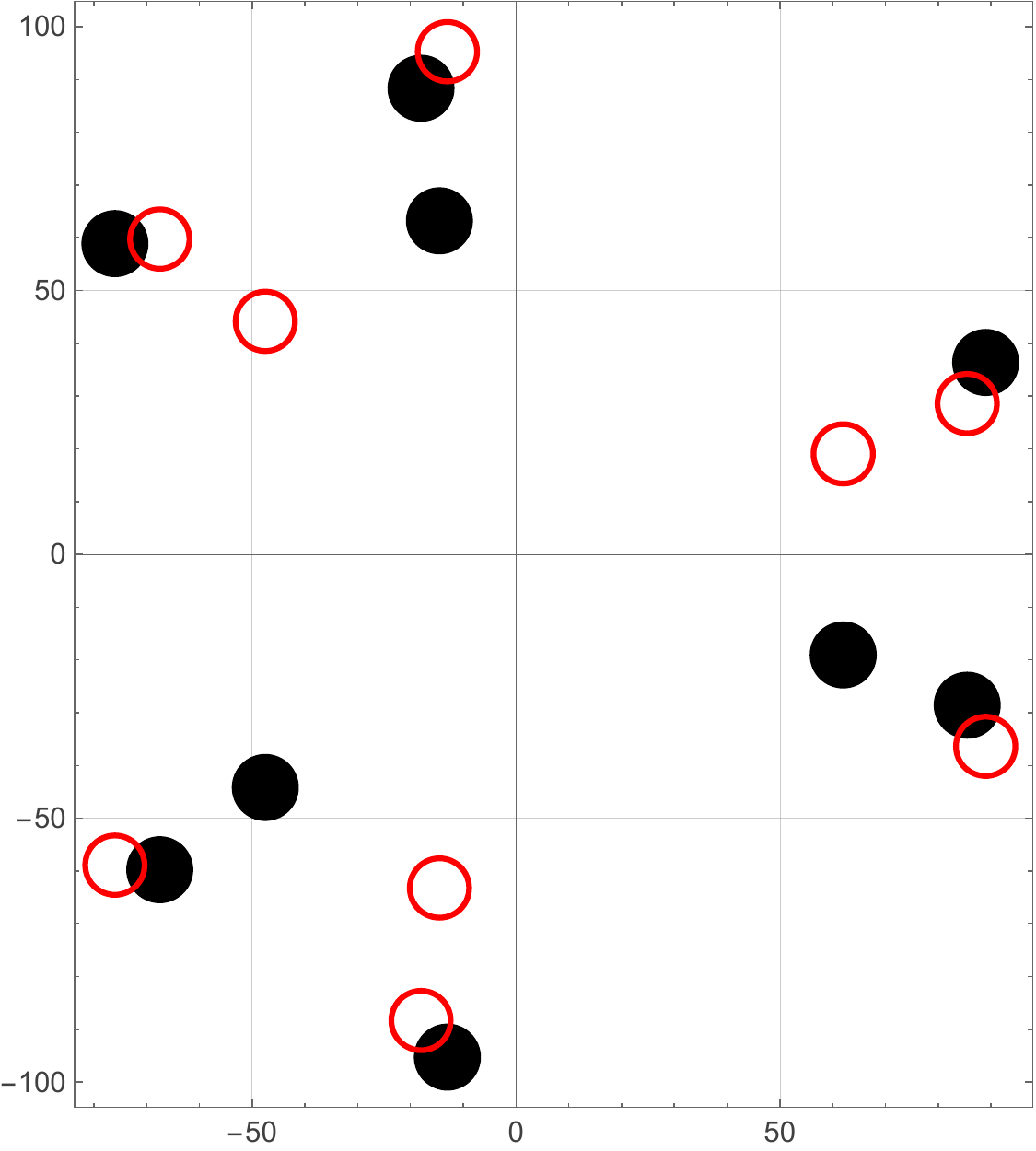}\\*
% 43
\begin{tabular}{c}
$75+3 \omega,-76-13 \omega,94+33 \omega$\\
$-33+16 \omega,-57-18 \omega,95+23 \omega$
\end{tabular} &
% 44
\begin{tabular}{c}
$93+\omega,-36+22 \omega,30-27 \omega$\\
$-72+3 \omega,96+16 \omega,74-19 \omega$
\end{tabular} &
% 45
\begin{tabular}{c}
$51-22 \omega,69-33 \omega,110+42 \omega$\\
$73+22 \omega,102+33 \omega,68-42 \omega$
\end{tabular}\\[\figjump]\hline\TS
46 & 47 & 48\\*
\includegraphics[width=\figwidth]{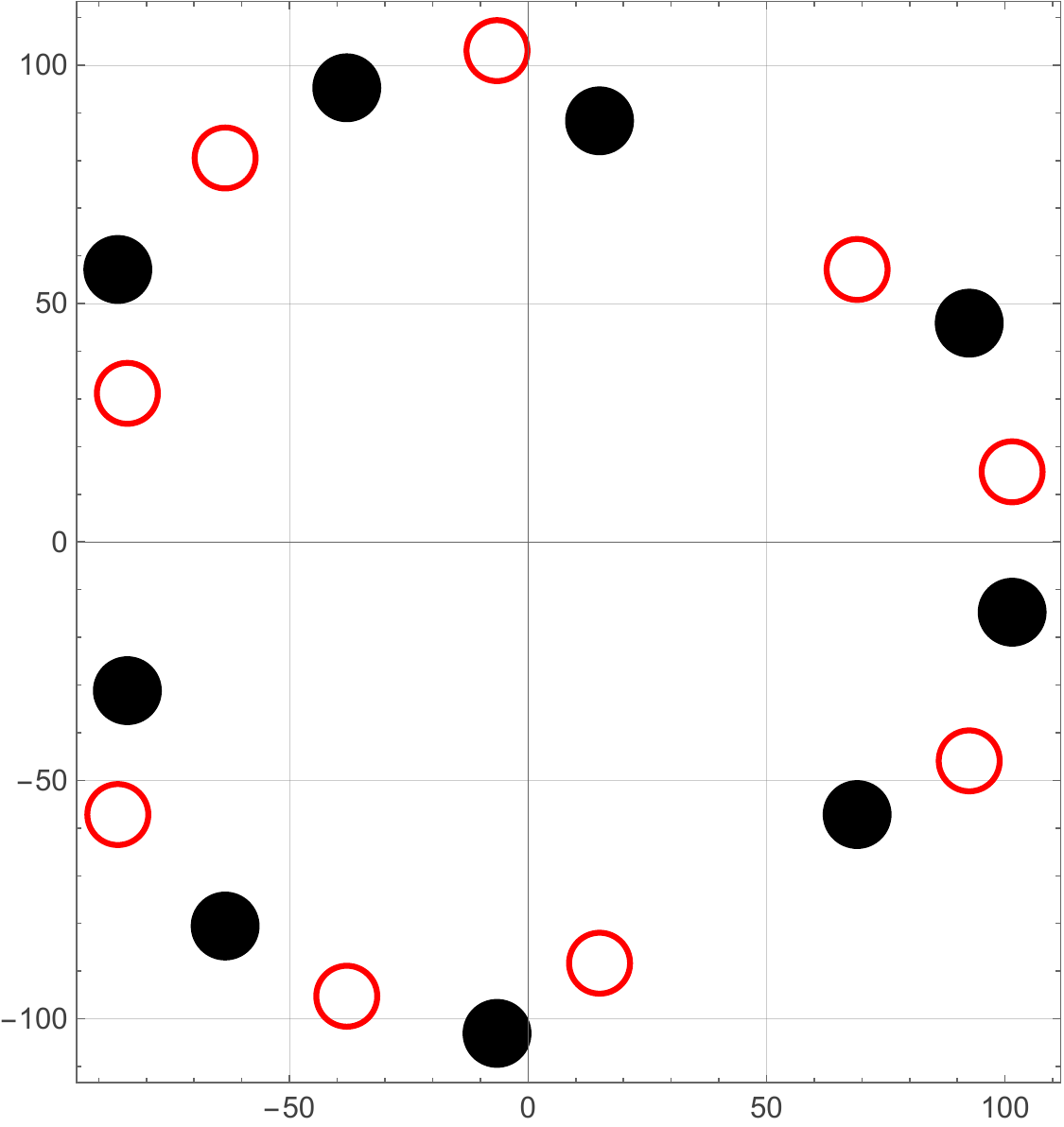} &
\includegraphics[width=\figwidth]{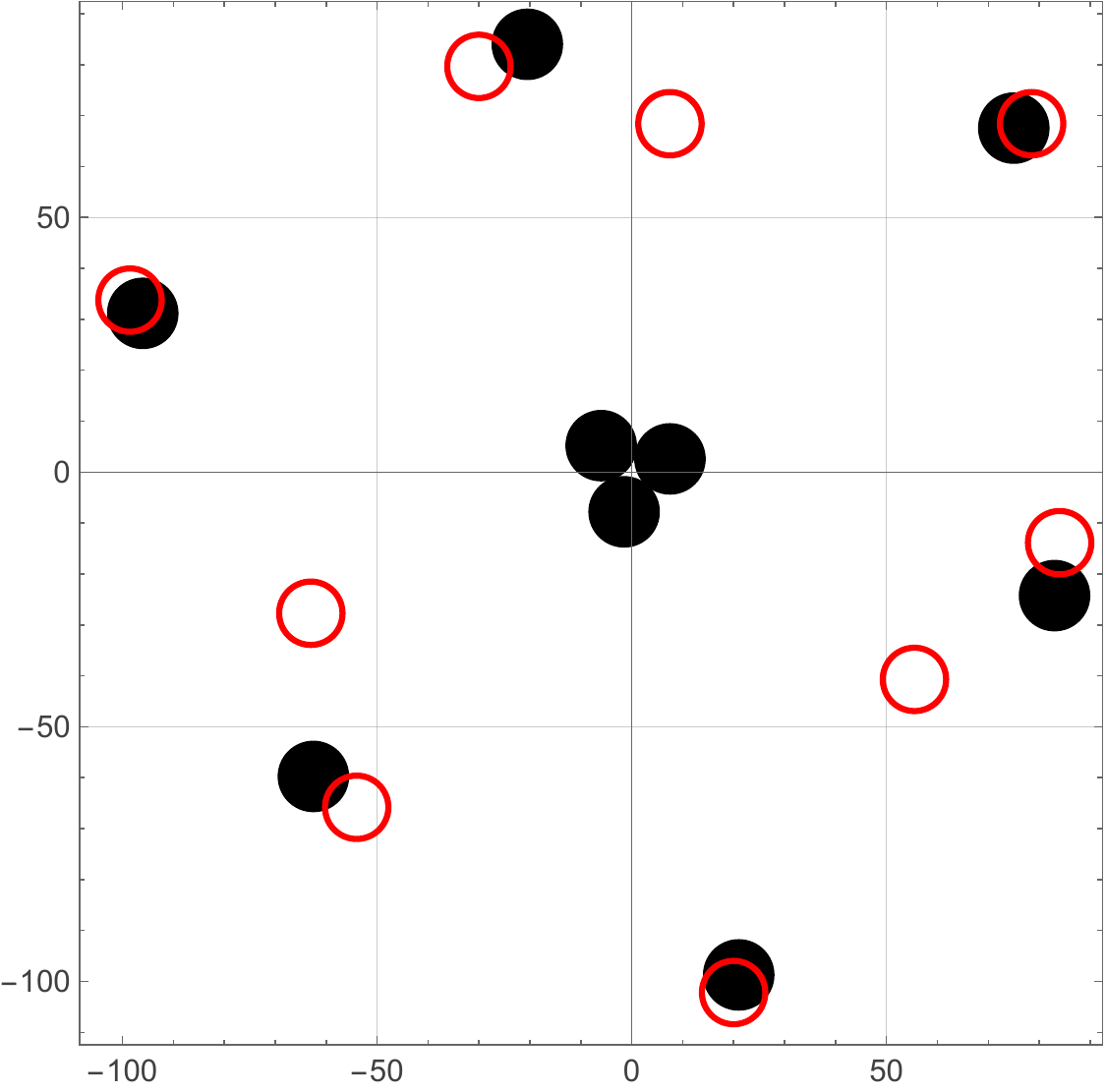} &
\includegraphics[width=\figwidth]{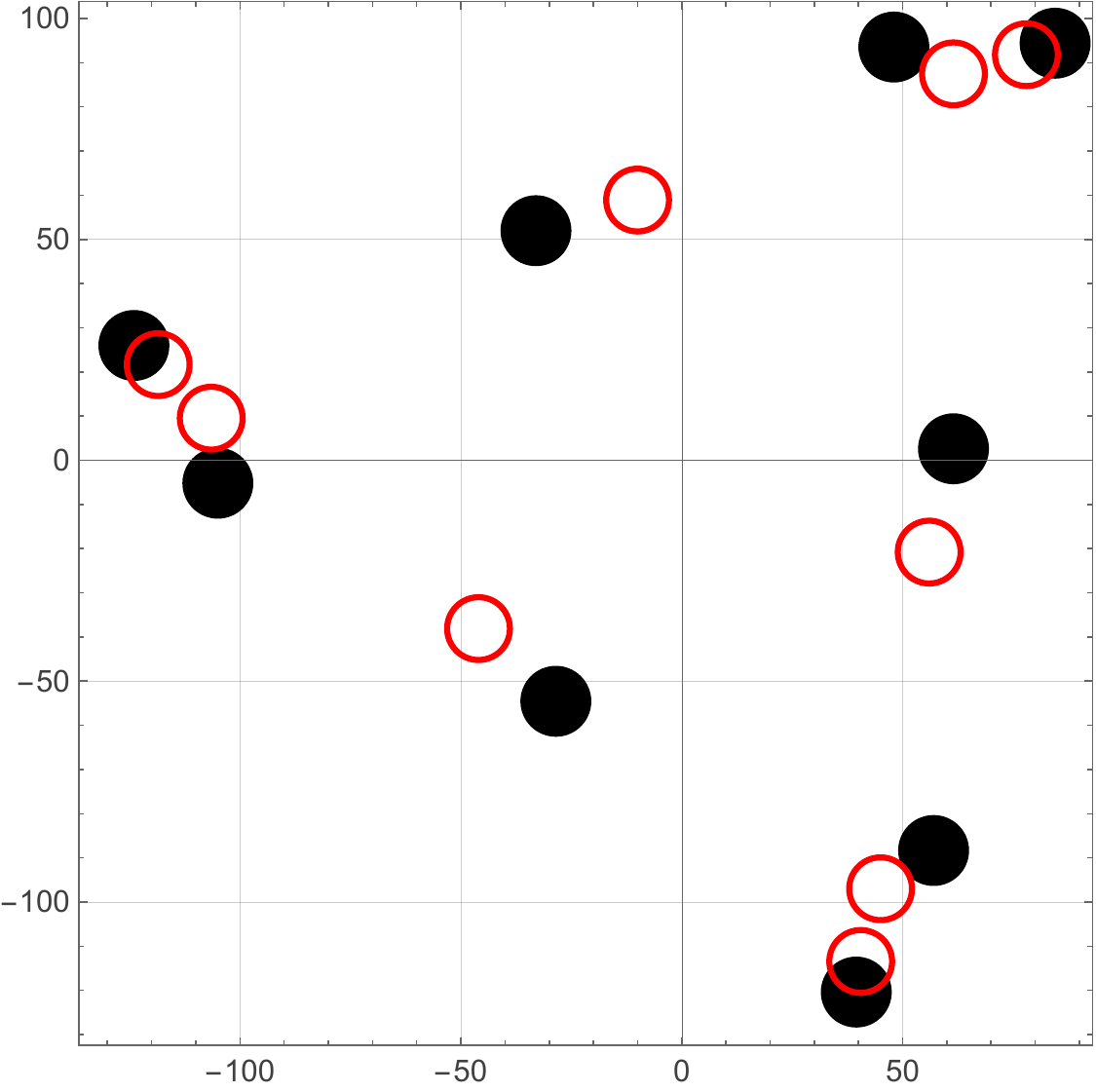}\\*
% 46
\begin{tabular}{c}
$93-17 \omega,-102-36 \omega,119+53 \omega$\\
$110+17 \omega,-66+36 \omega,66-53 \omega$
\end{tabular} &
% 47
\begin{tabular}{c}
$9+3 \omega,69-28 \omega,-78+36 \omega$\\
$76-16 \omega,-79-32 \omega,-79+39 \omega$
\end{tabular} &
% 48
\begin{tabular}{c}
$63+3 \omega,-108-6 \omega,-109+30 \omega$\\
$-101+11 \omega,44-24 \omega,-106+25 \omega$
\end{tabular}\\[\figjump]\hline\TS
49 & 50 & 51\\*
\includegraphics[width=\figwidth]{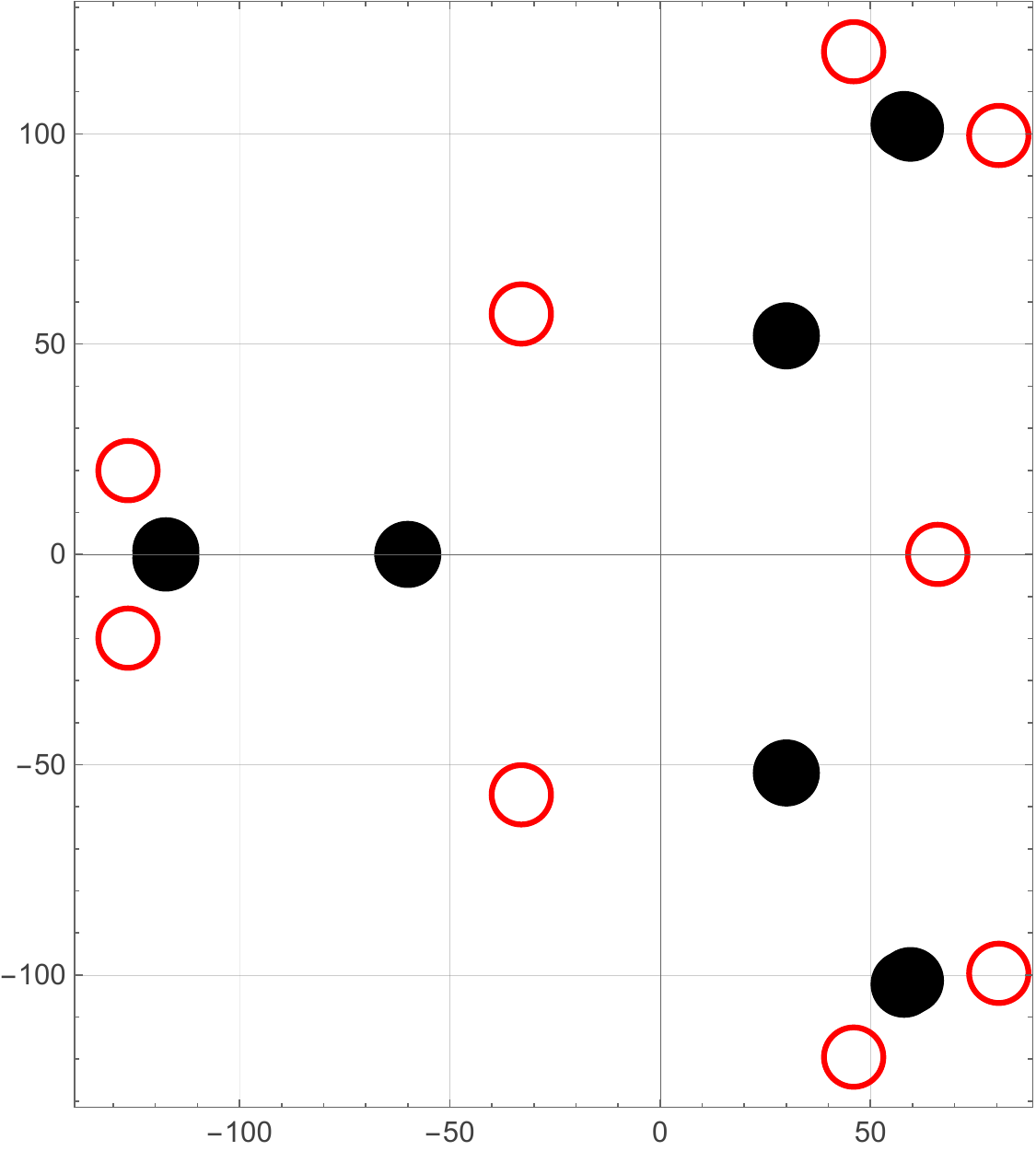} &
\includegraphics[width=\figwidth]{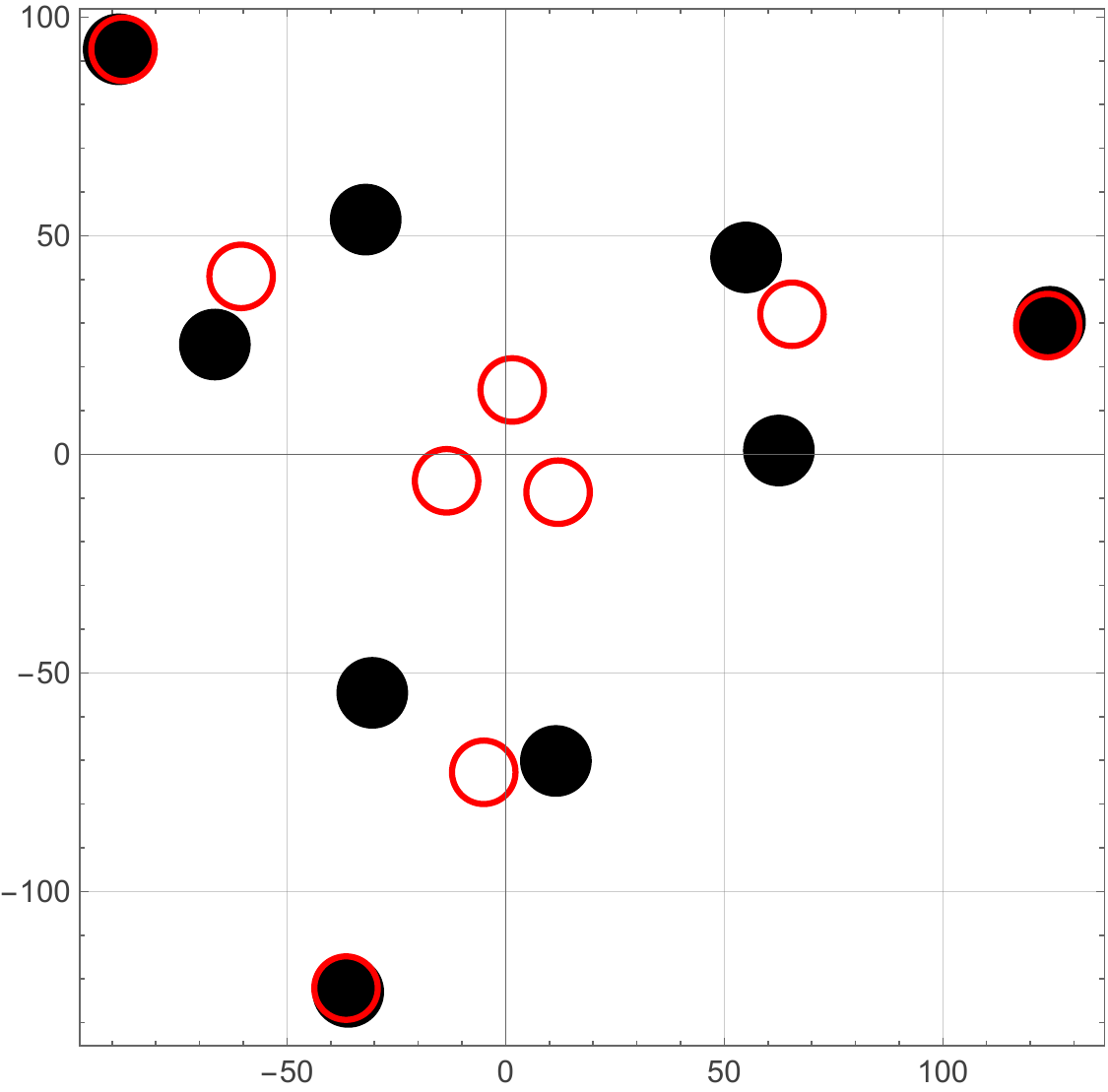} &
\includegraphics[width=\figwidth]{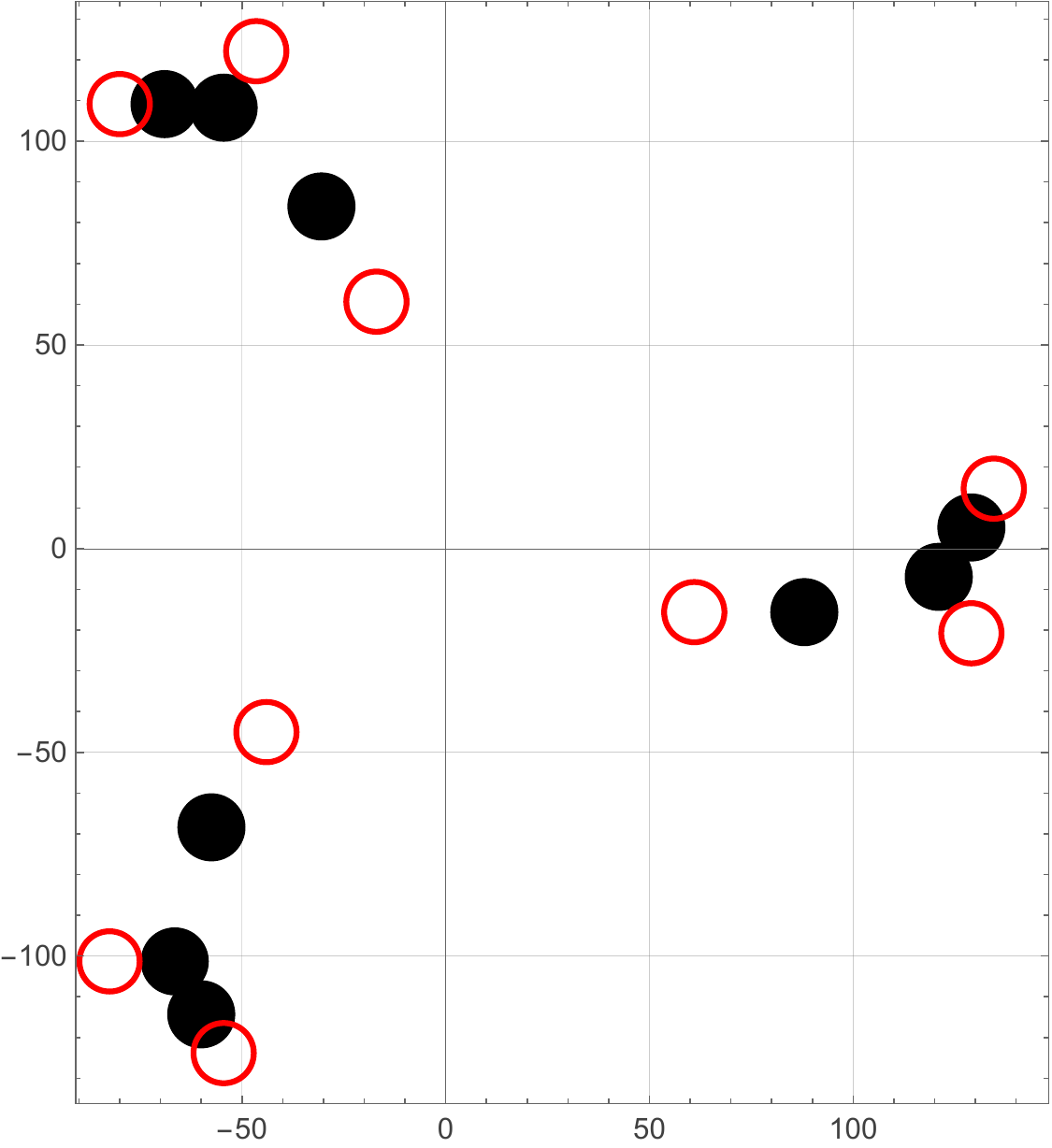}\\*
% 49
\begin{tabular}{c}
$-60,-118-\omega,-117+\omega$\\
$66,-138-23 \omega,-115+23 \omega$
\end{tabular} &
% 50
\begin{tabular}{c}
$63+\omega,-52+29 \omega,142+35 \omega$\\
$-17-7 \omega,141+34 \omega,84+37 \omega$
\end{tabular} &
% 51
\begin{tabular}{c}
$132+6 \omega,117-8 \omega,79-18 \omega$\\
$143+17 \omega,52-18 \omega,117-24 \omega$
\end{tabular}\\[\figjump]\hline\TS
52 & 53 & 54\\*
\includegraphics[width=\figwidth]{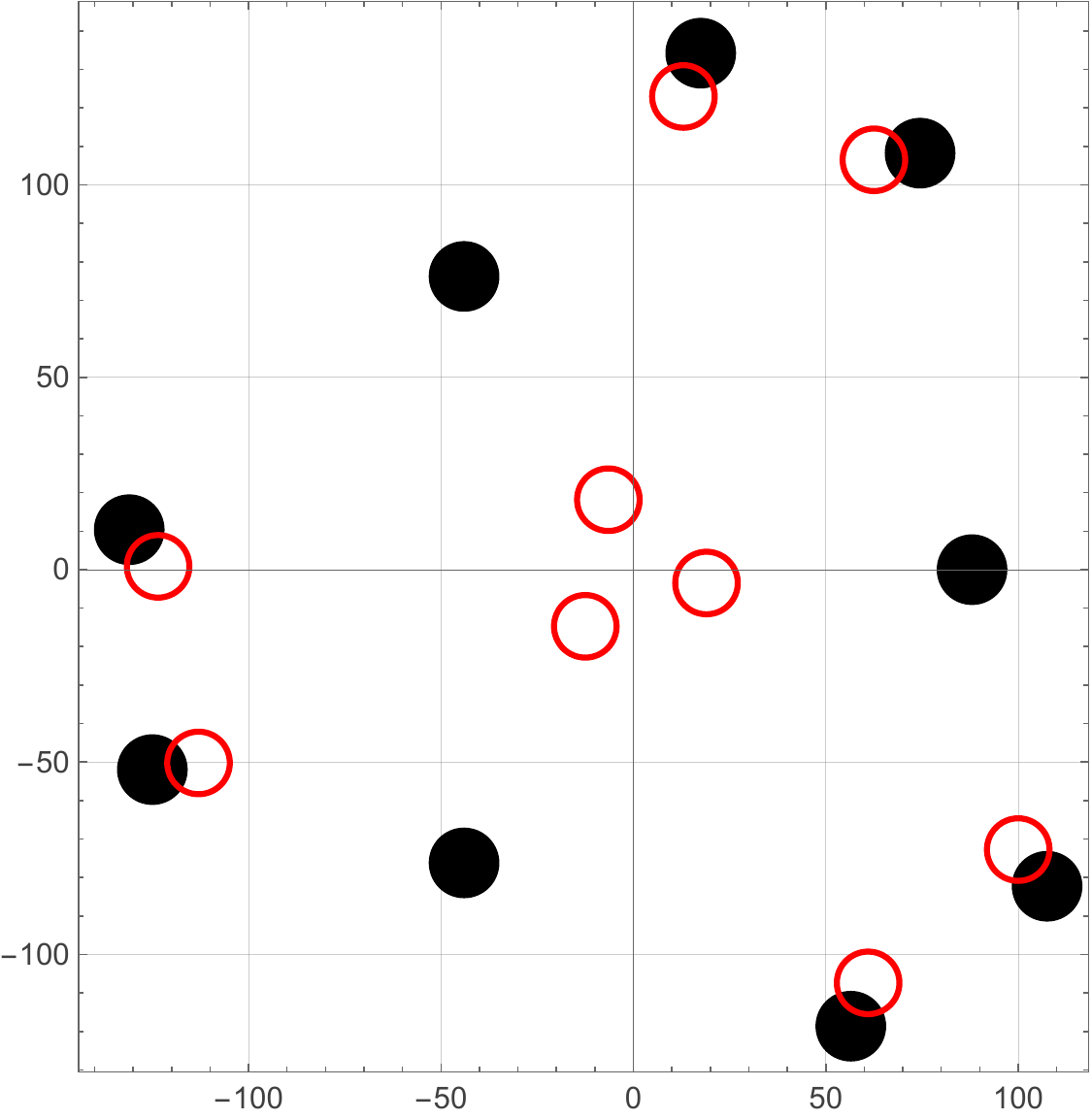} &
\includegraphics[width=\figwidth]{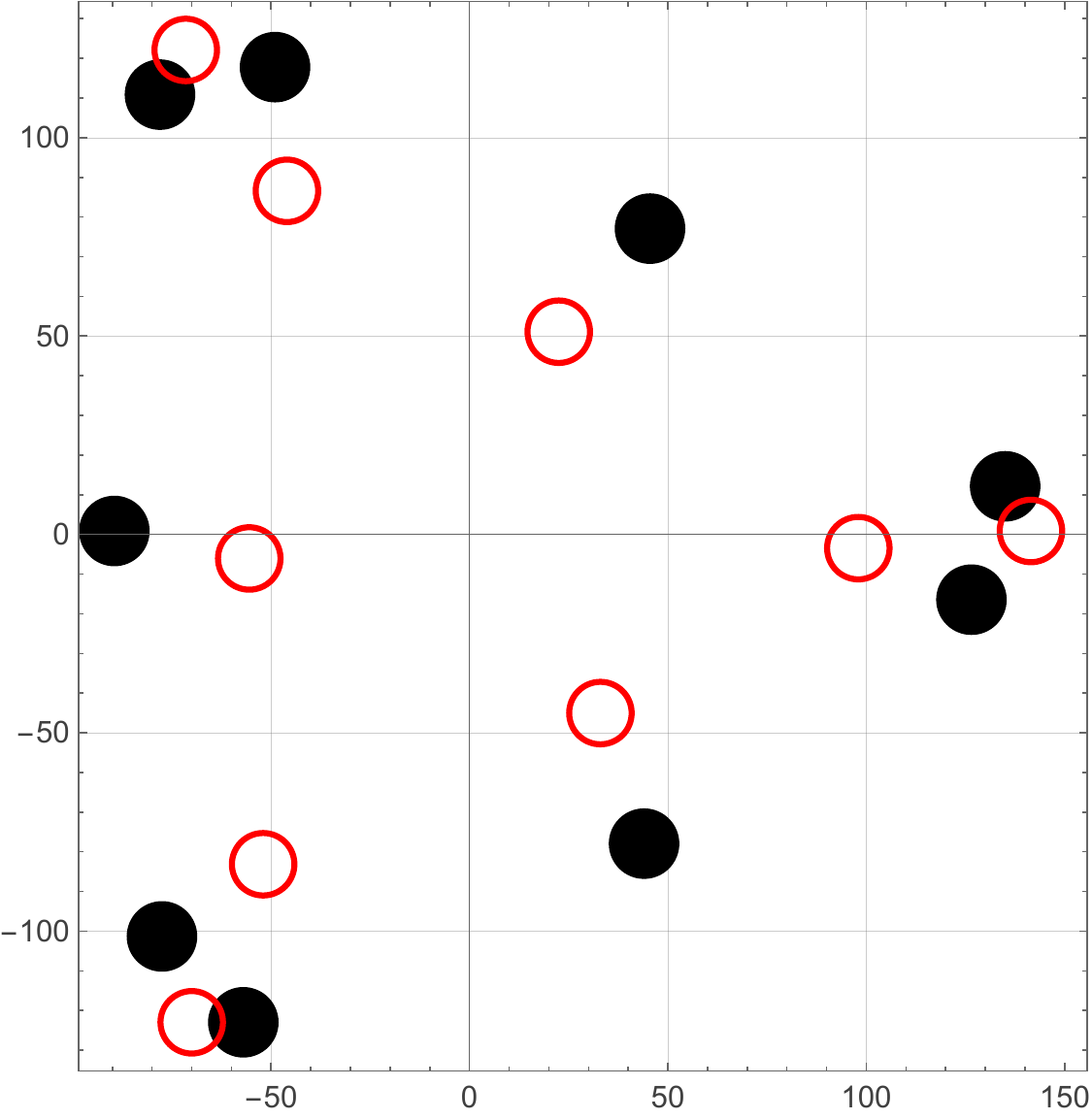} &
\includegraphics[width=\figwidth]{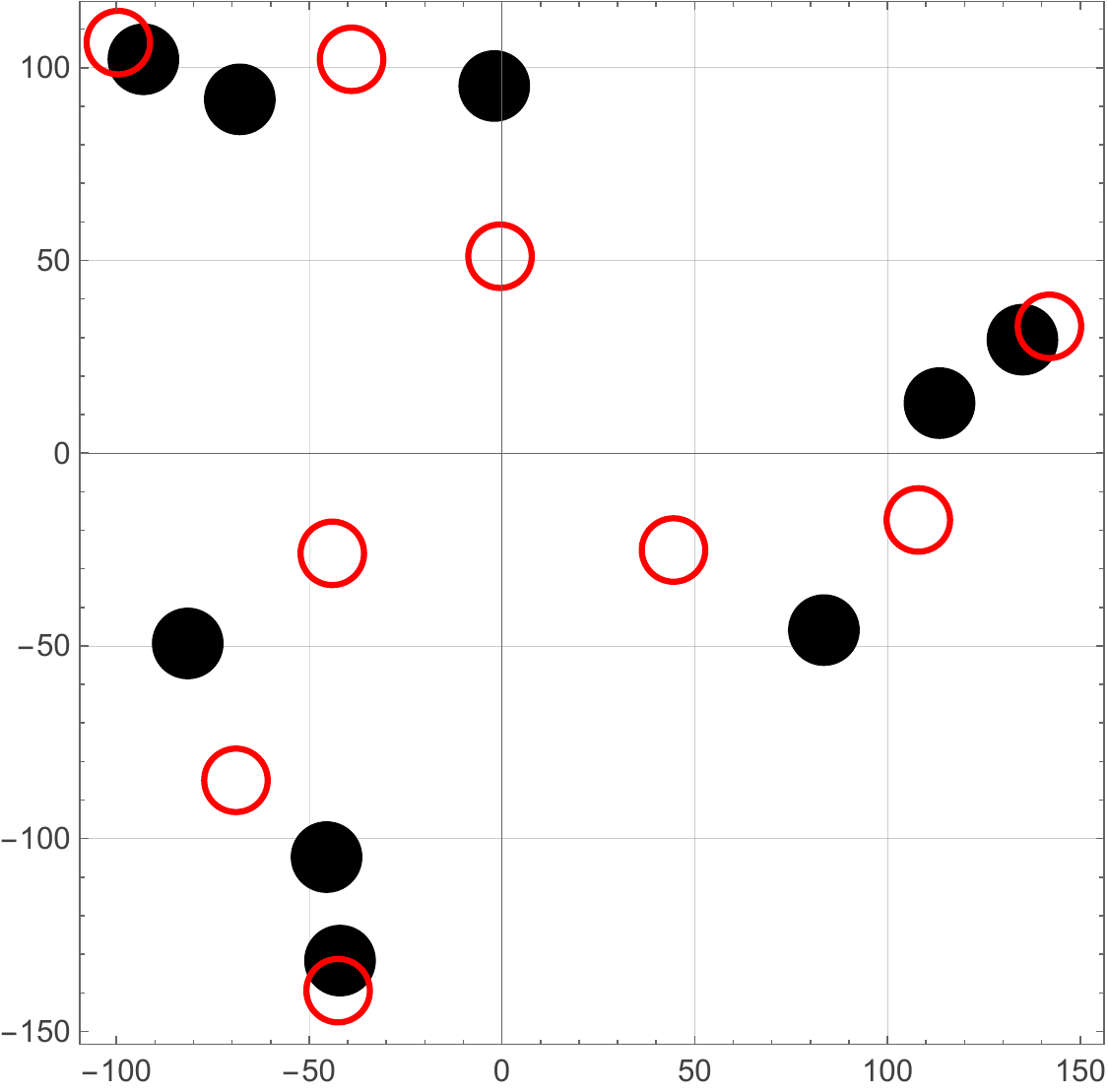}\\*
% 52
\begin{tabular}{c}
$88,-125+12 \omega,-155-60 \omega$\\
$-123+\omega,17-4 \omega,-142-58 \omega$
\end{tabular} &
% 53
\begin{tabular}{c}
$-89+\omega,142+14 \omega,117-19 \omega$\\
$142+\omega,96-4 \omega,-59-7 \omega$
\end{tabular} &
% 54
\begin{tabular}{c}
$121+15 \omega,152+34 \omega,57-53 \omega$\\
$98-20 \omega,30-29 \omega,161+38 \omega$
\end{tabular}\\[\figjump]\hline\TS
55 & 56 & 57\\*
\includegraphics[width=\figwidth]{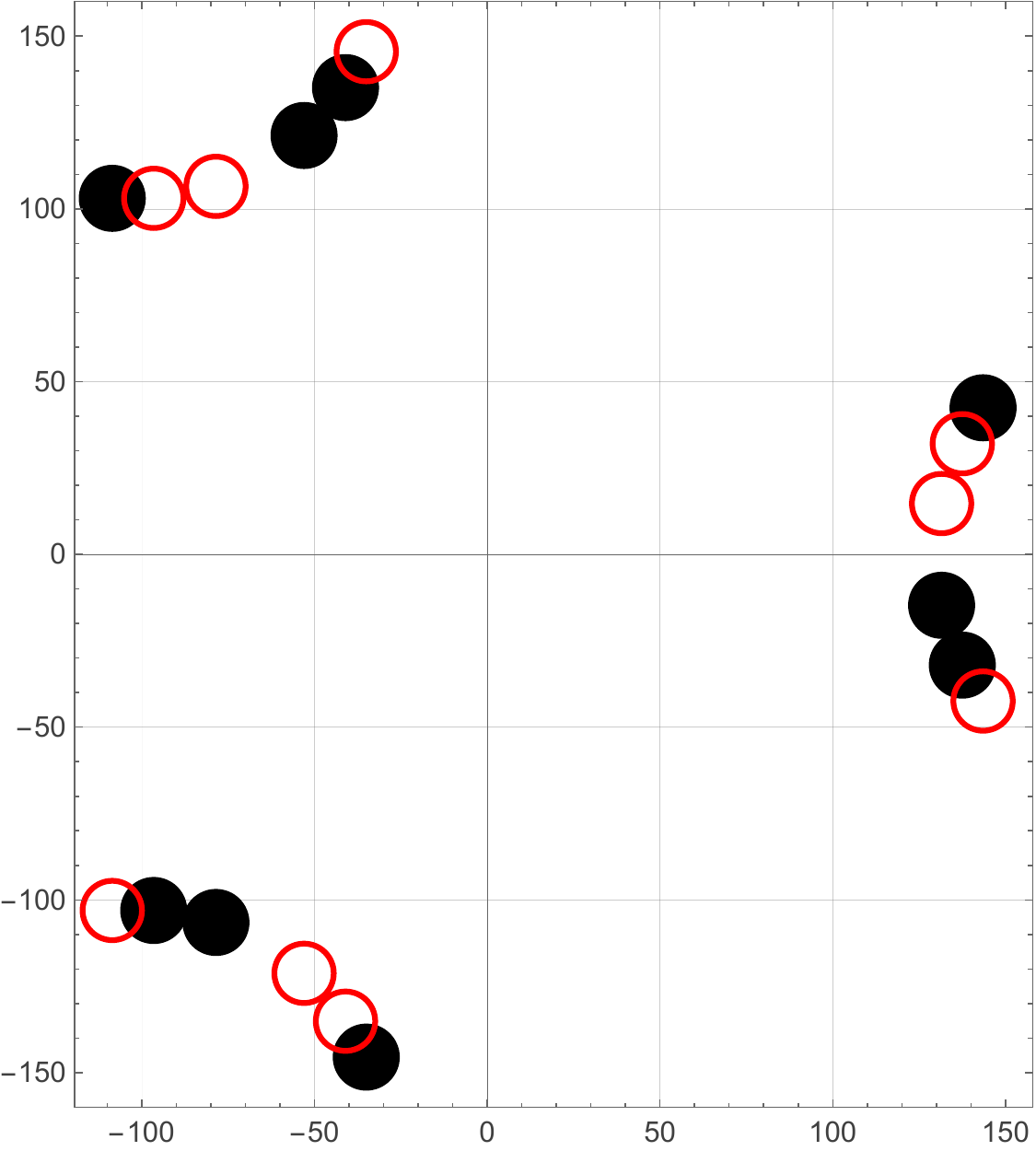} &
\includegraphics[width=\figwidth]{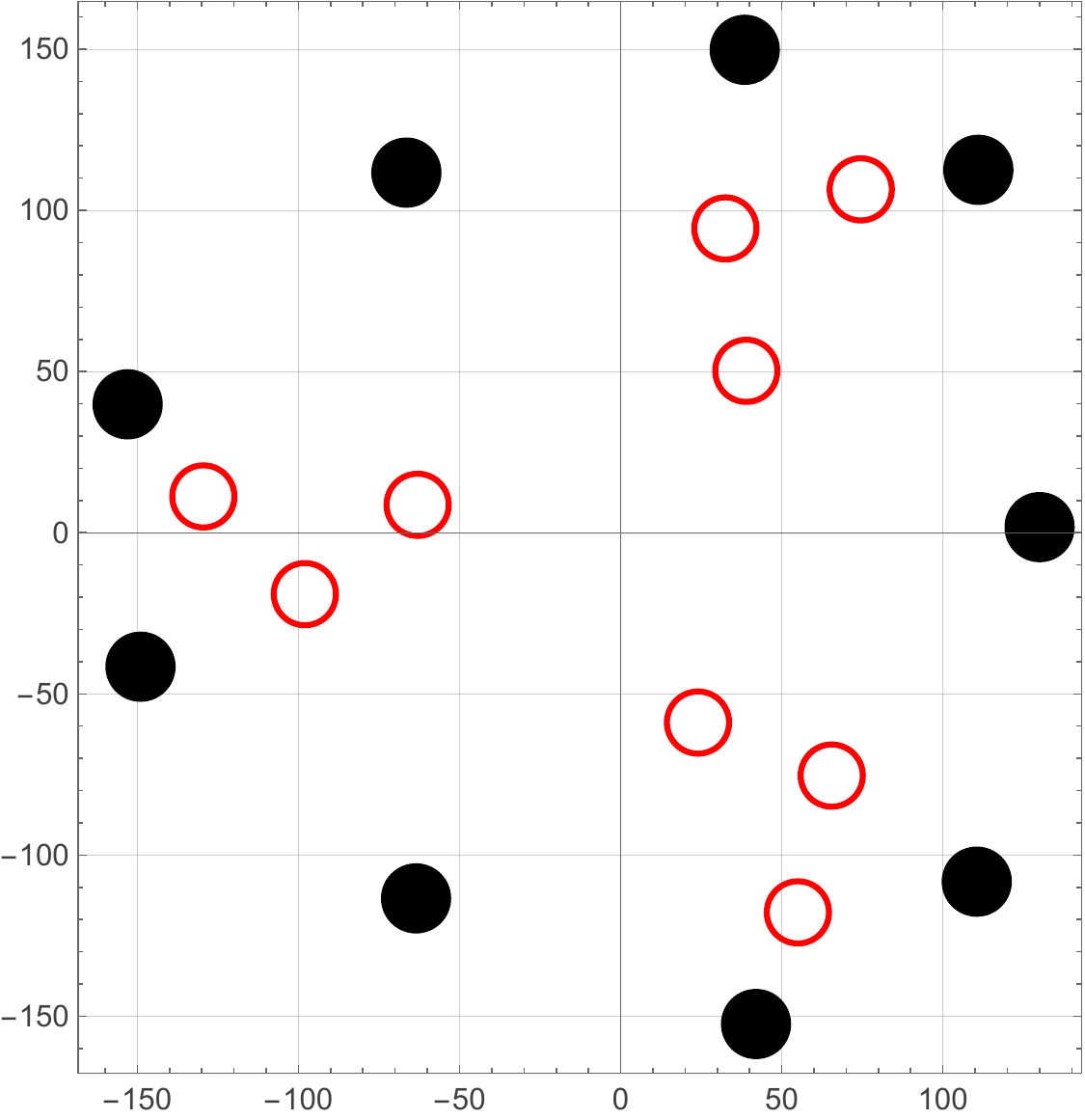} &
\includegraphics[width=\figwidth]{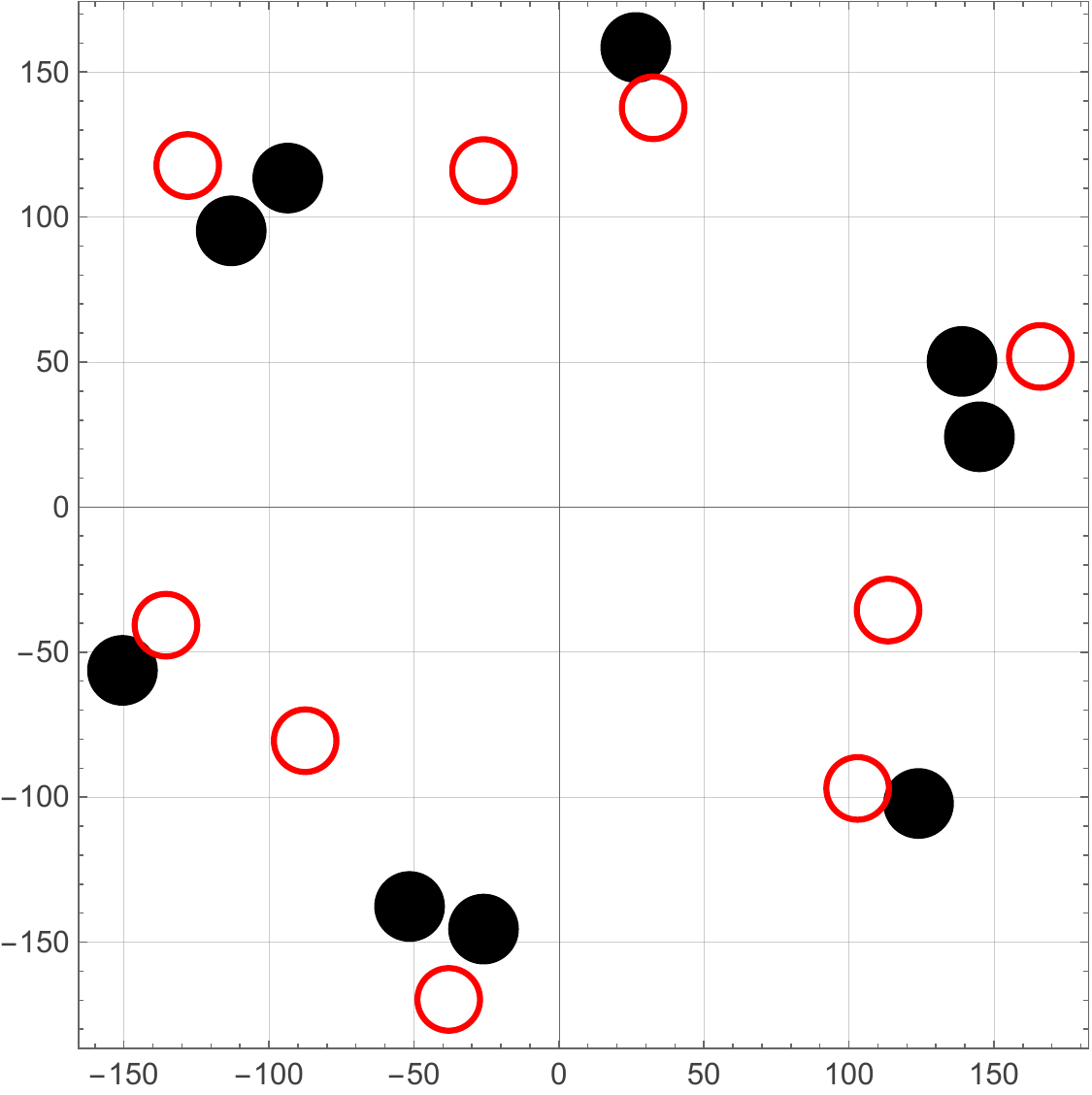}\\*
% 55
\begin{tabular}{c}
$123-17 \omega,119-37 \omega,168+49 \omega$\\
$140+17 \omega,156+37 \omega,119-49 \omega$
\end{tabular} &
% 56
\begin{tabular}{c}
$131+2 \omega,-130+46 \omega,-173-48 \omega$\\
$-58+10 \omega,-123+13 \omega,-109-22 \omega$
\end{tabular} &
% 57
\begin{tabular}{c}
$159+28 \omega,168+58 \omega,-183-65 \omega$\\
$93-41 \omega,-159-47 \omega,196+60 \omega$
\end{tabular}\\[\figjump]\hline\TS
58 & 59 & 60\\*
\includegraphics[width=\figwidth]{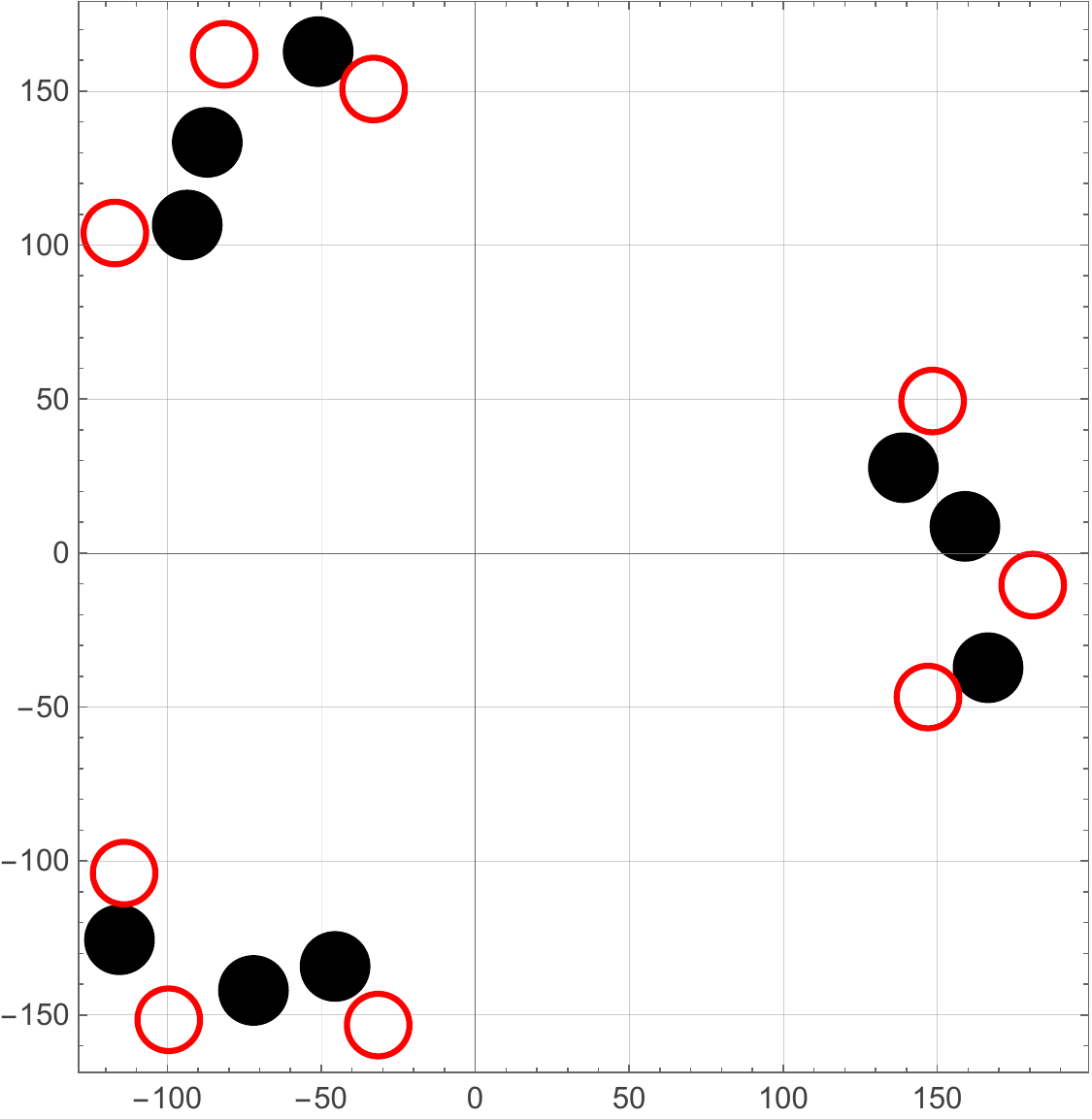} &
\includegraphics[width=\figwidth]{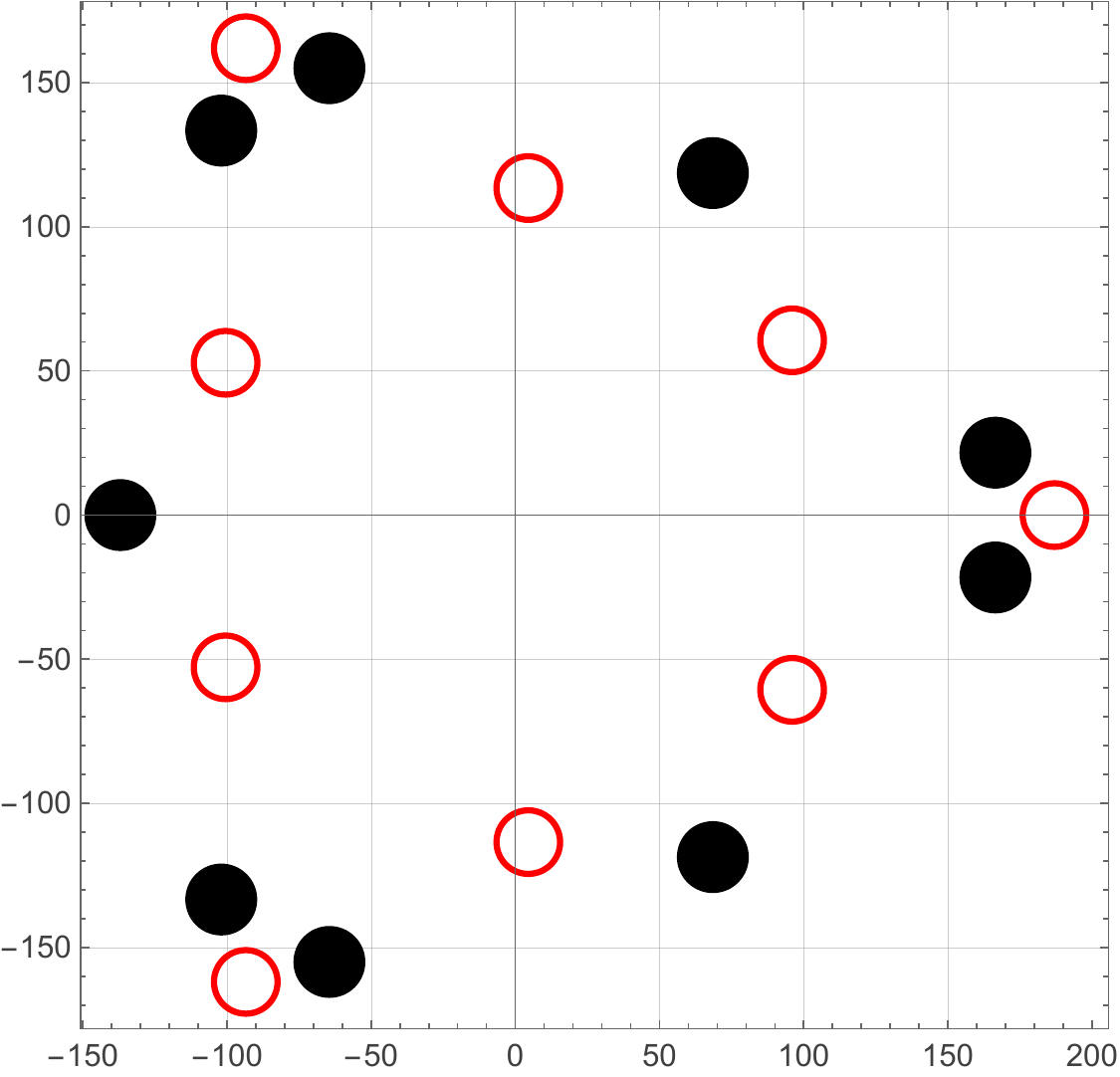} &
\includegraphics[width=\figwidth]{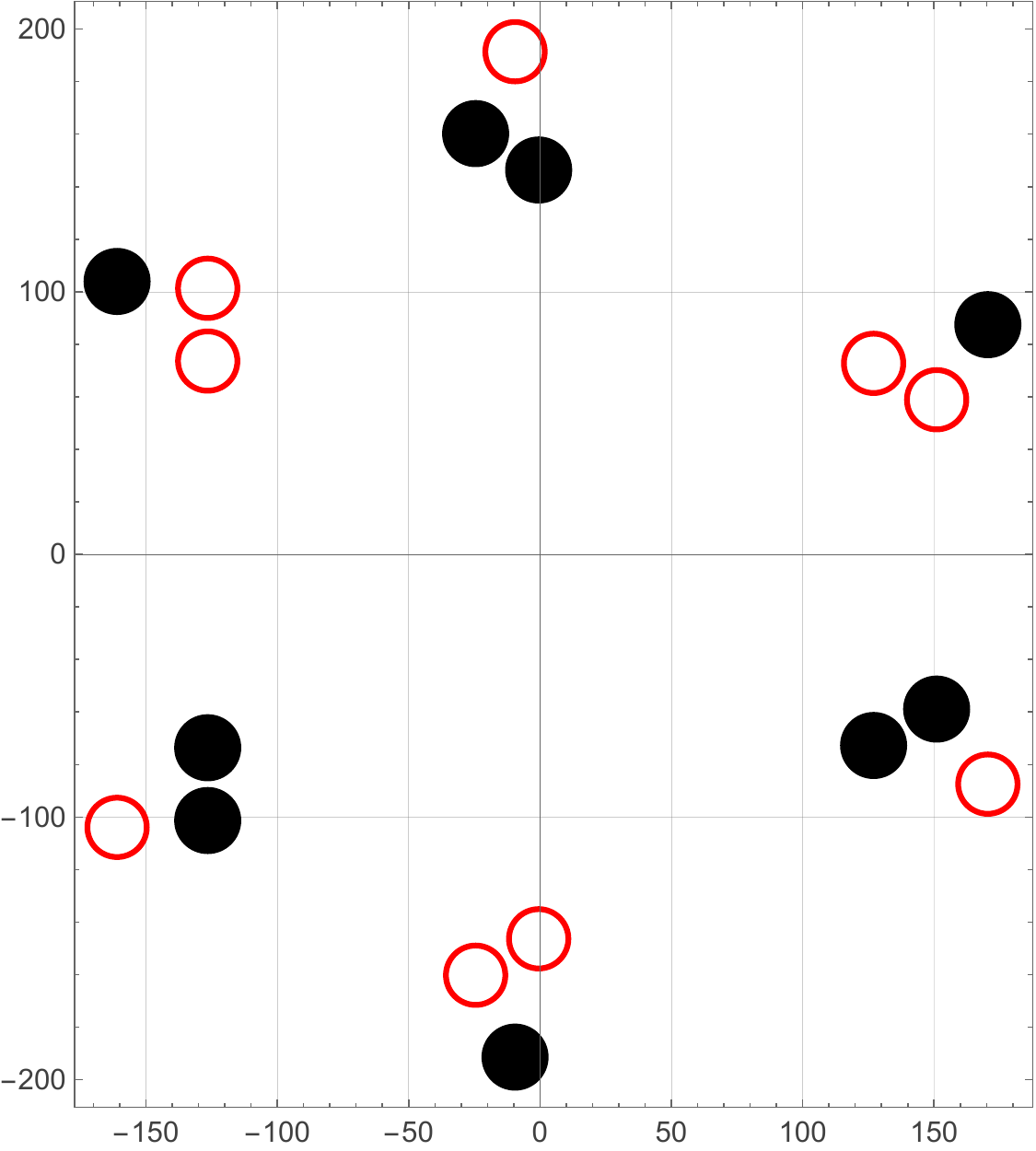}\\*
% 58
\begin{tabular}{c}
$164+10 \omega,155+32 \omega,145-43 \omega$\\
$175-12 \omega,120-54 \omega,177+57 \omega$
\end{tabular} &
% 59
\begin{tabular}{c}
$-137,154-25 \omega,179+25 \omega$\\
$187,-131-61 \omega,-70+61 \omega$
\end{tabular} &
% 60
\begin{tabular}{c}
$117-68 \omega,85-84 \omega,221+101 \omega$\\
$185+68 \omega,169+84 \omega,120-101 \omega$
\end{tabular}\\[\figjump]\hline\TS
61 & 62 & 63\\*
\includegraphics[width=\figwidth]{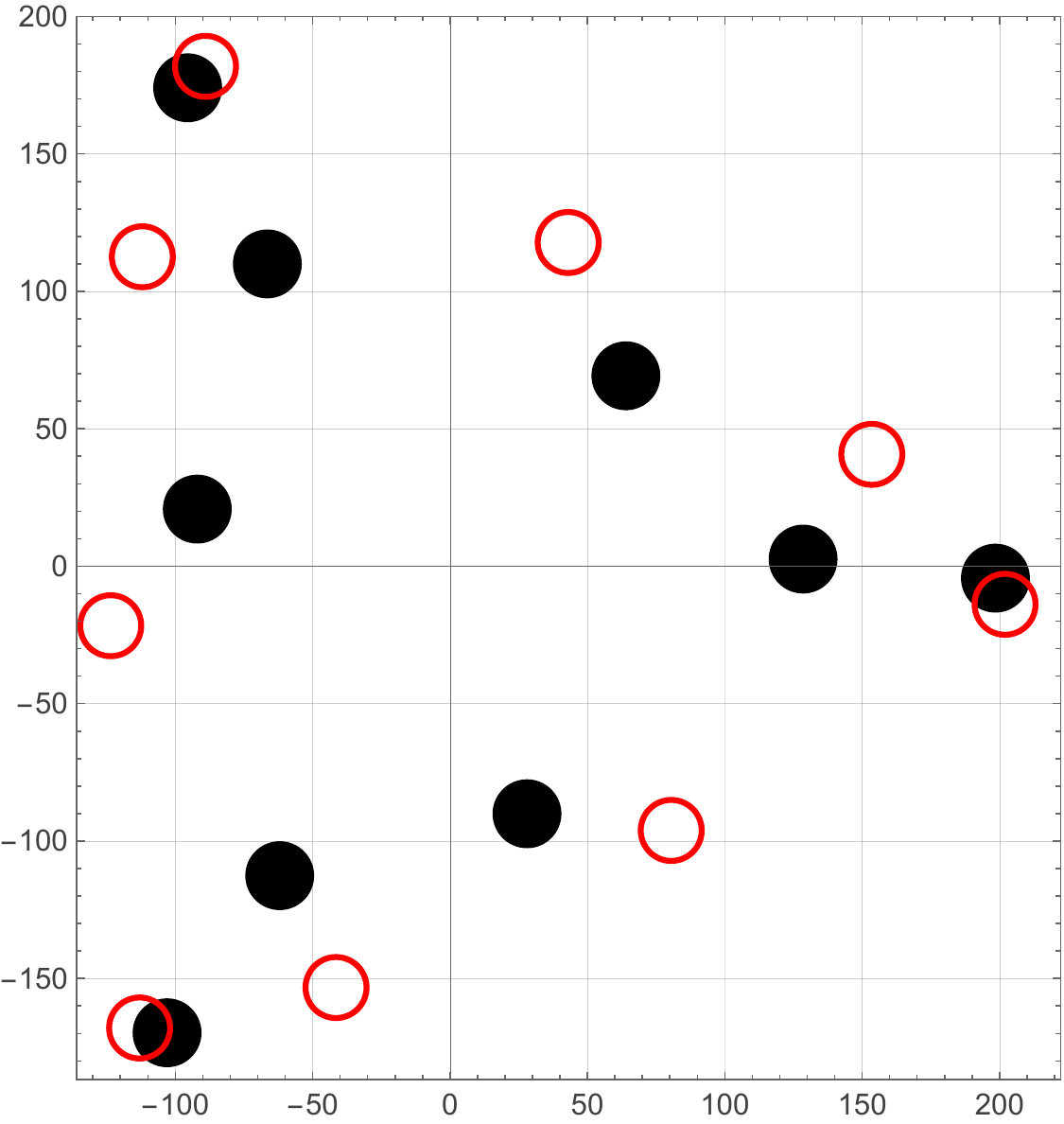} &
\includegraphics[width=\figwidth]{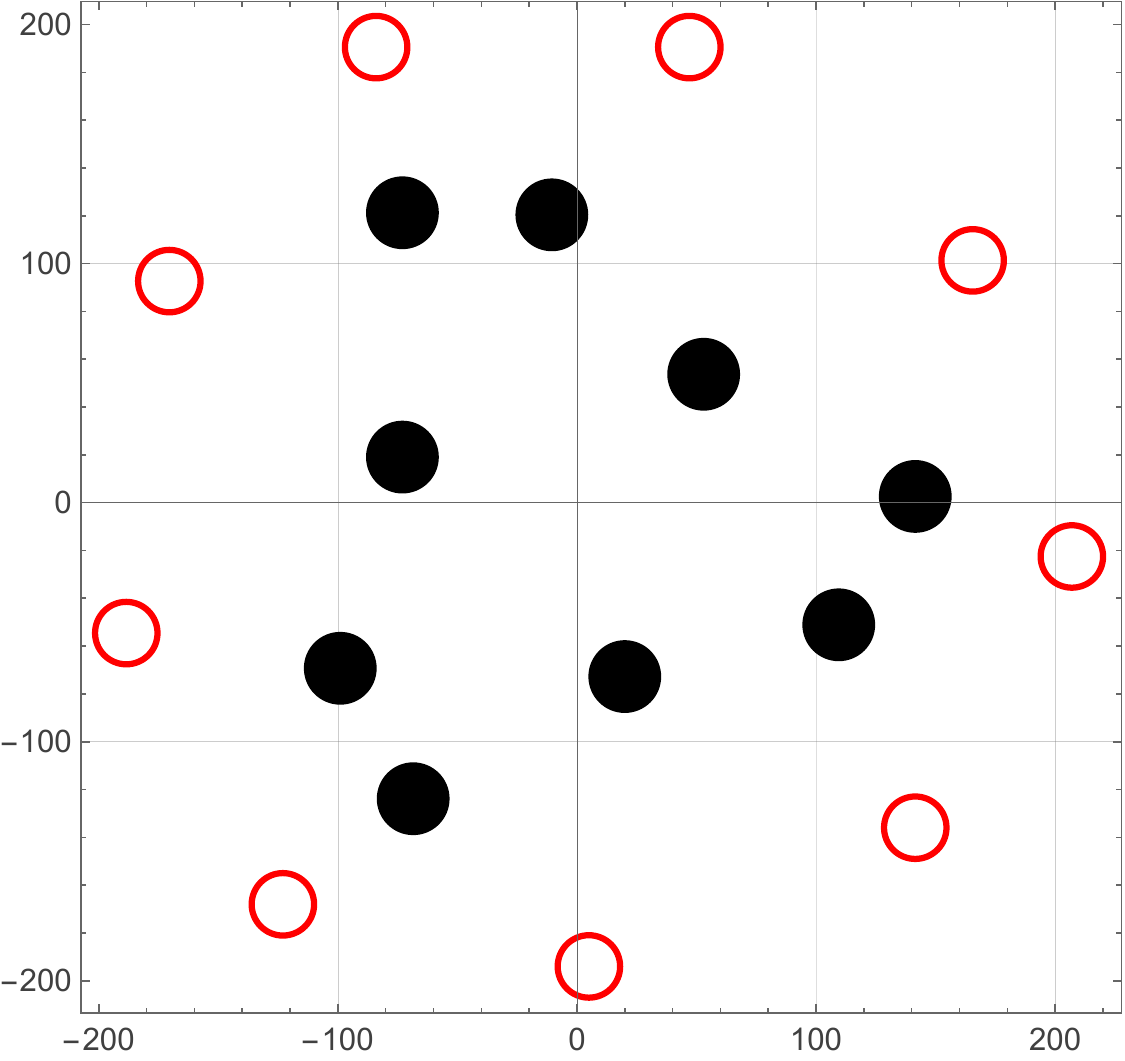} &
\includegraphics[width=\figwidth]{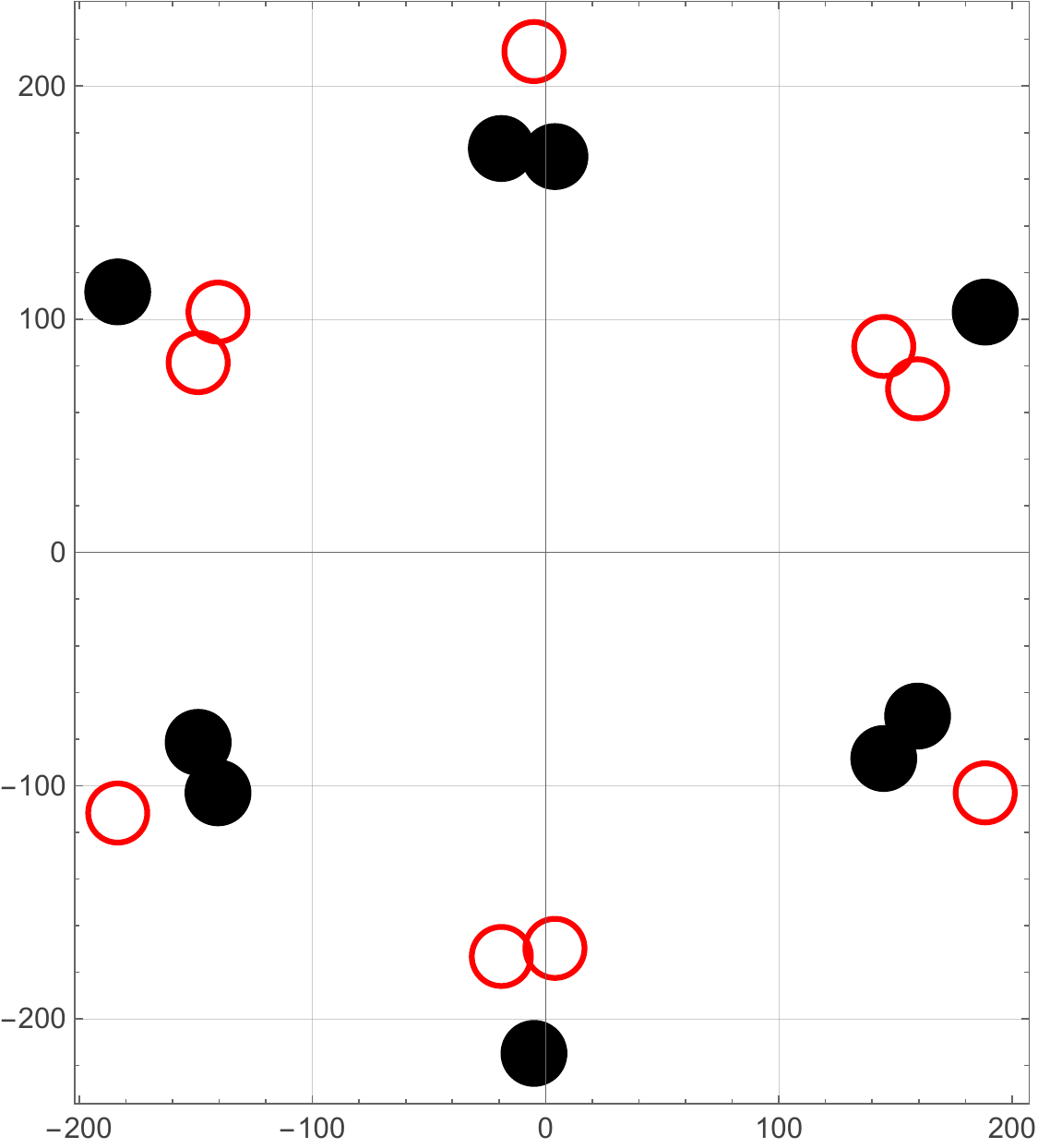}\\*
% 61
\begin{tabular}{c}
$130+3 \omega,196-5 \omega,-80+24 \omega$\\
$194-16 \omega,-136-25 \omega,177+47 \omega$
\end{tabular} &
% 62
\begin{tabular}{c}
$143+3 \omega,-62+22 \omega,80-59 \omega$\\
$194-26 \omega,-220-63 \omega,-117+107 \omega$
\end{tabular} &
% 63
\begin{tabular}{c}
$119-81 \omega,-196-94 \omega,248+119 \omega$\\
$200+81 \omega,-102+94 \omega,129-119 \omega$
\end{tabular}\\[\figjump]\hline\TS
64 & 65 & 66\\*
\includegraphics[width=\figwidth]{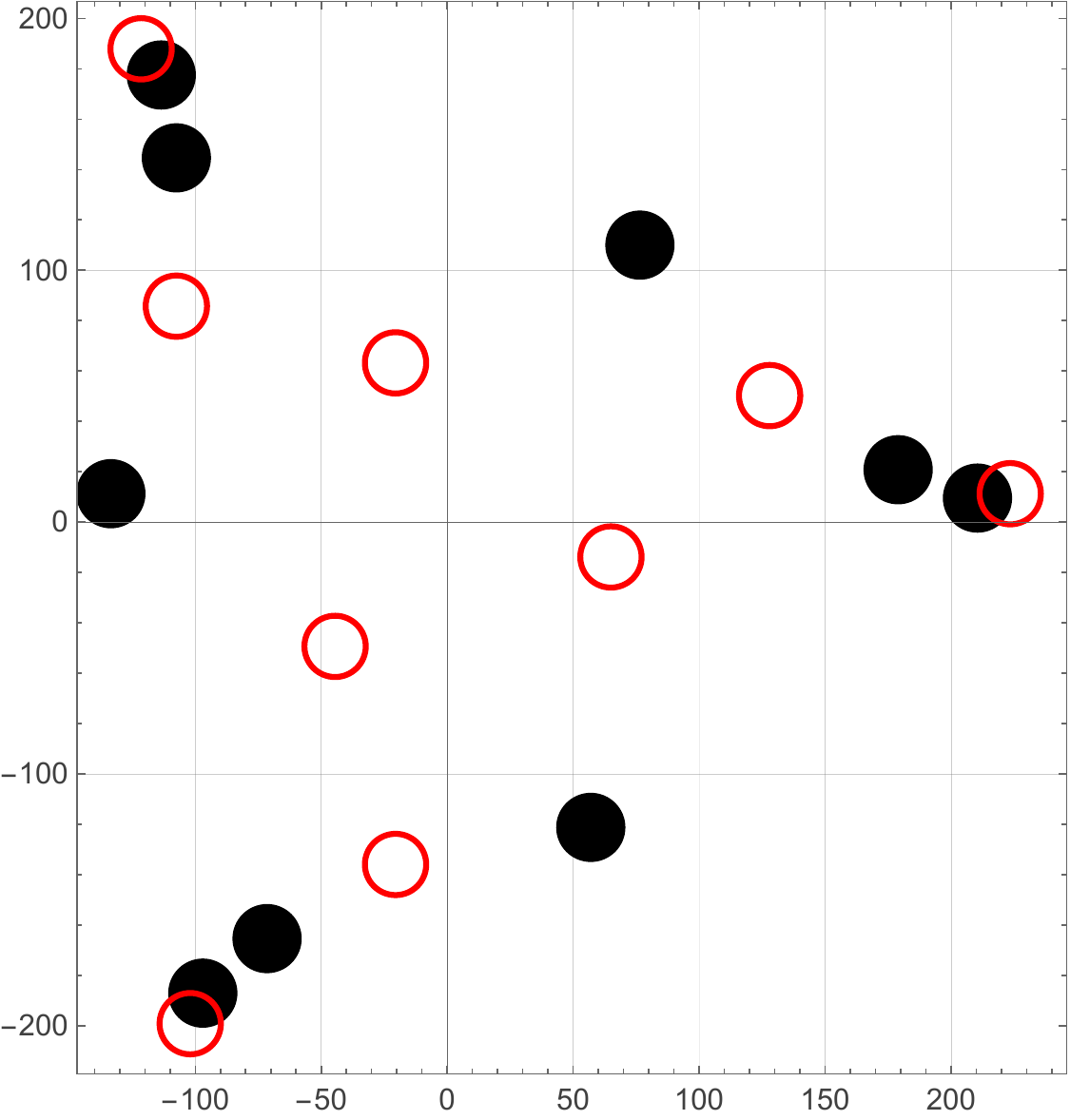} &
\includegraphics[width=\figwidth]{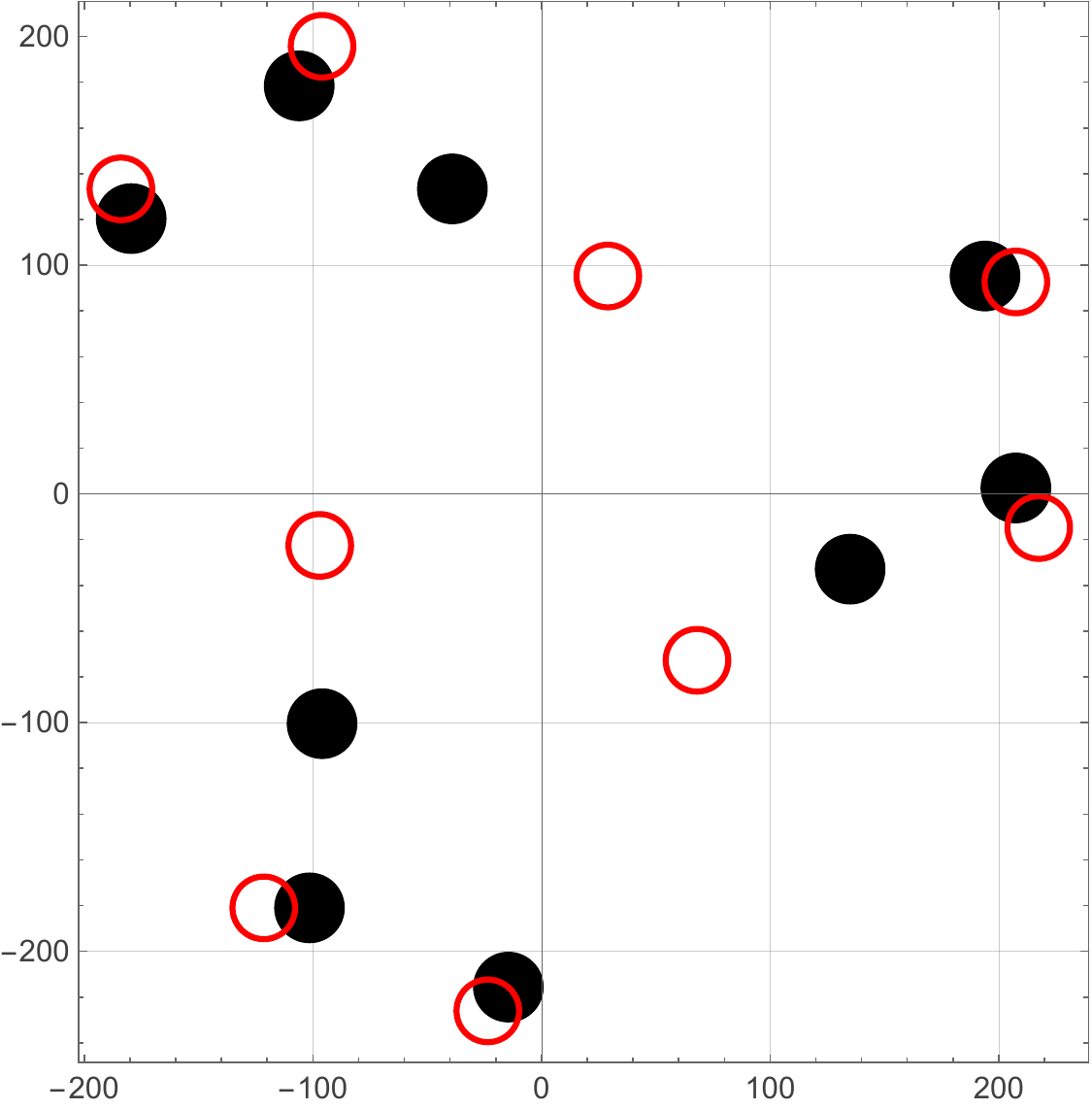} &
\includegraphics[width=\figwidth]{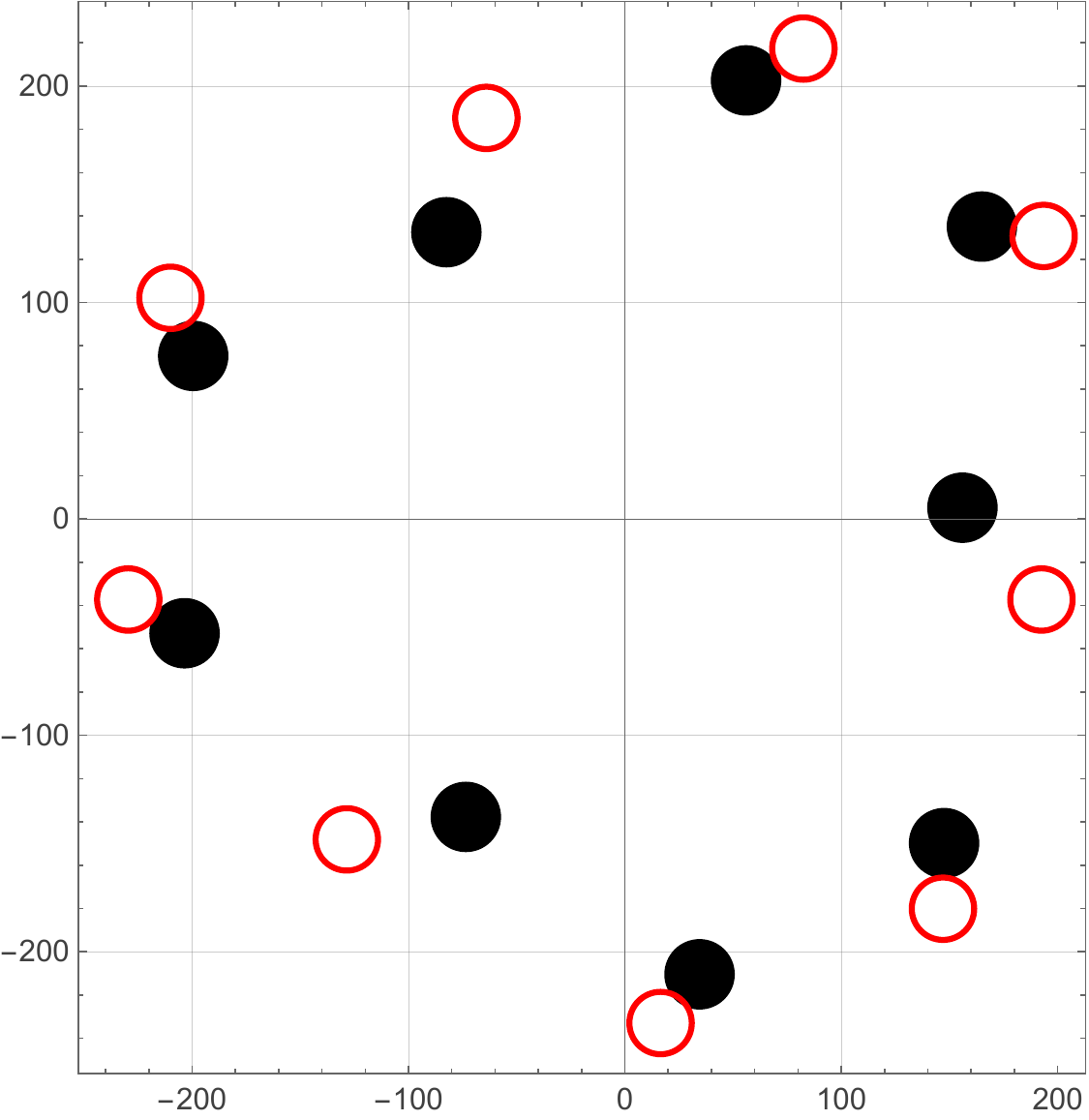}\\*
% 64
\begin{tabular}{c}
$216+11 \omega,-127+13 \omega,191+24 \omega$\\
$230+13 \omega,57-16 \omega,157+58 \omega$
\end{tabular} &
% 65
\begin{tabular}{c}
$209+3 \omega,116-38 \omega,249+110 \omega$\\
$209-17 \omega,-110-26 \omega,261+107 \omega$
\end{tabular} &
% 66
\begin{tabular}{c}
$159+6 \omega,-234-61 \omega,-156+87 \omega$\\
$-251-43 \omega,171-43 \omega,-151+118 \omega$
\end{tabular}\\[\figjump]\hline\TS
67 & 68 & 69\\*
\includegraphics[width=\figwidth]{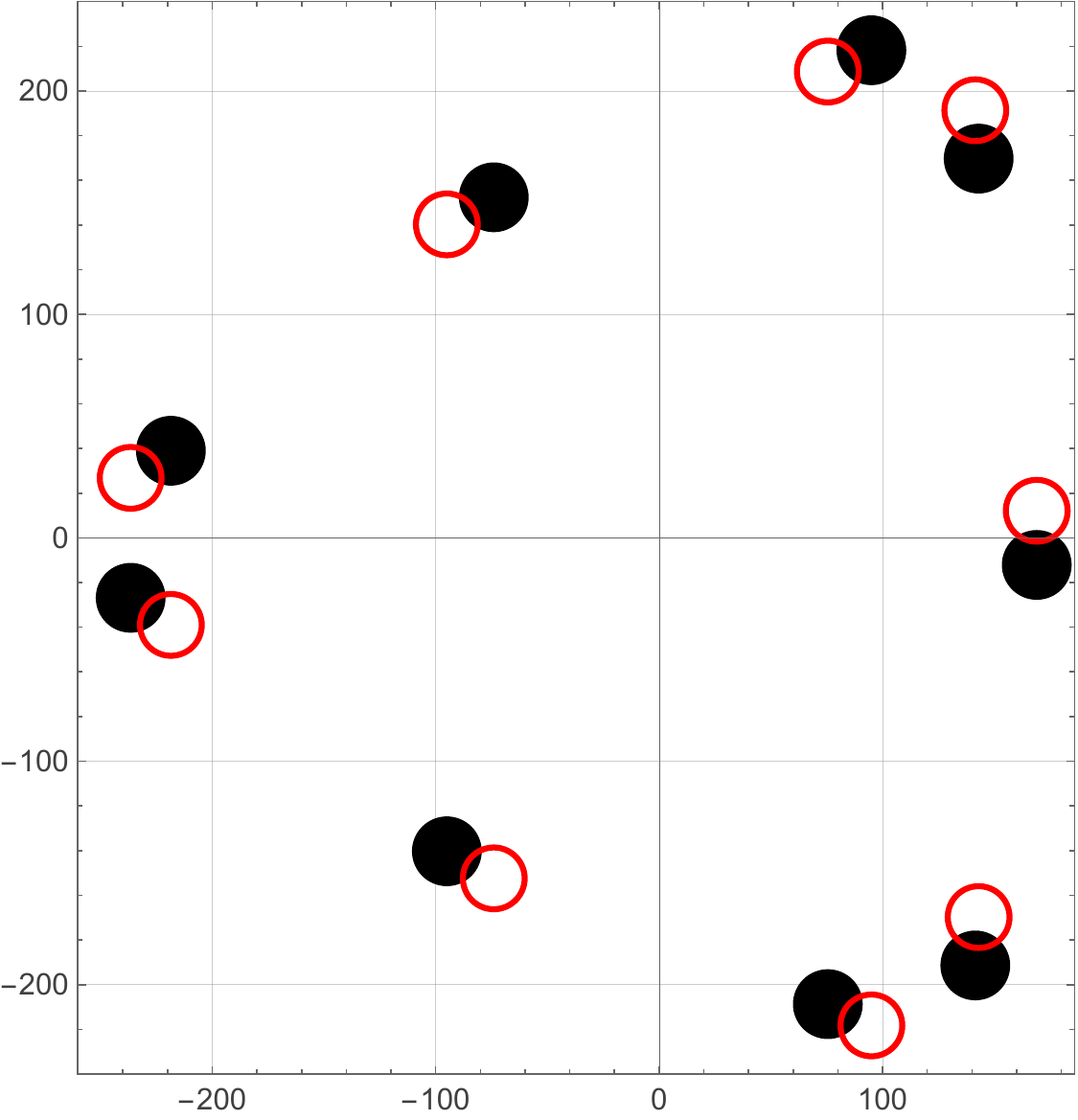} &
\includegraphics[width=\figwidth]{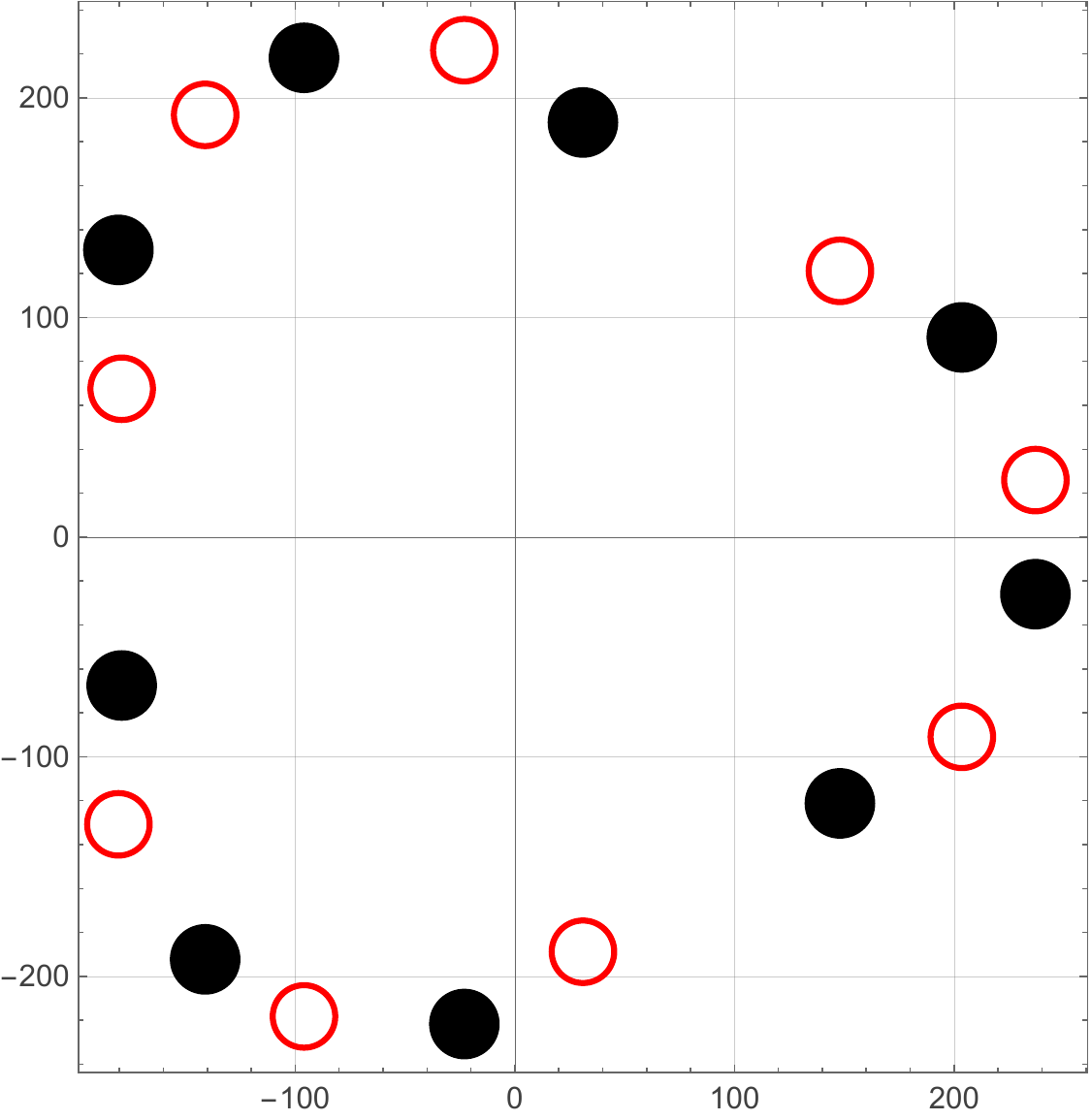} &
\includegraphics[width=\figwidth]{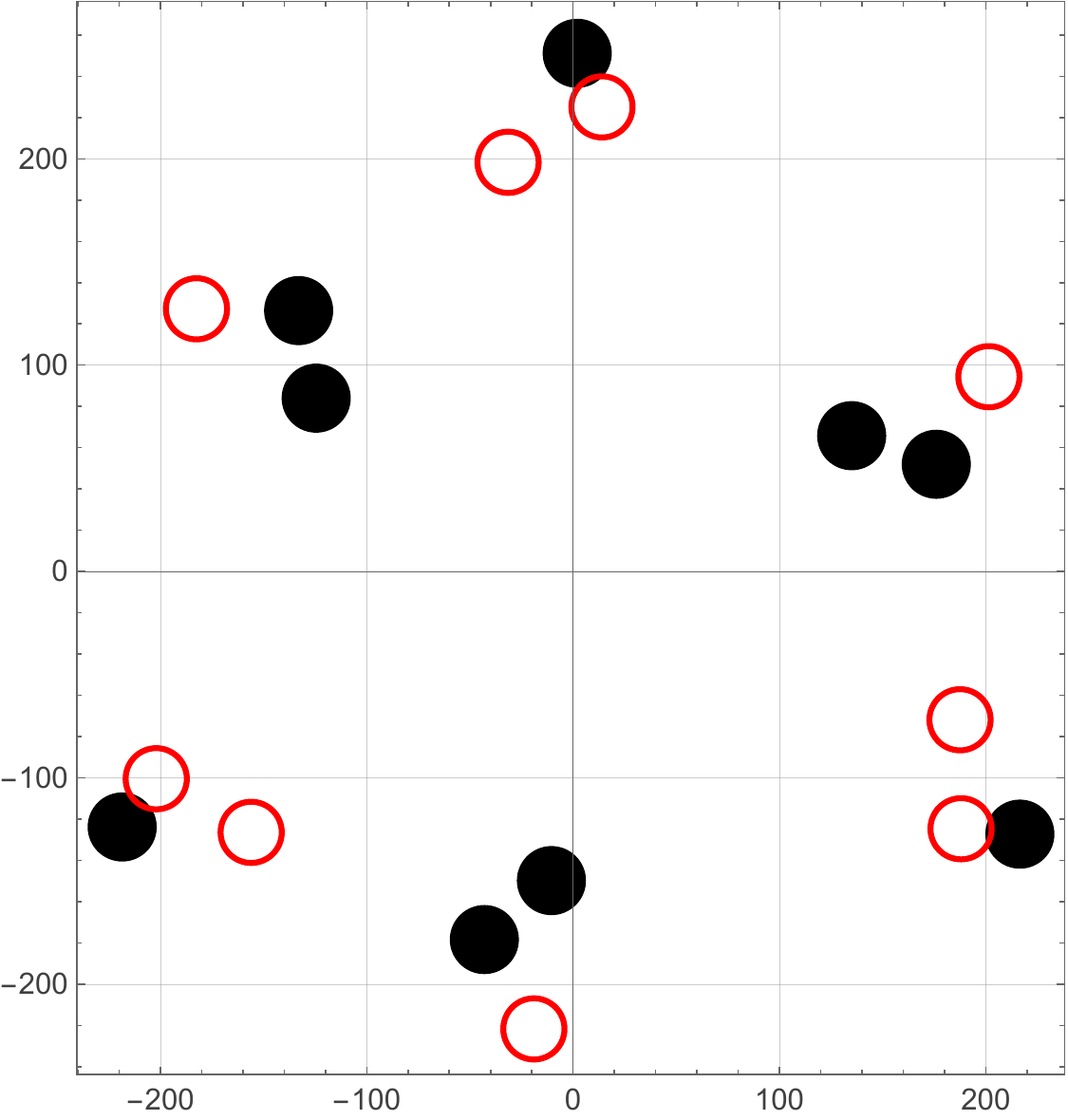}\\*
% 67
\begin{tabular}{c}
$162-14 \omega,-252-31 \omega,-196+45 \omega$\\
$176+14 \omega,-221+31 \omega,-241-45 \omega$
\end{tabular} &
% 68
\begin{tabular}{c}
$222-30 \omega,-218-78 \omega,256+105 \omega$\\
$252+30 \omega,-140+78 \omega,151-105 \omega$
\end{tabular} &
% 69
\begin{tabular}{c}
$206+60 \omega,173+76 \omega,-290-143 \omega$\\
$146-83 \omega,256+109 \omega,-260-116 \omega$
\end{tabular}\\[\figjump]\hline\TS
70 & 71 & 72\\*
\includegraphics[width=\figwidth]{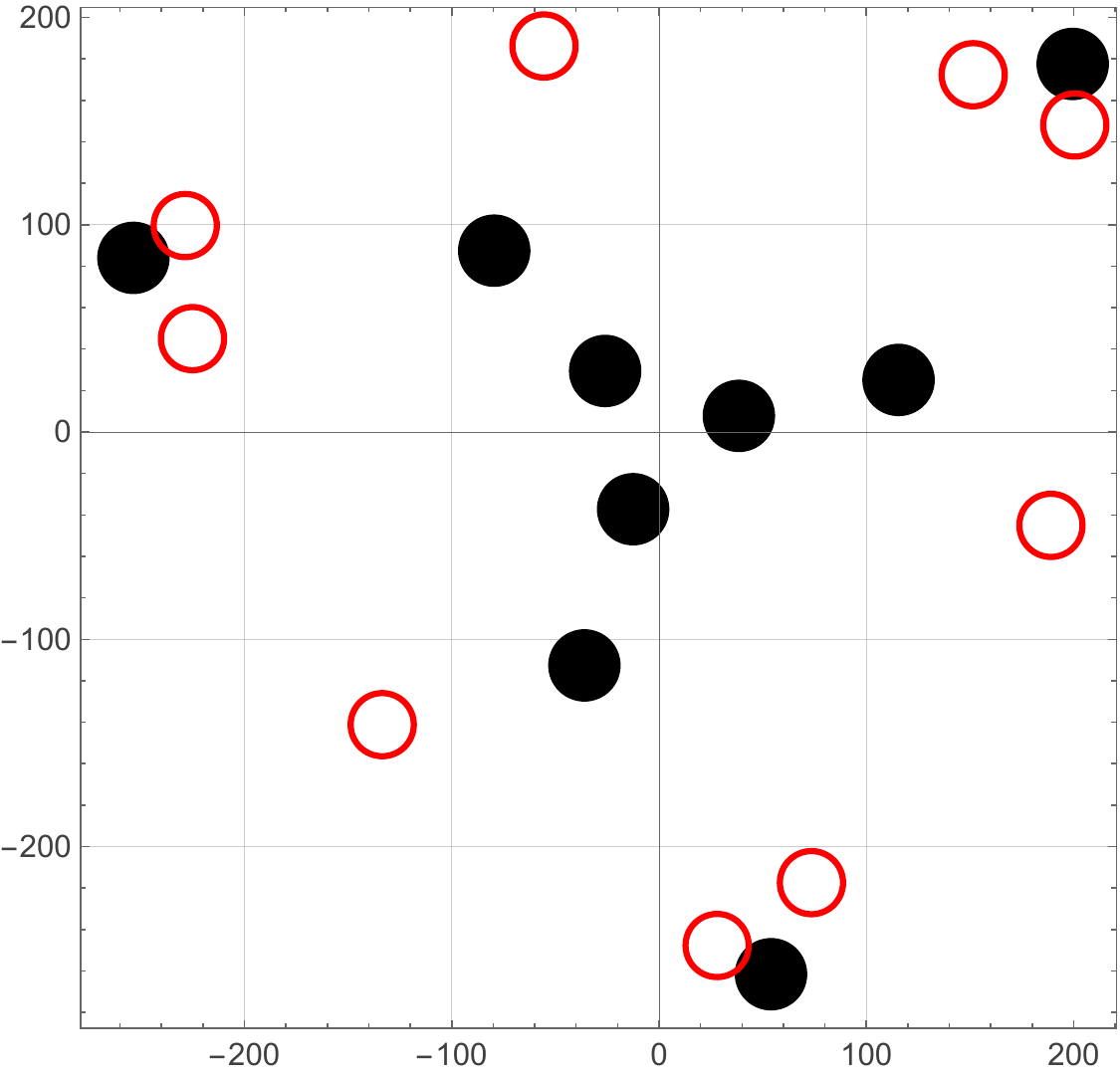} &
\includegraphics[width=\figwidth]{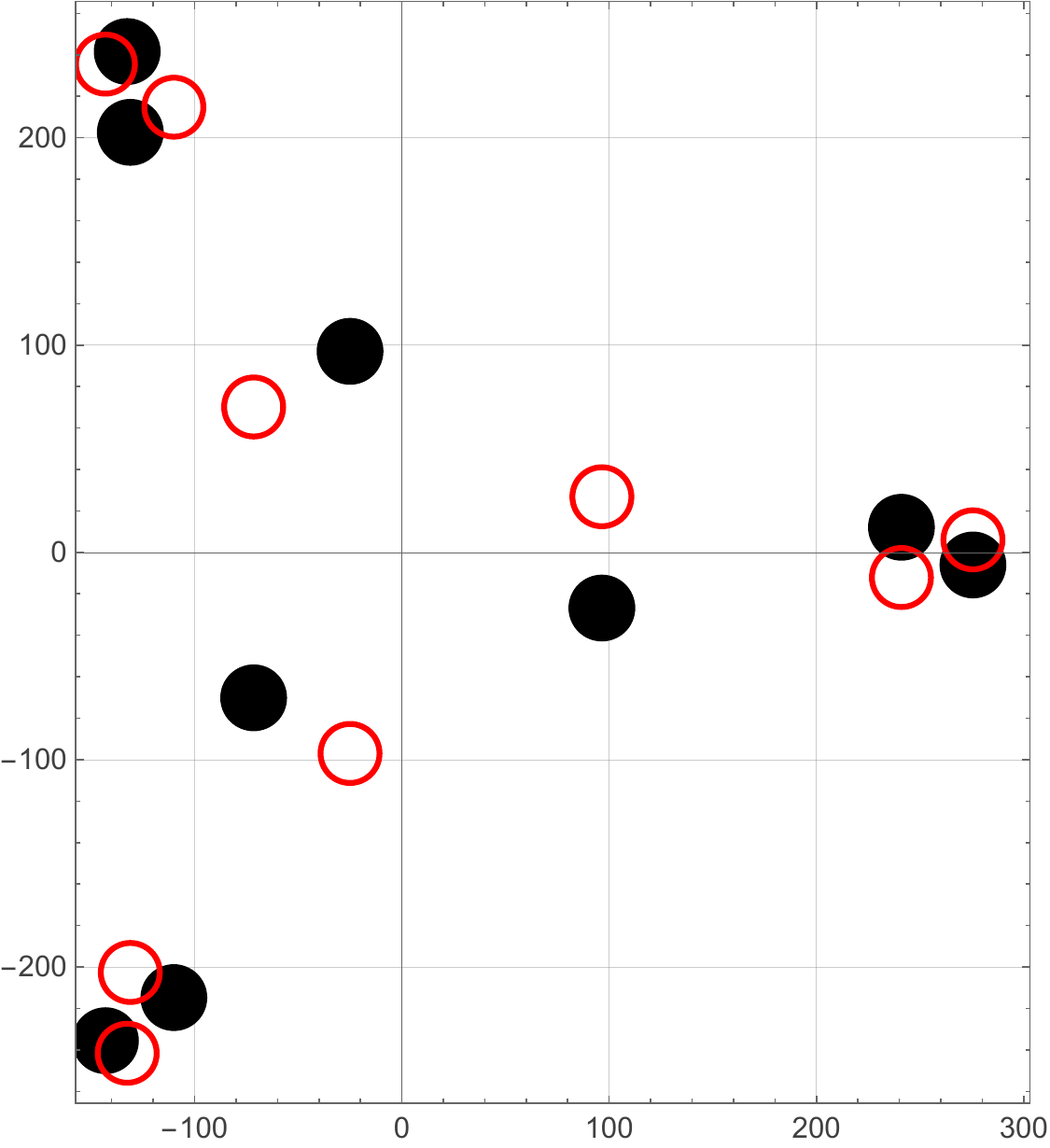} &
\includegraphics[width=\figwidth]{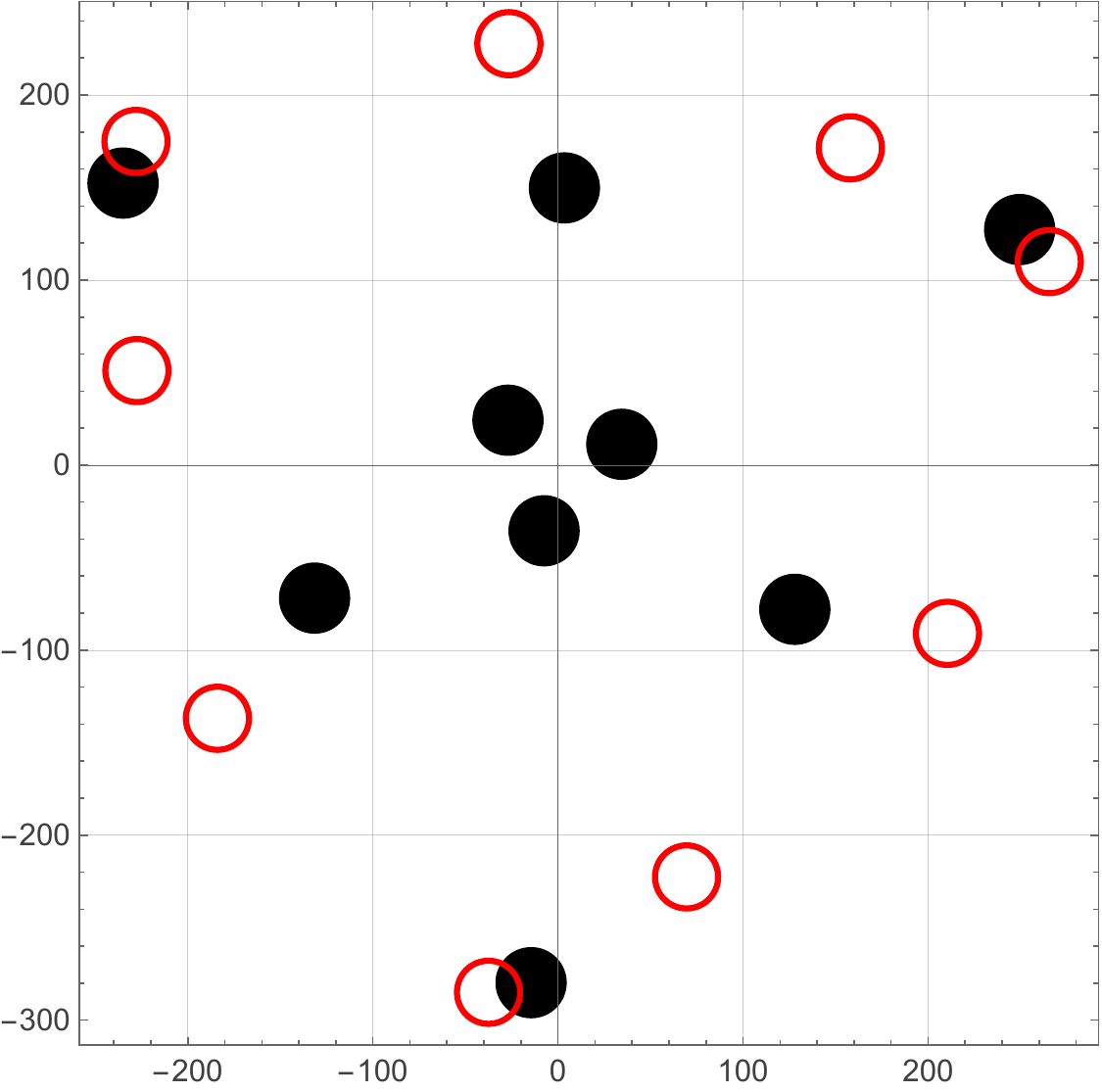}\\*
% 70
\begin{tabular}{c}
$43+9 \omega,130+29 \omega,-205+97 \omega$\\
$163-52 \omega,-199+52 \omega,-171+115 \omega$
\end{tabular} &
% 71
\begin{tabular}{c}
$272-7 \omega,248+14 \omega,81-31 \omega$\\
$279+7 \omega,234-14 \omega,112+31 \omega$
\end{tabular} &
% 72
\begin{tabular}{c}
$41+13 \omega,-173-83 \omega,323+147 \omega$\\
$-198+59 \omega,158-105 \omega,329+127 \omega$
\end{tabular}\\[\figjump]\hline\TS
73 & 74 & 75\\*
\includegraphics[width=\figwidth]{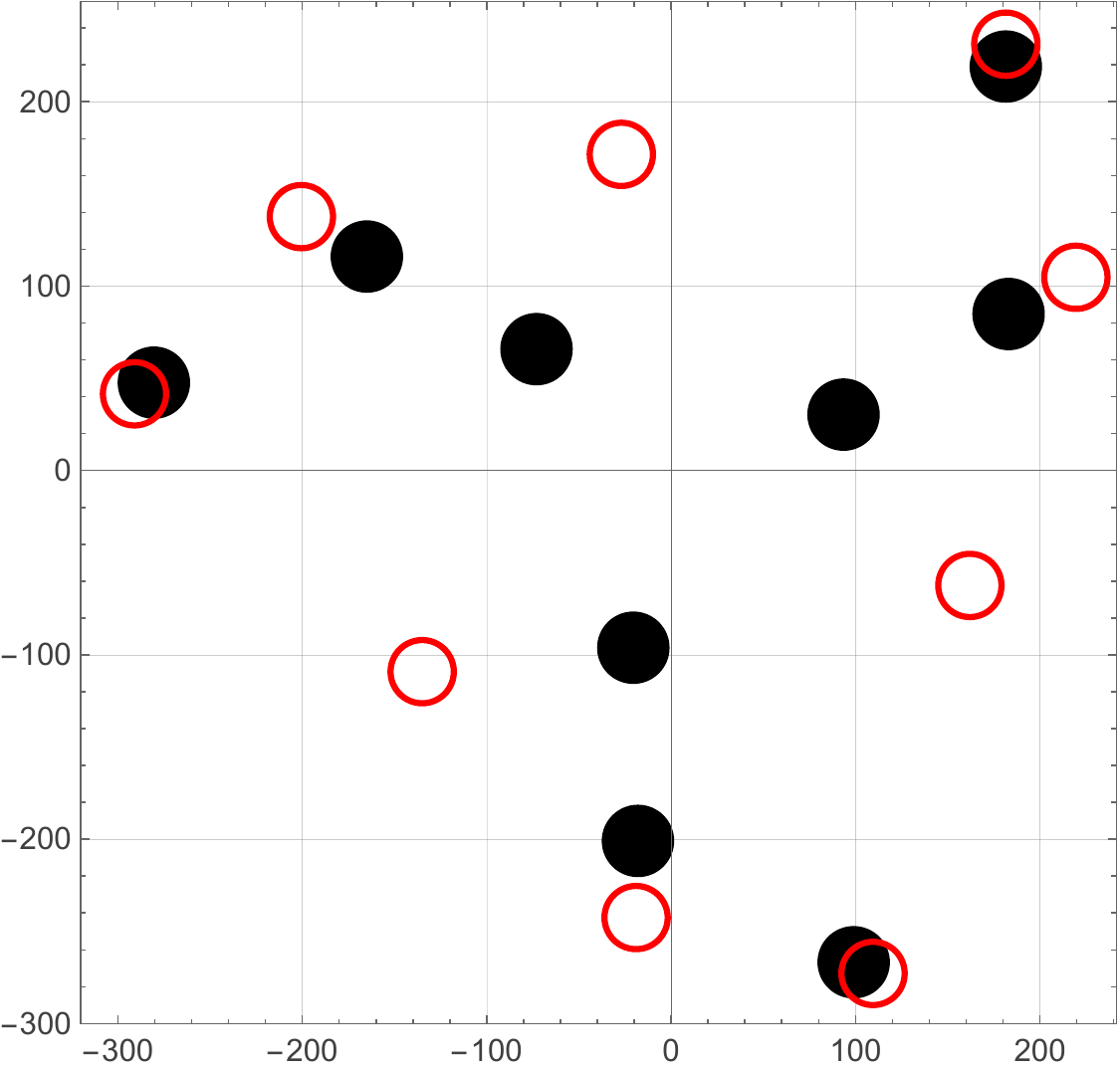} &
\includegraphics[width=\figwidth]{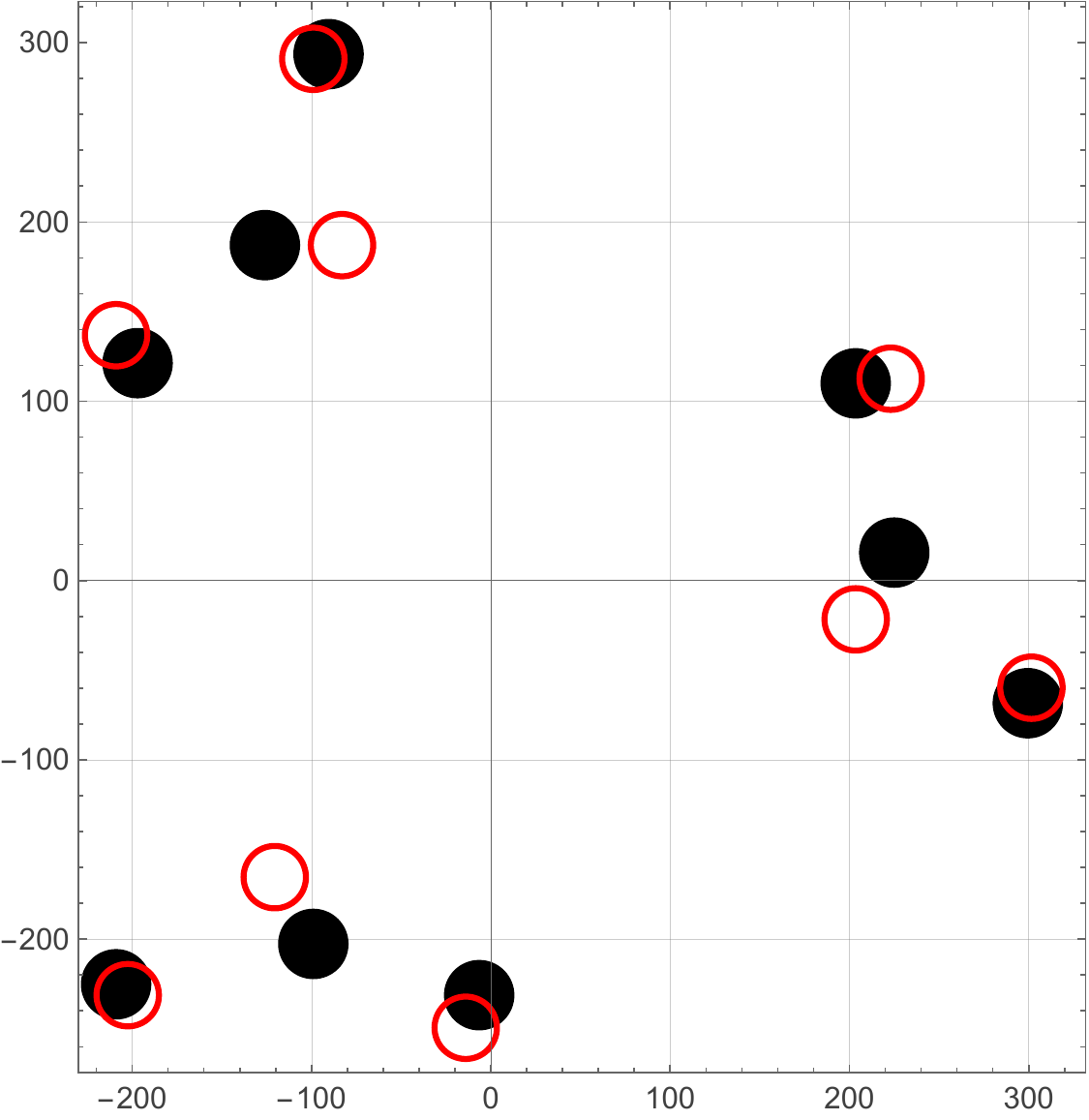} &
\includegraphics[width=\figwidth]{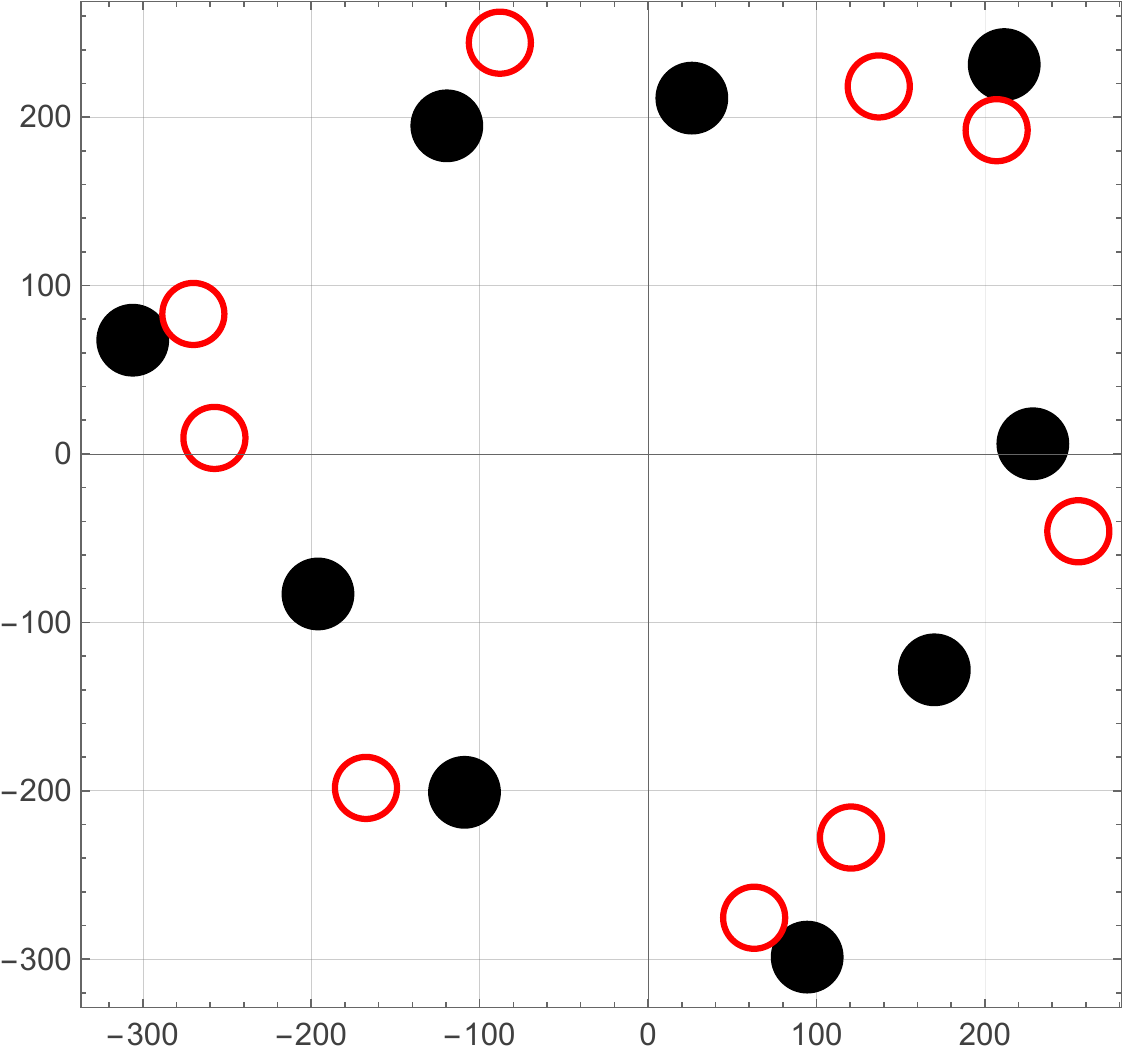}\\*
% 73
\begin{tabular}{c}
$111+35 \omega,-253+55 \omega,232+98 \omega$\\
$-267+48 \omega,126-72 \omega,280+121 \omega$
\end{tabular} &
% 74
\begin{tabular}{c}
$234+18 \omega,260-79 \omega,267+127 \omega$\\
$191-25 \omega,267-69 \omega,288+130 \omega$
\end{tabular} &
% 75
\begin{tabular}{c}
$232+7 \omega,-267+78 \omega,-244-96 \omega$\\
$-252+11 \omega,229-53 \omega,-222+96 \omega$
\end{tabular}\\[\figjump]\hline
\end{longtable}%
}

\setlength{\tabcolsep}{5pt}

{\tiny%
\begin{longtable}{|c|c|c|c|}
\caption{Symmetric PTE solutions of size $n=12$ over the Eisenstein integers.
For each solution, we display an index, a plot of the elements of $A$ and $B$ in the complex plane, and a list of two generating elements each of $A$ and $B$.}\label{tblE12}\\\hline\TS
1 & 2 & 3 & 4\\*
\includegraphics[width=\figwidthB]{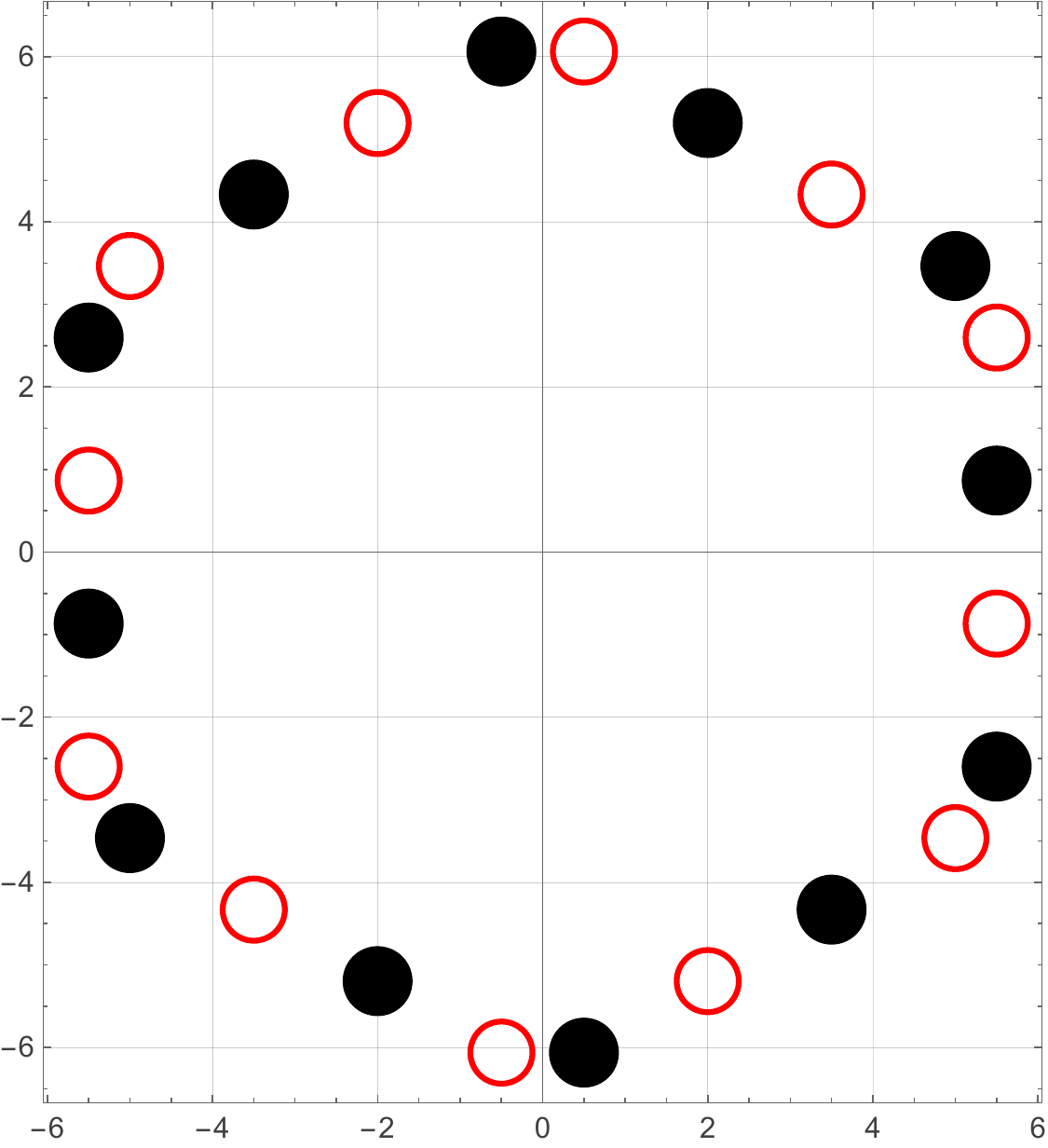} &
\includegraphics[width=\figwidthB]{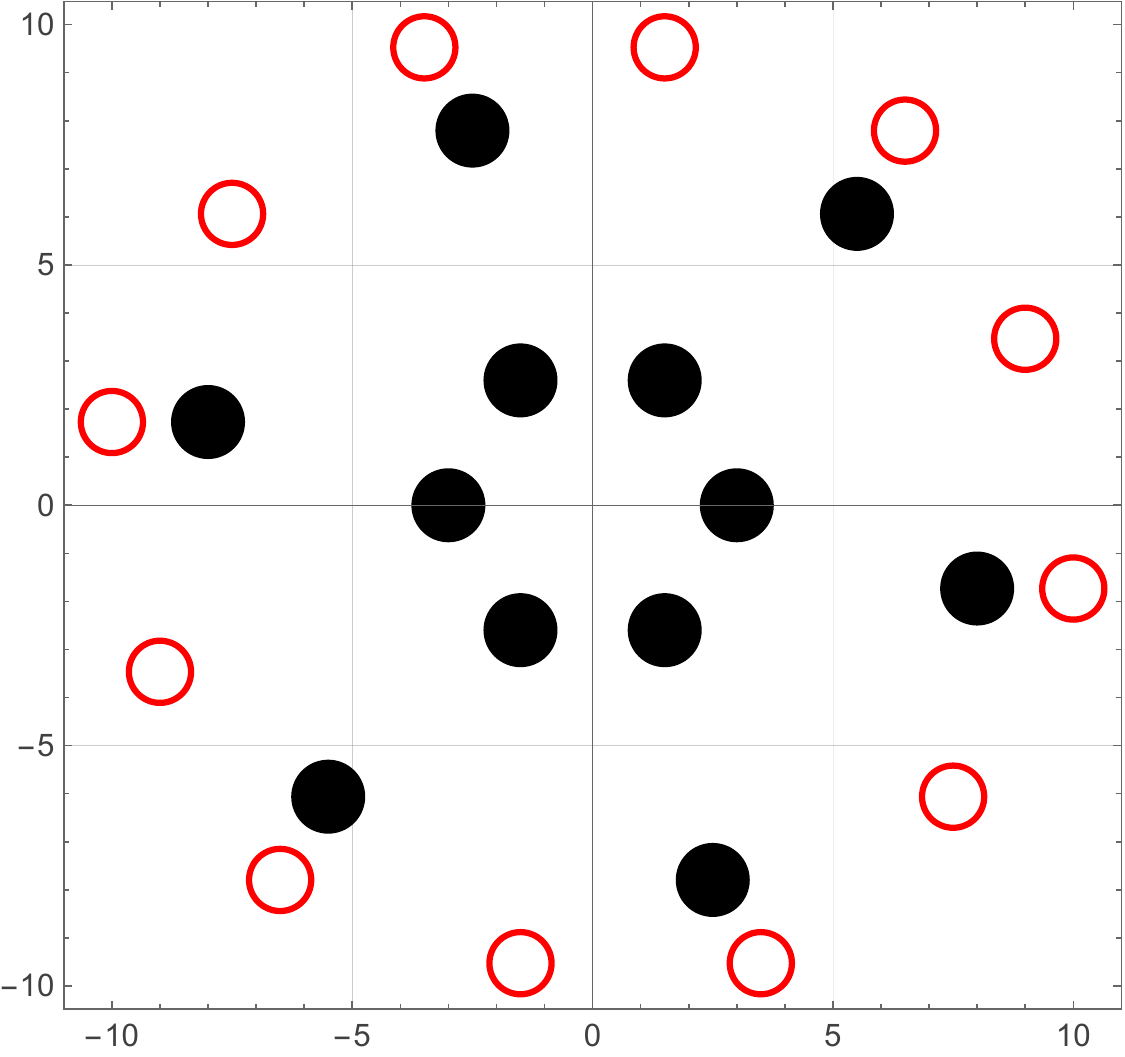} &
\includegraphics[width=\figwidthB]{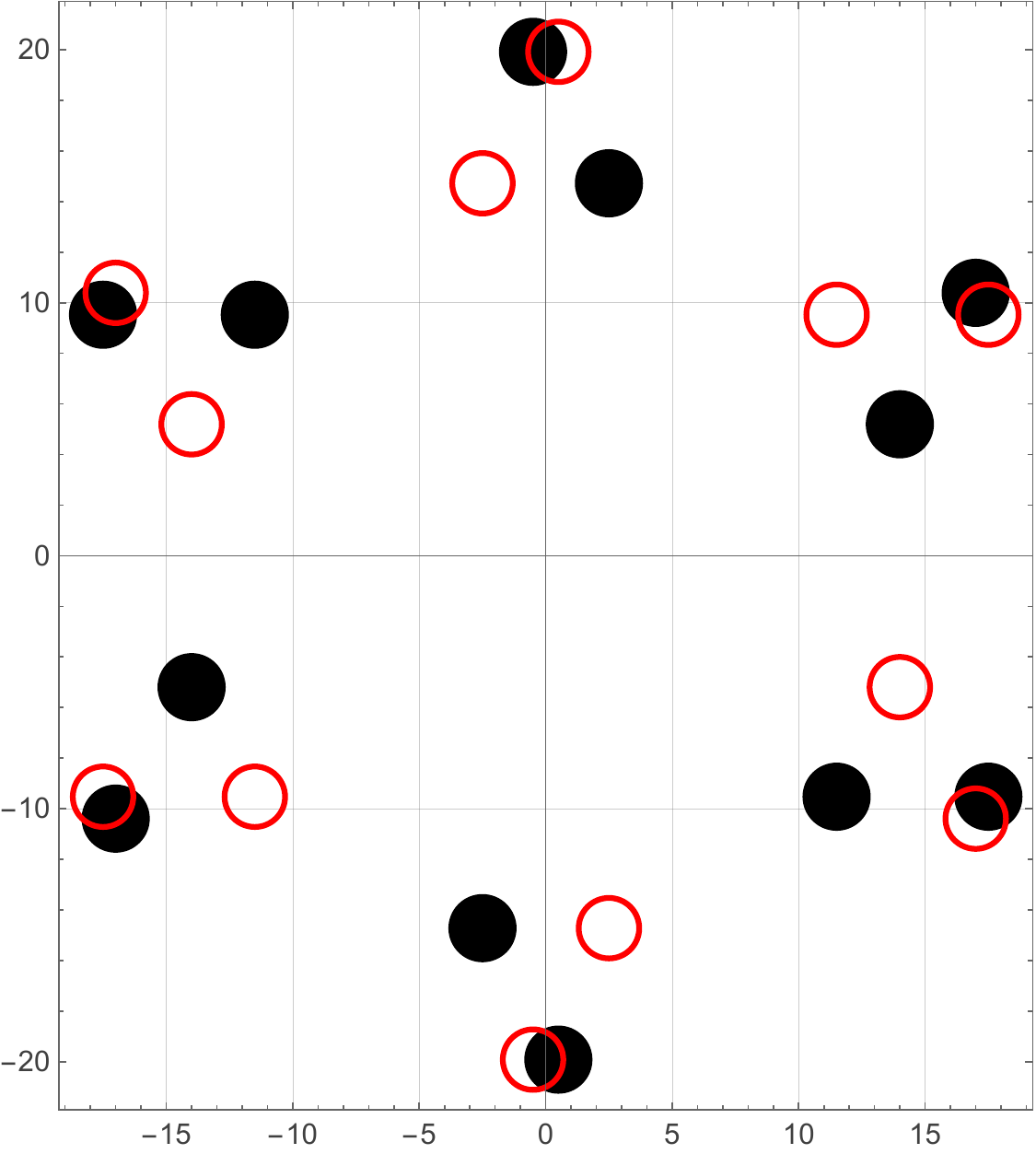} &
\includegraphics[width=\figwidthB]{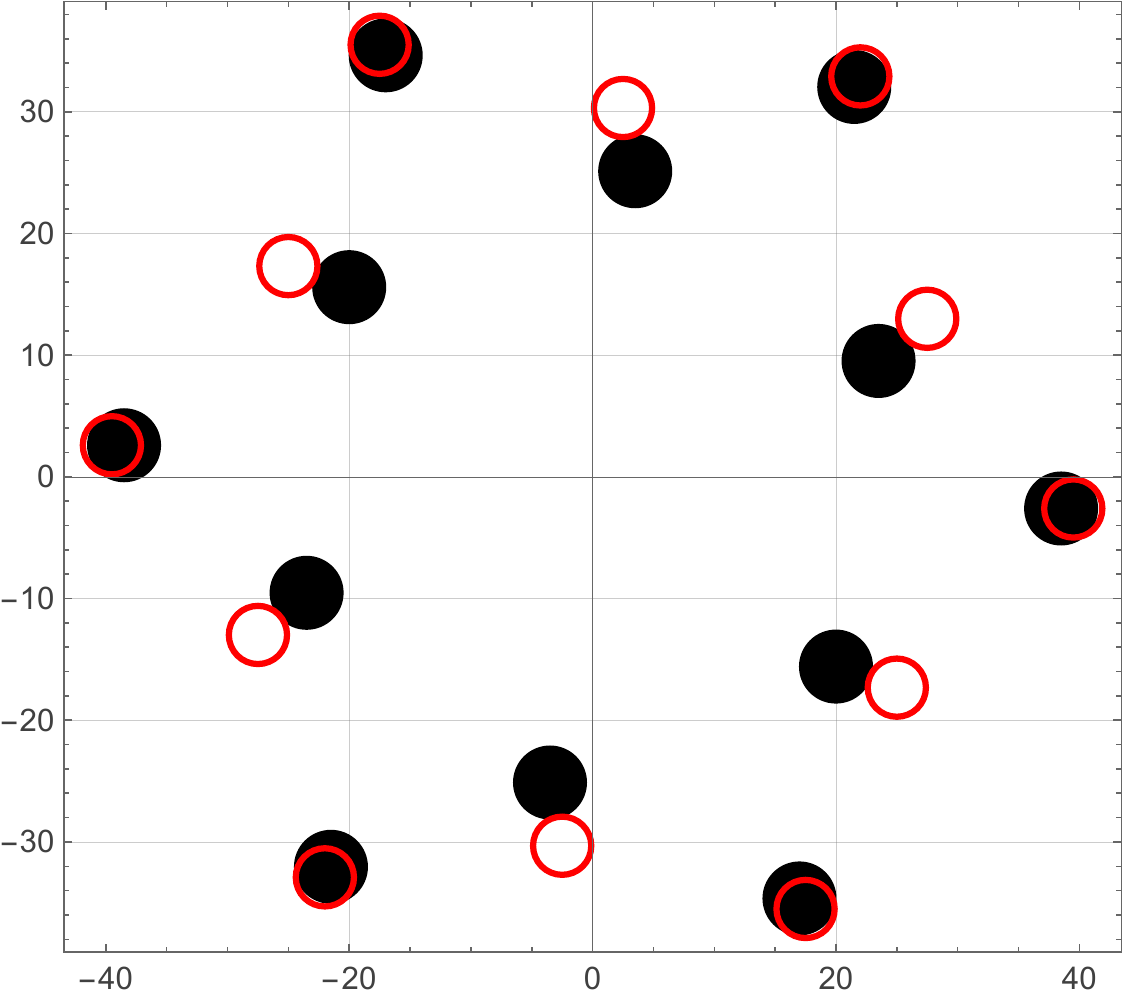}\\*
% 1
\begin{tabular}{c}
$6+\omega,4-3 \omega$\\
$5-\omega,7+3 \omega$
\end{tabular} &
% 2
\begin{tabular}{c}
$3,7-2 \omega$\\
$9-2 \omega,11+4 \omega$
\end{tabular} &
% 3
\begin{tabular}{c}
$17+6 \omega,12-11 \omega$\\
$11-6 \omega,23+11 \omega$
\end{tabular} &
% 4
\begin{tabular}{c}
$37-3 \omega,29+11 \omega$\\
$38-3 \omega,35+15 \omega$
\end{tabular}\\[\figjump]\hline\TS
5 & 6 & 7 & 8\\*
\includegraphics[width=\figwidthB]{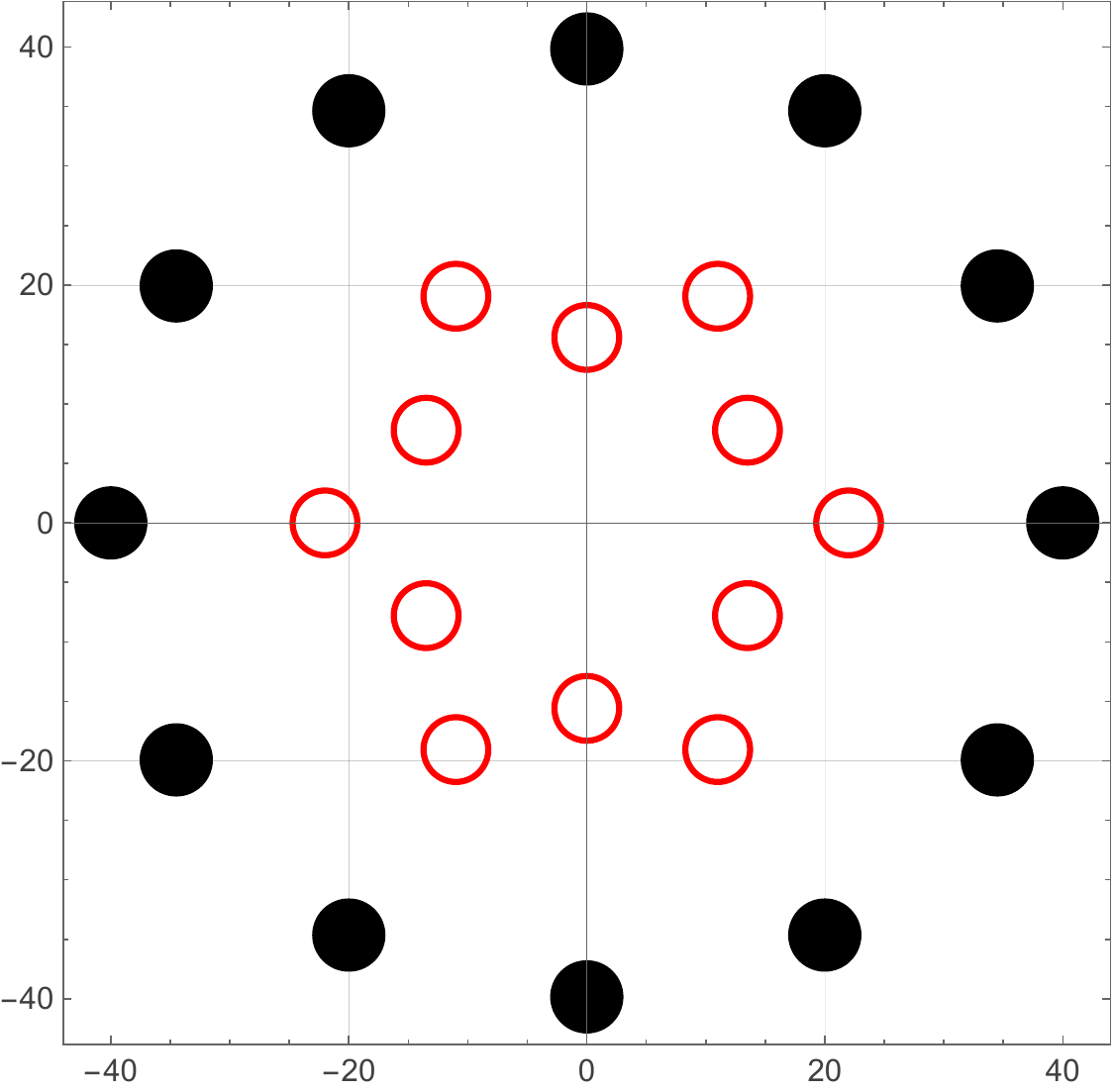} &
\includegraphics[width=\figwidthB]{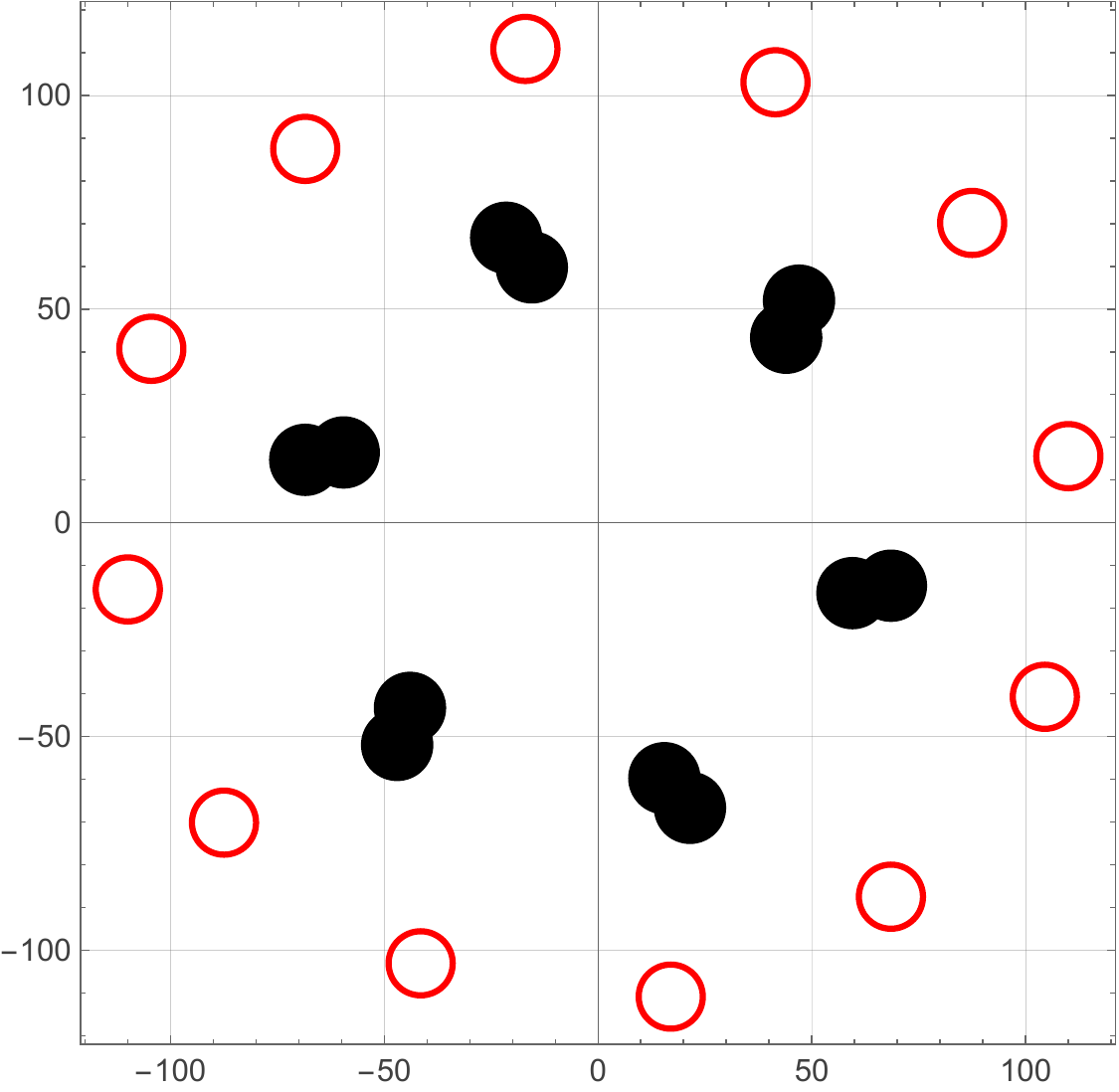} &
\includegraphics[width=\figwidthB]{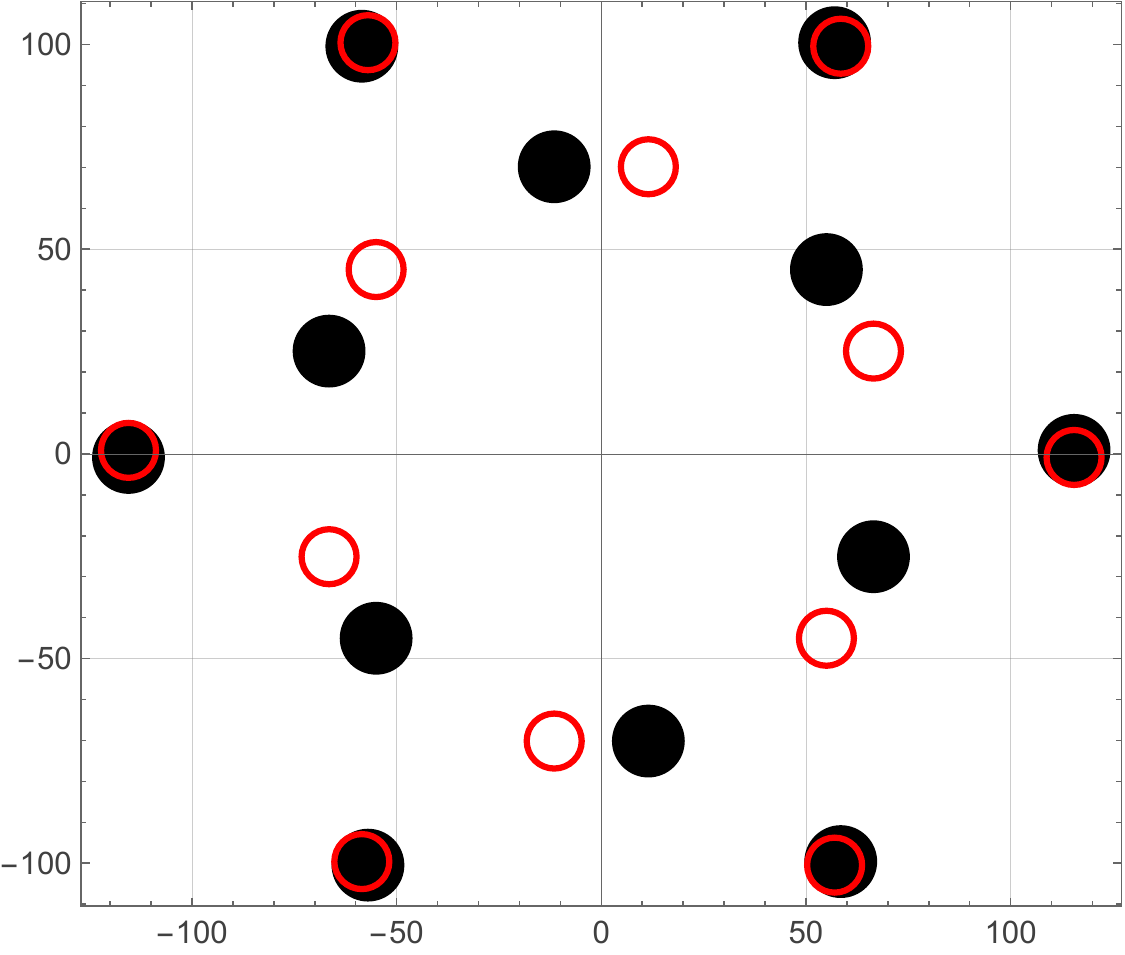} &
\includegraphics[width=\figwidthB]{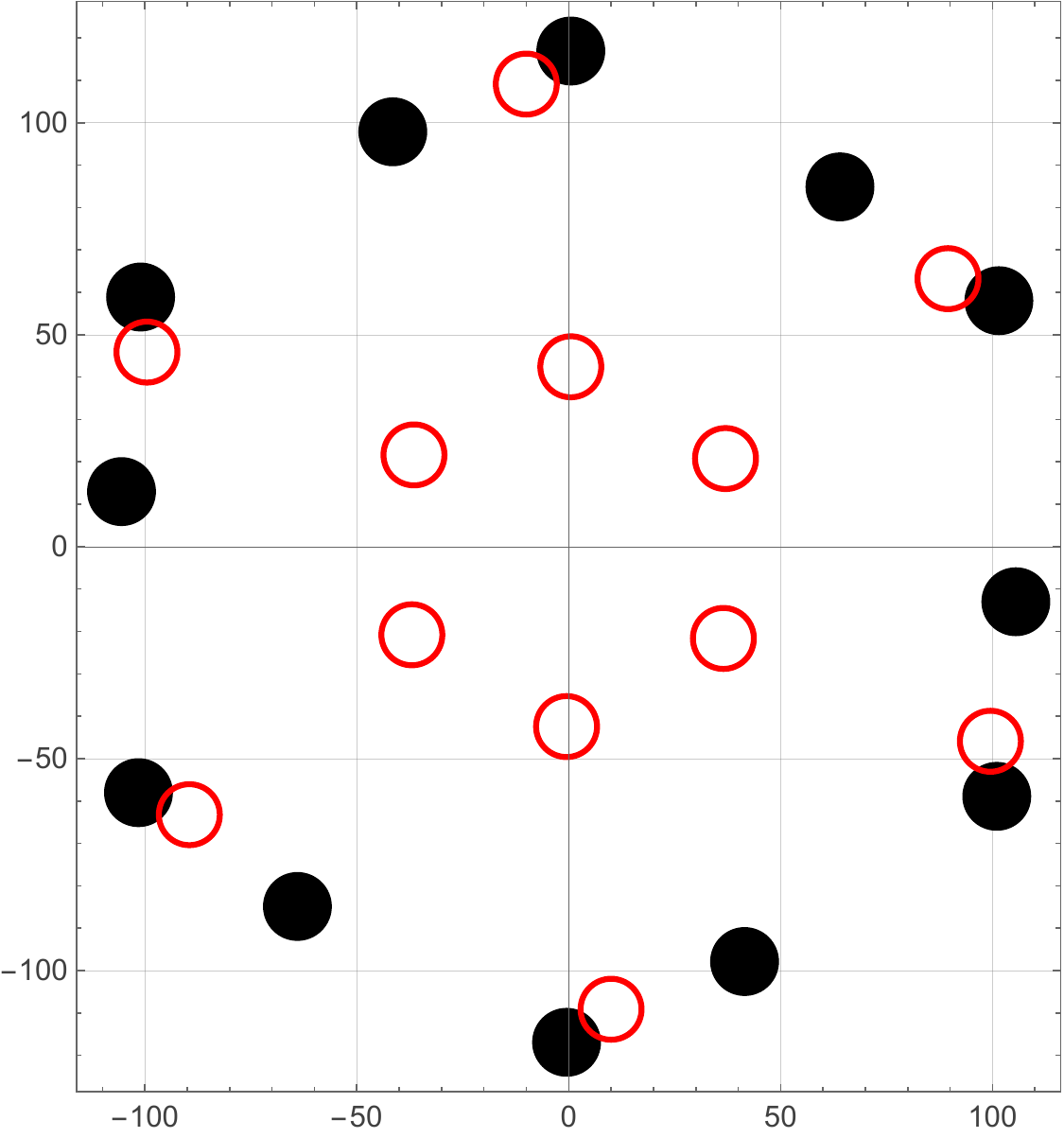}\\*
% 5
\begin{tabular}{c}
$40,23+46 \omega$\\
$22,9+18 \omega$
\end{tabular} &
% 6
\begin{tabular}{c}
$60-17 \omega,50-19 \omega$\\
$119+18 \omega,81-47 \omega$
\end{tabular} &
% 7
\begin{tabular}{c}
$116+\omega,52-29 \omega$\\
$115-\omega,81+29 \omega$
\end{tabular} &
% 8
\begin{tabular}{c}
$98-15 \omega,135+67 \omega$\\
$49+24 \omega,73-53 \omega$
\end{tabular}\\[\figjump]\hline\TS
9 & 10 & &\\*
\includegraphics[width=\figwidthB]{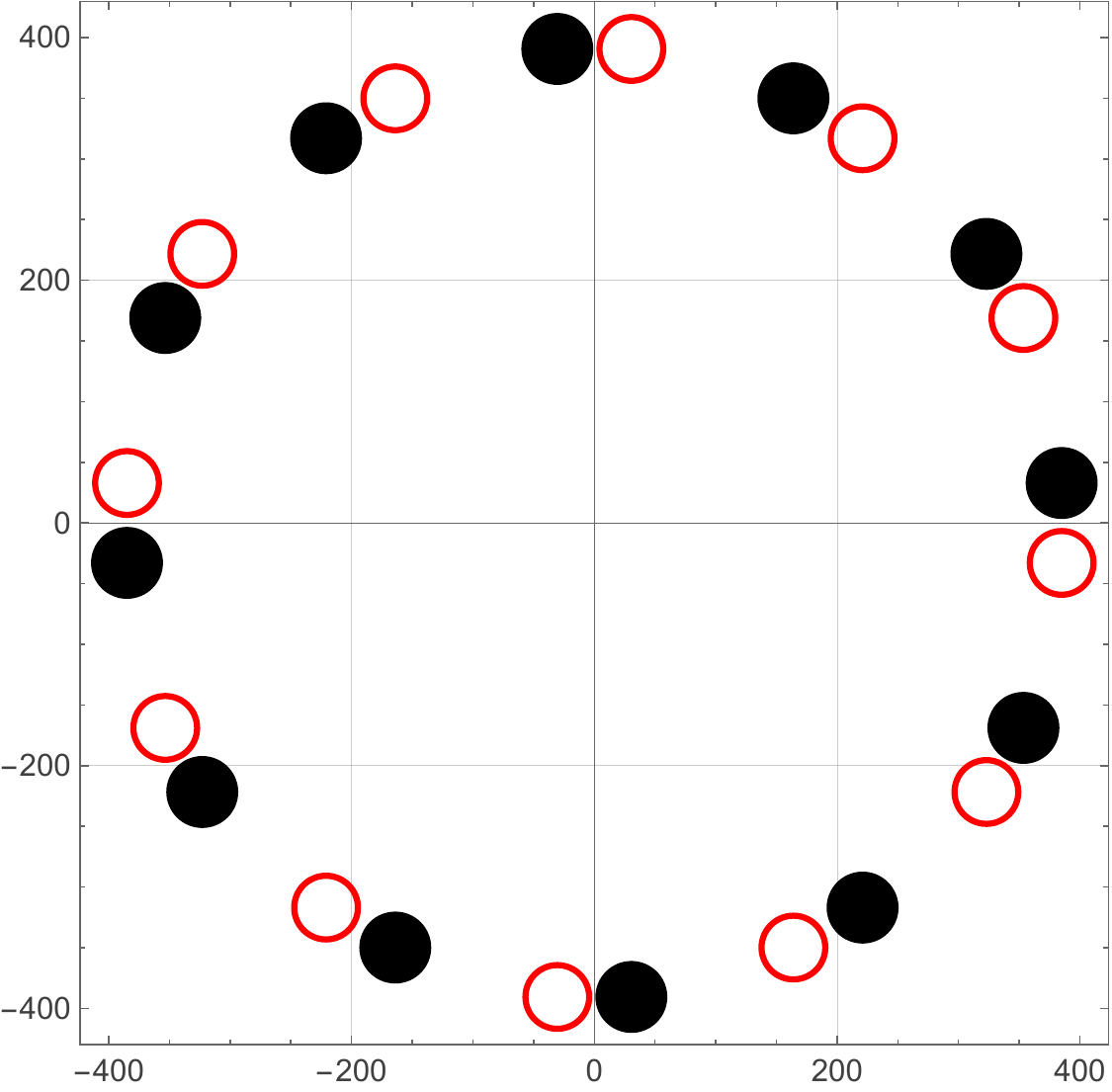} &
\includegraphics[width=\figwidthB]{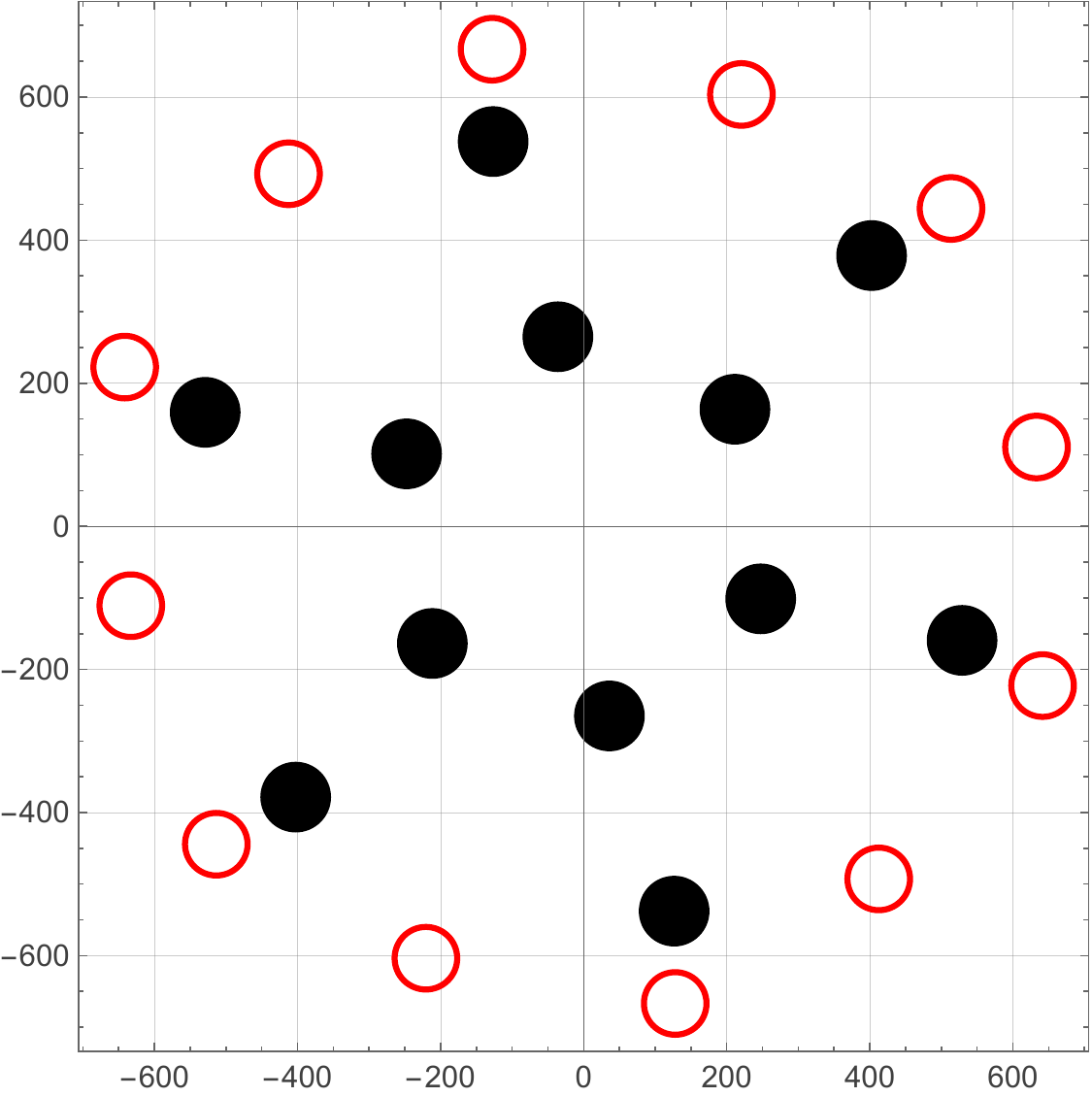} &
&
\\*
% 9
\begin{tabular}{c}
$404+38 \omega,256-195 \omega$\\
$366-38 \omega,451+195 \omega$
\end{tabular} &
% 10
\begin{tabular}{c}
$189-117 \omega,437-184 \omega$\\
$697+128 \omega,513-257 \omega$
\end{tabular} &
&\\[\figjump]\hline
\end{longtable}%
}

{\tiny%
\begin{longtable}{|c|c|c|}
\caption{New symmetric PTE solutions of size $n=12$ over the Eisenstein integers, generated using the elliptic curve of Section~\ref{secInfiniteE}.}\label{tblE12E}\\\hline\TS
11 & 12 & 13\\*
\includegraphics[width=\figwidthB]{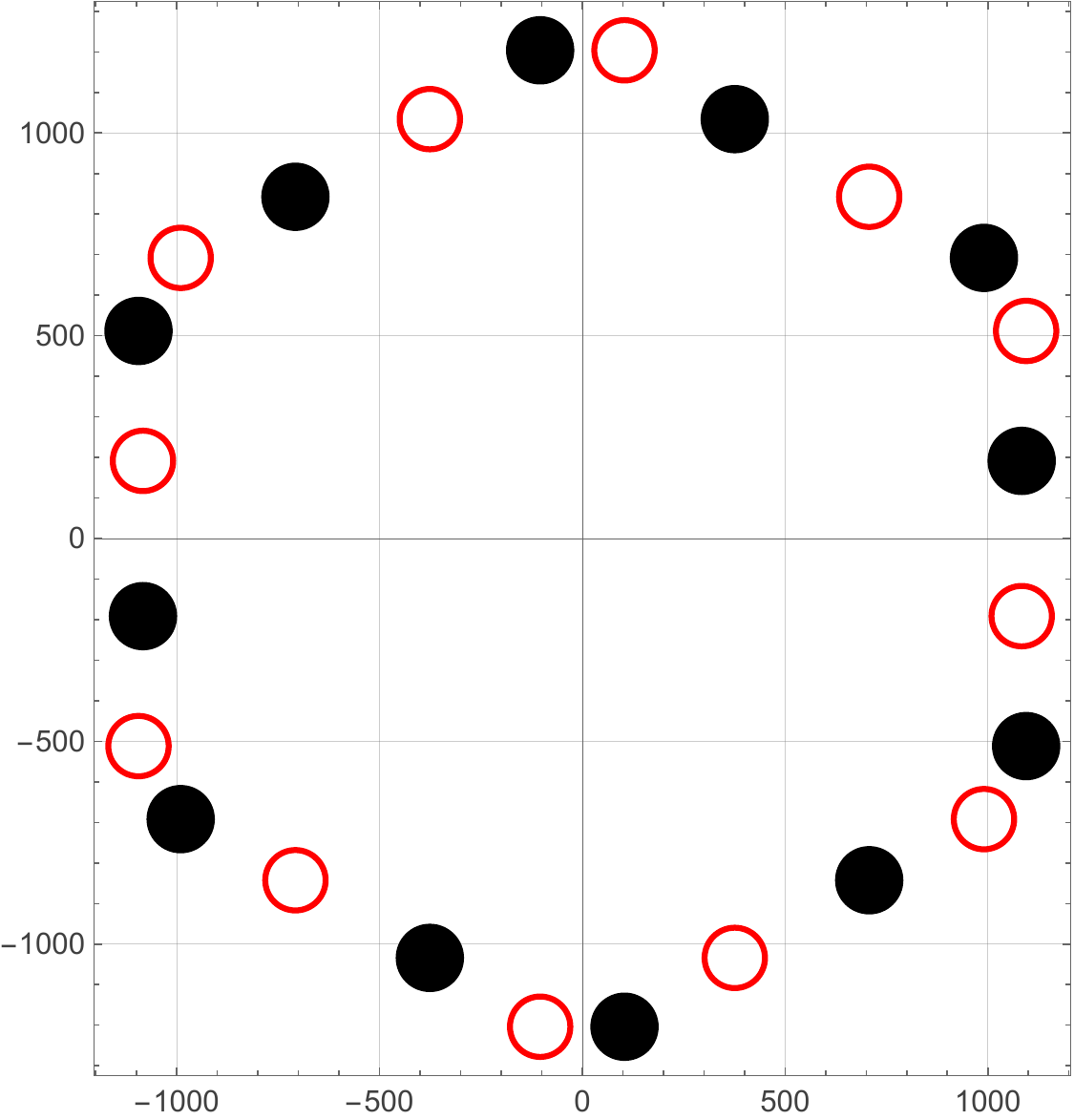} &
\includegraphics[width=\figwidthB]{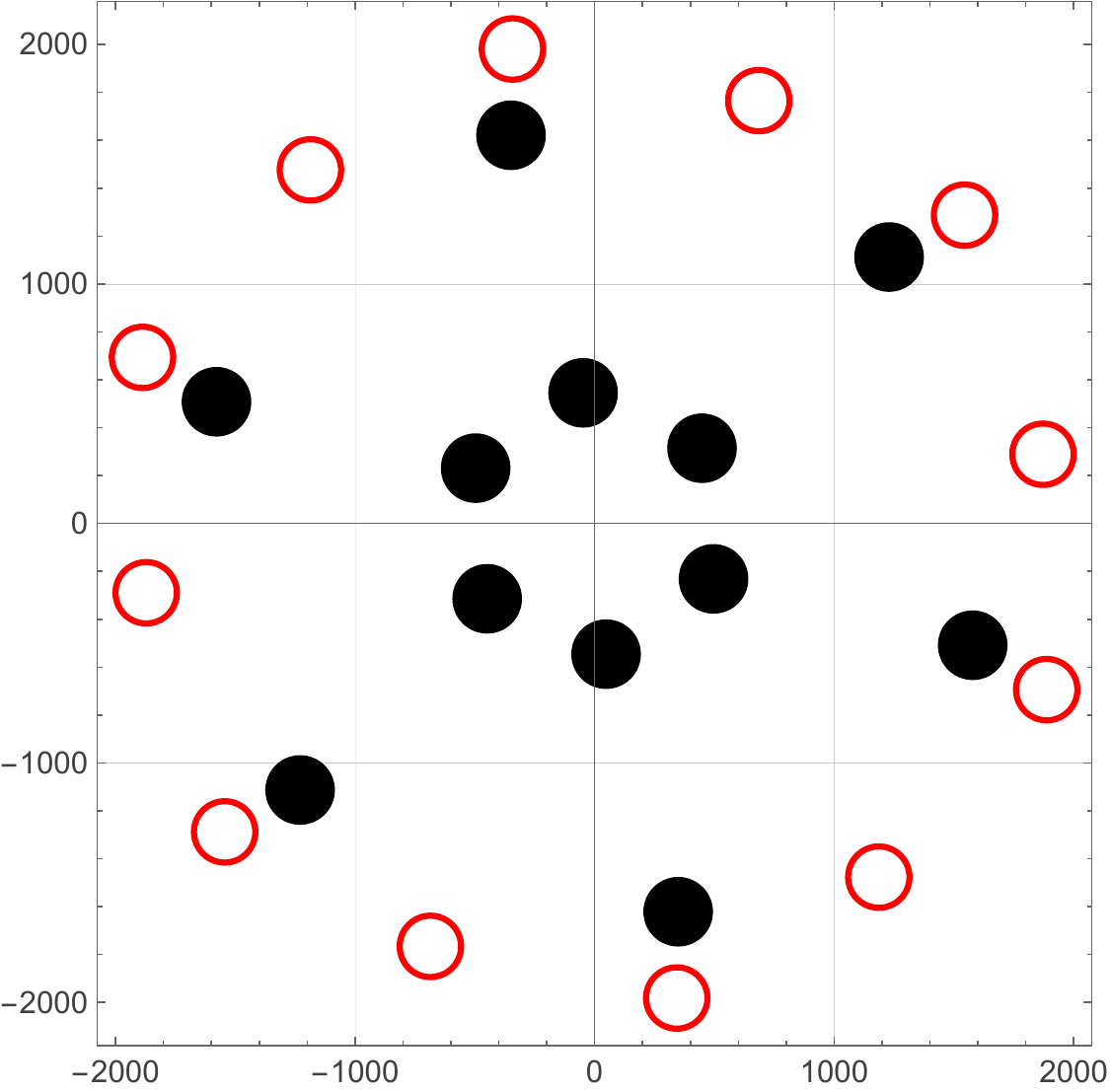} &
\includegraphics[width=\figwidthB]{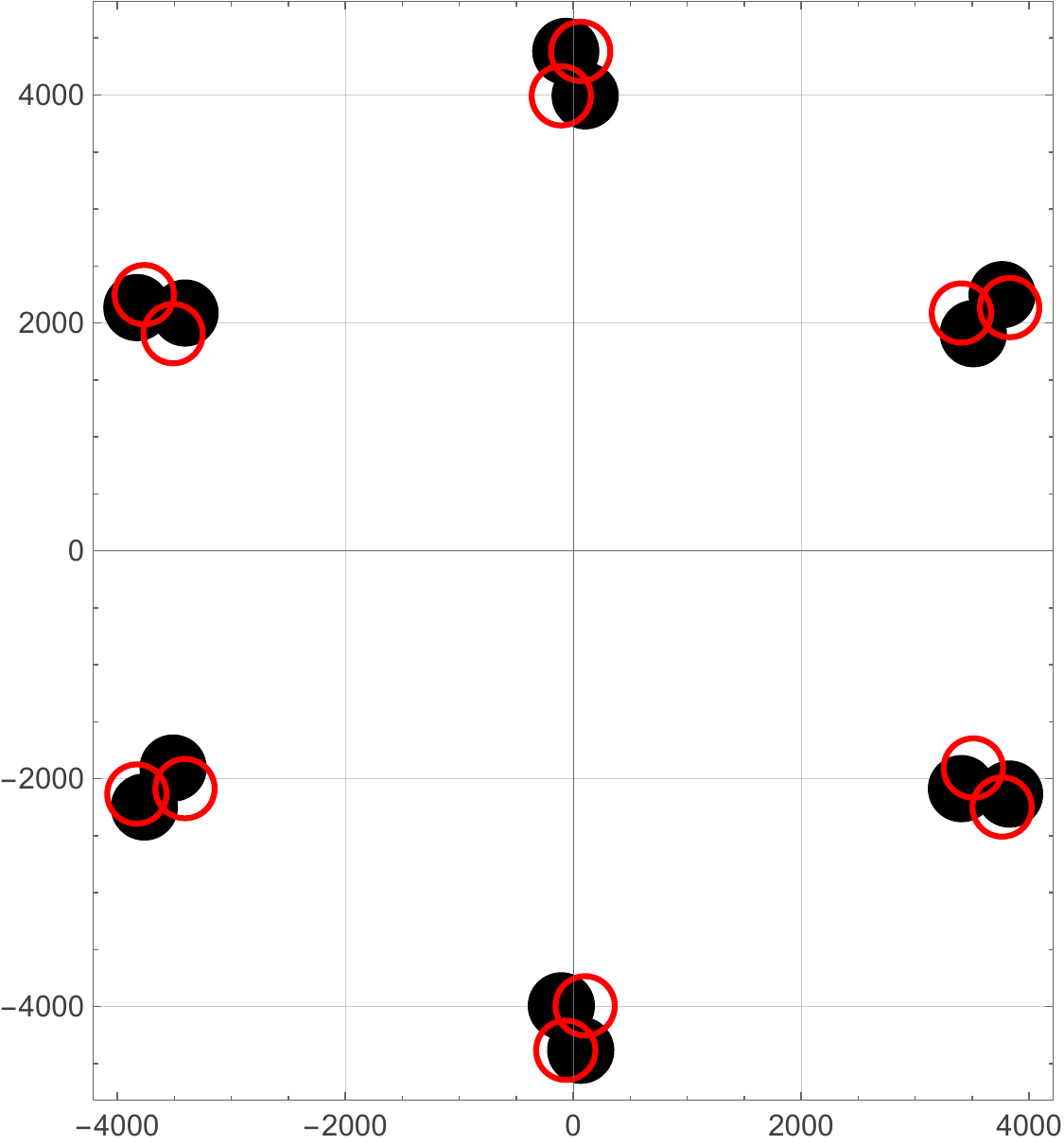}\\*
% E1
\begin{tabular}{c}
$1194 + 221 \omega, 799 - 591 \omega$\\
$973 - 221 \omega, 1390 + 591 \omega$
\end{tabular} &
% E2
\begin{tabular}{c}
$363 - 267 \omega, 1285 - 587 \omega$\\
$2039 + 334 \omega, 1487 - 801 \omega$
\end{tabular} &
% E3
\begin{tabular}{c}
$4611 + 2201 \omega, 2596 - 2465 \omega$\\
$2410 - 2201 \omega, 5061 + 2465 \omega$
\end{tabular}\\[\figjump]\hline\TS
14 & 15 & 16\\*
\includegraphics[width=\figwidthB]{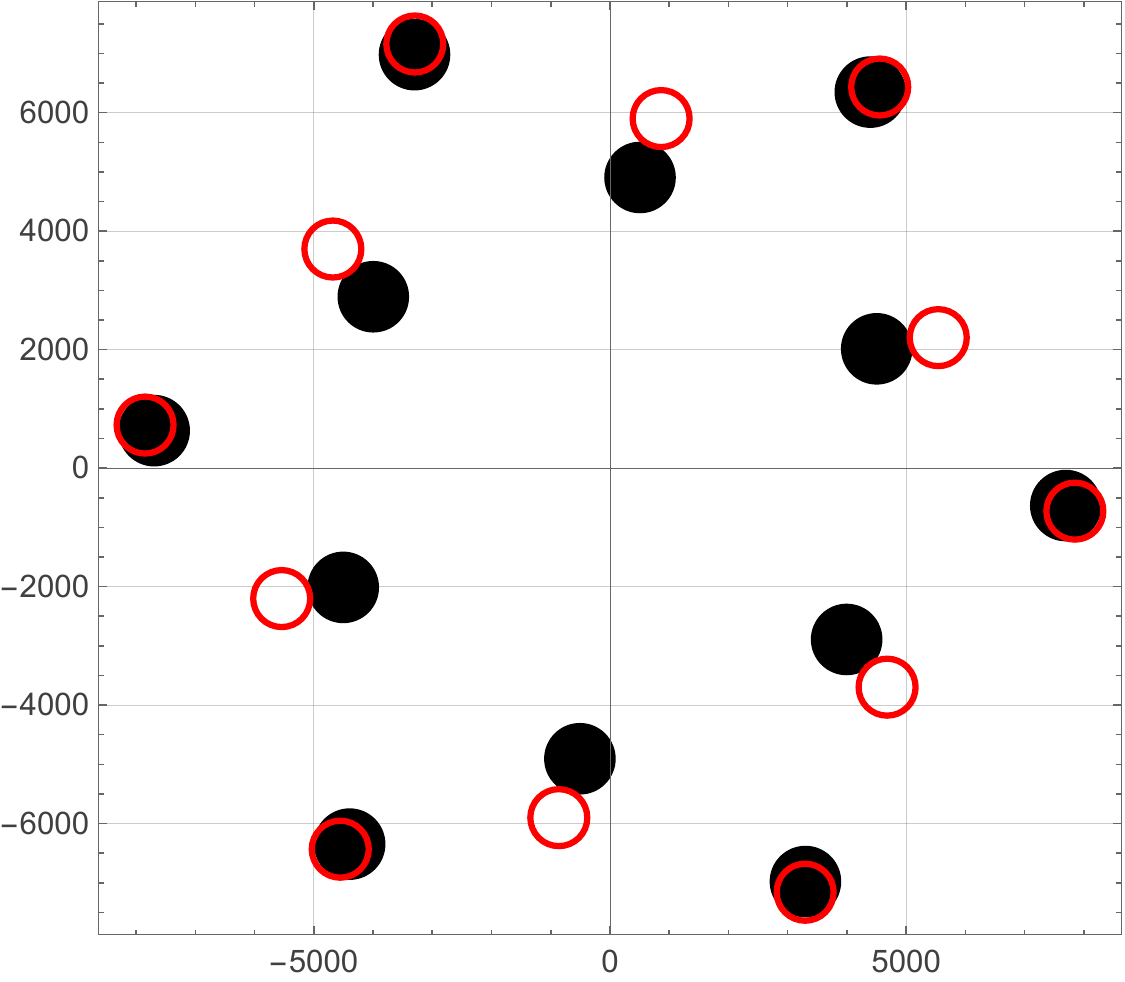} &
\includegraphics[width=\figwidthB]{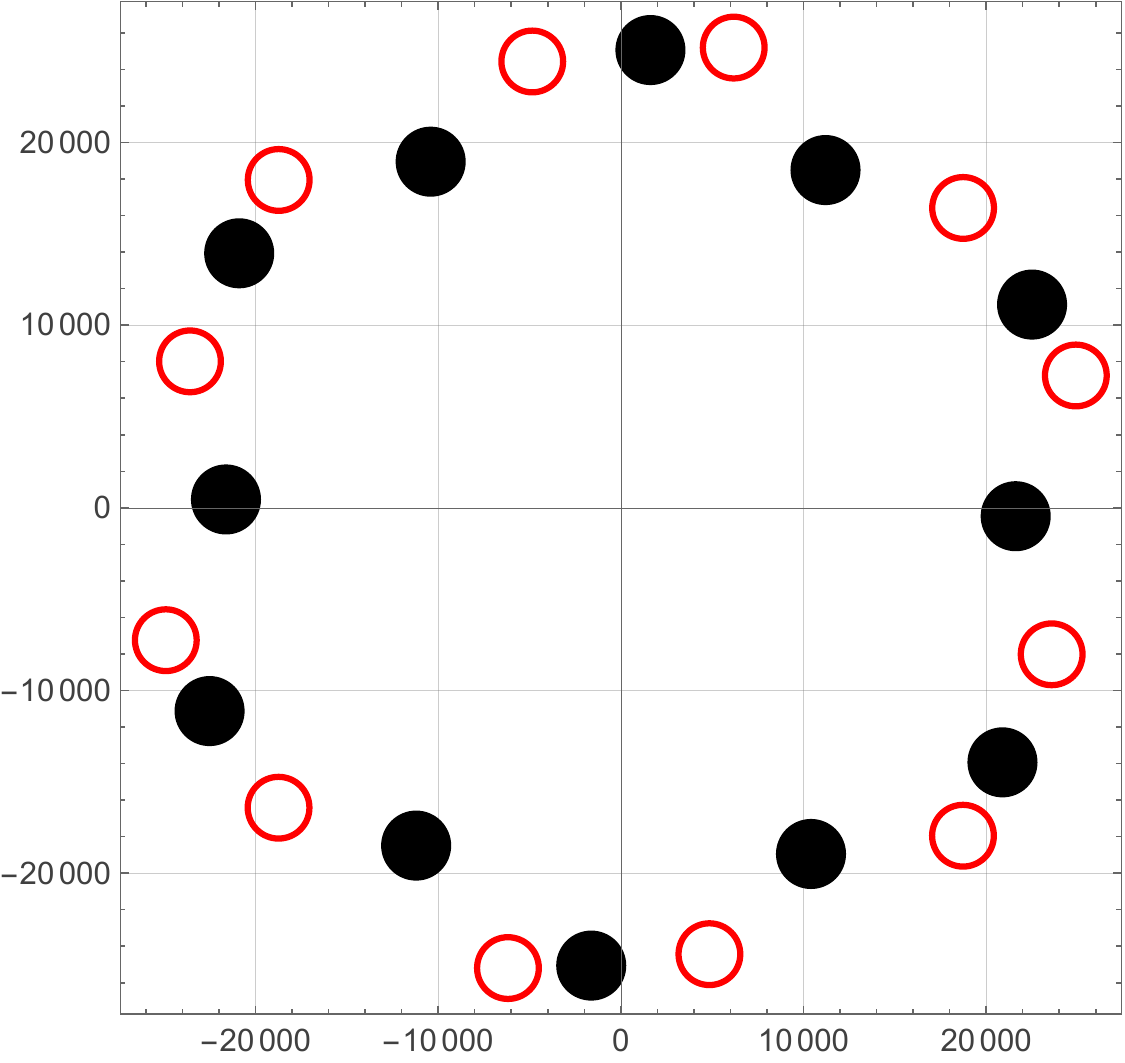} &
\includegraphics[width=\figwidthB]{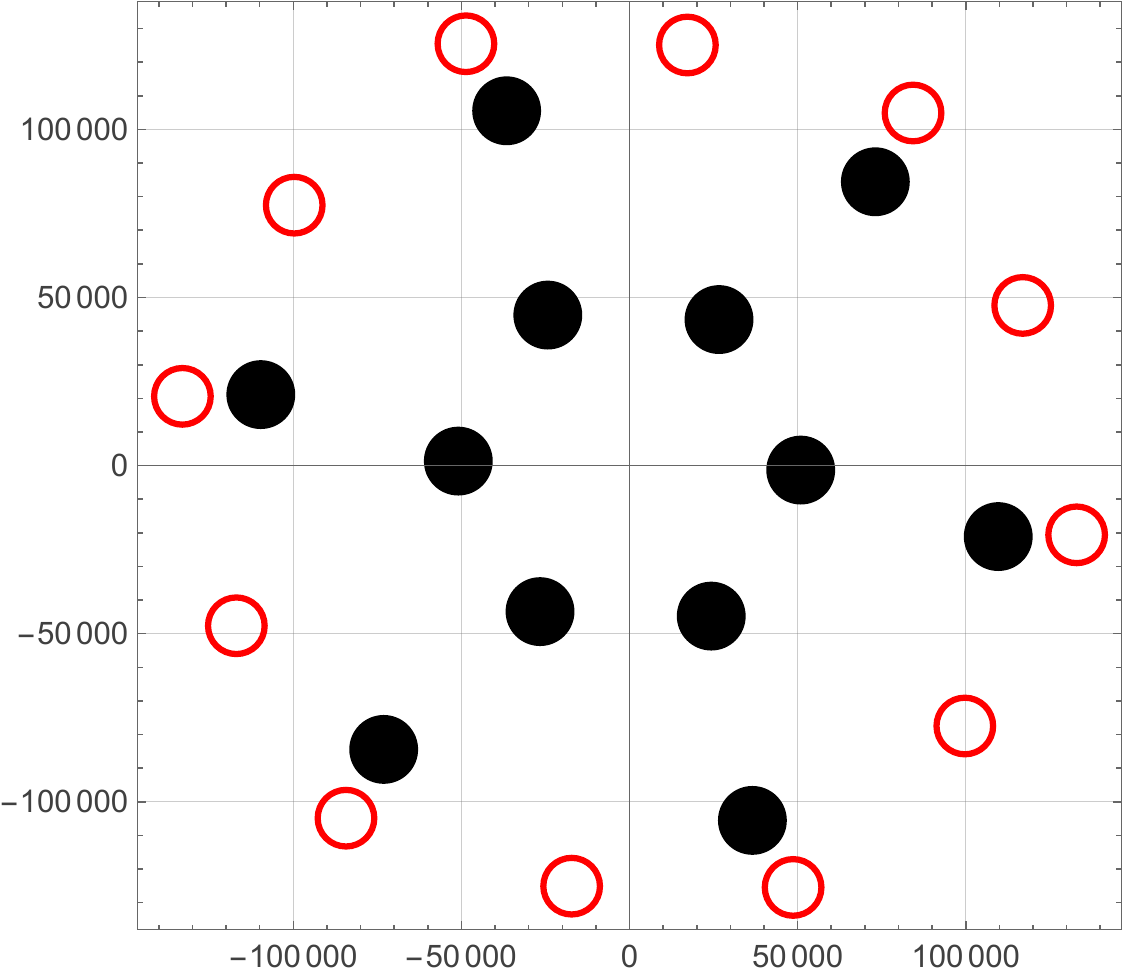}\\*
% E4
\begin{tabular}{c}
$7329 - 730 \omega, 5665 + 2325 \omega$\\
$7428 - 839 \omega, 6813 + 2543 \omega$
\end{tabular} &
% E5
\begin{tabular}{c}
$21351 - 530 \omega, 28937 + 12848 \omega$\\
$29093 + 8367 \omega, 18956 - 9259 \omega$
\end{tabular} &
% E6
\begin{tabular}{c}
$50151 - 1542 \omega$,\\
$97474 - 24381 \omega$;\\
$121095 - 23782 \omega$,\\
$144445 + 55007 \omega$
\end{tabular}\\[\figjump]\hline\TS
17 & 18 & 19\\*
\includegraphics[width=\figwidthB]{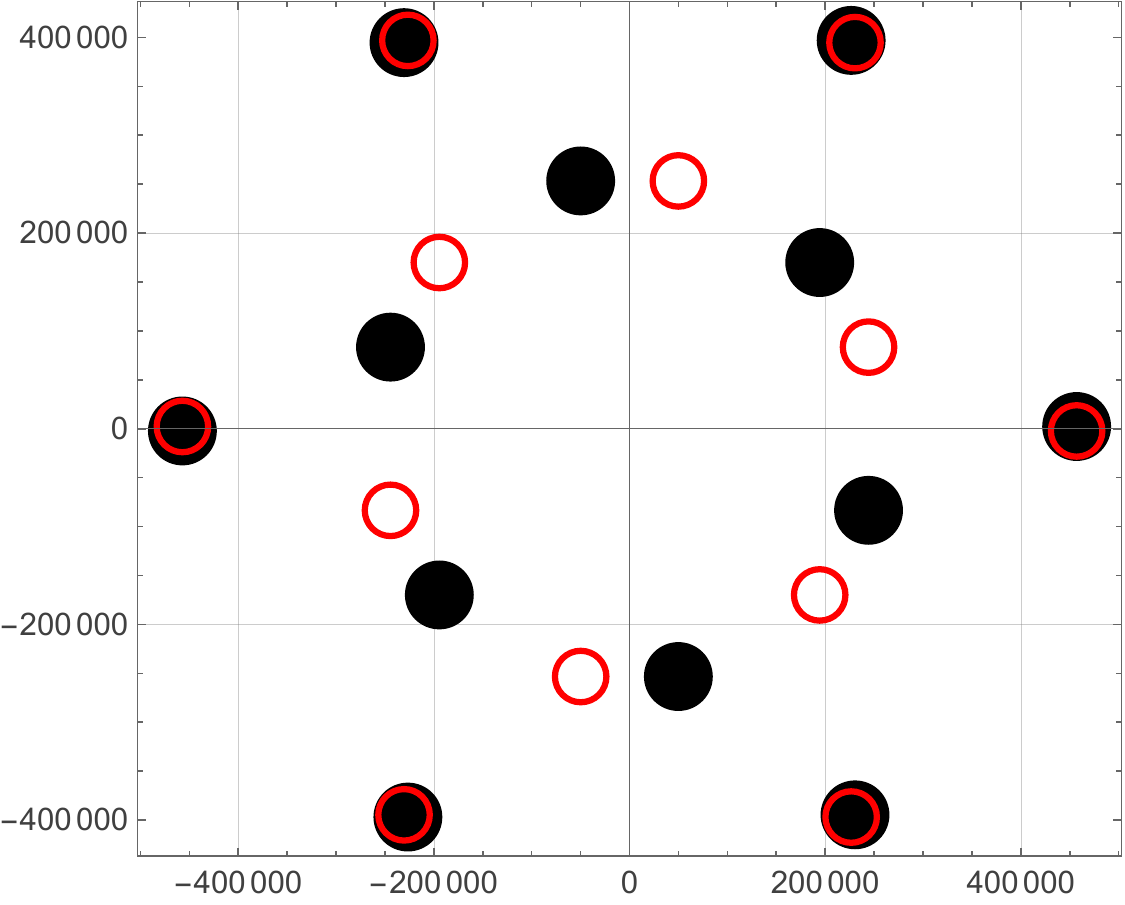} &
\includegraphics[width=\figwidthB]{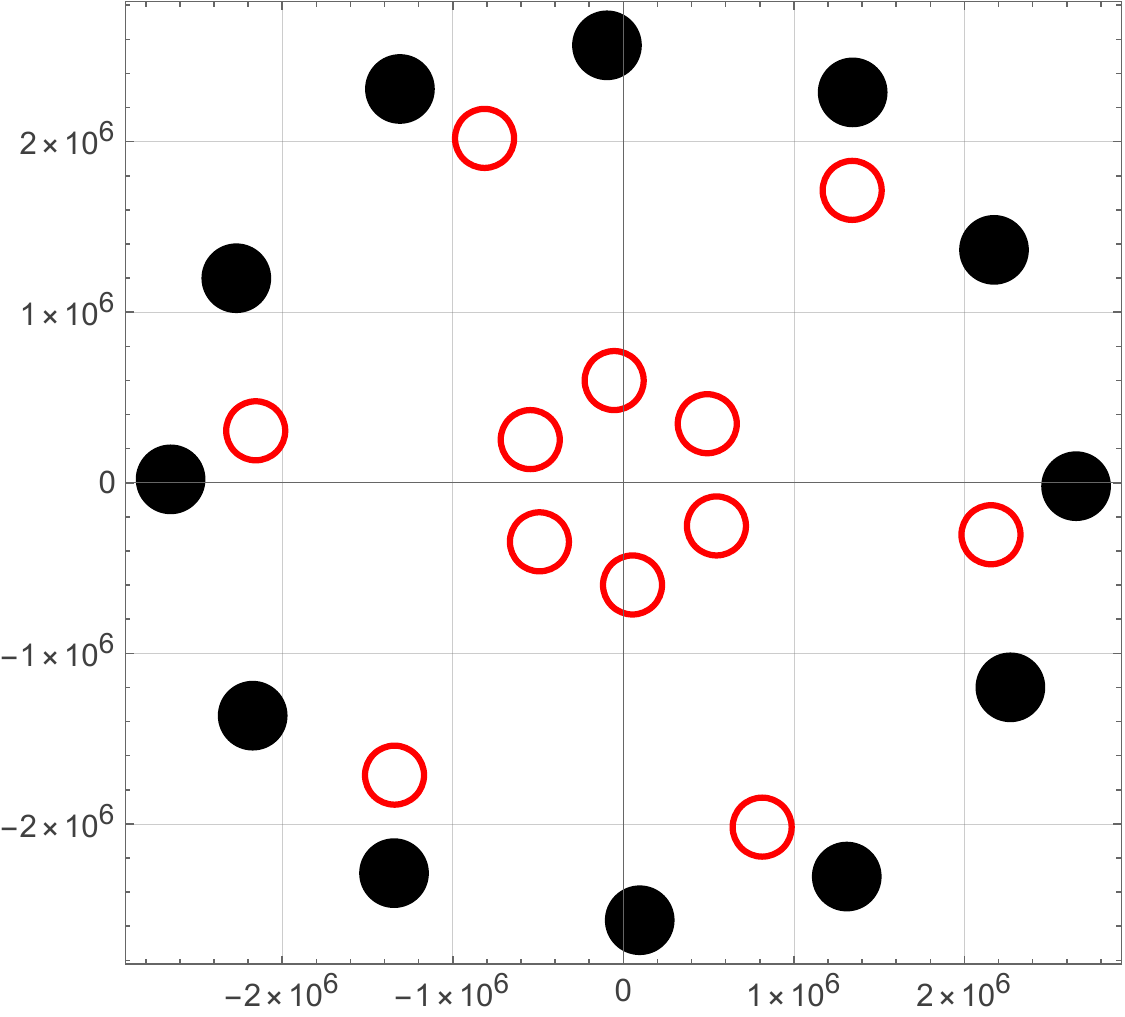} &
\includegraphics[width=\figwidthB]{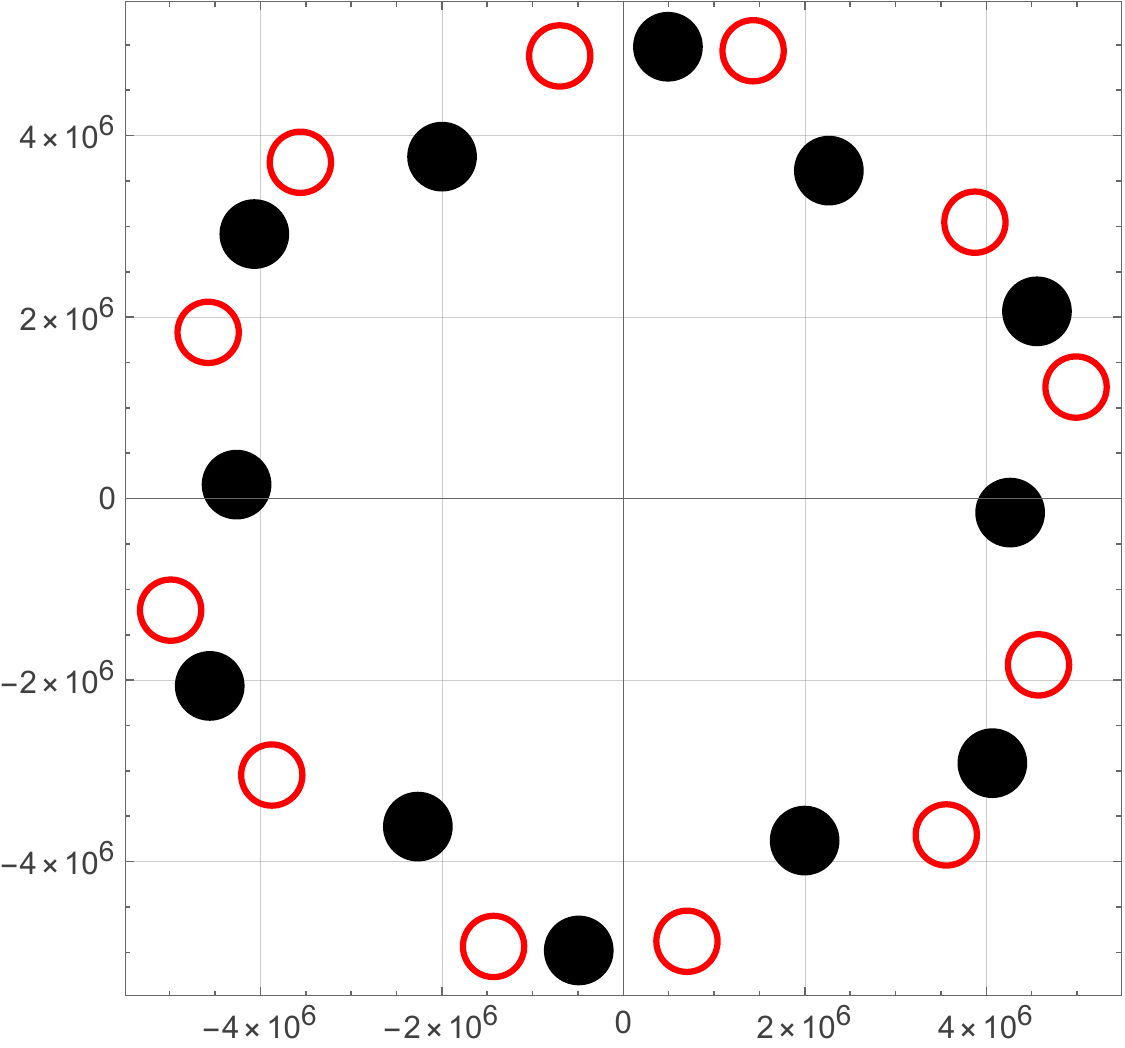}\\*
% E7
\begin{tabular}{c}
$458360 + 2629 \omega$,\\
$196174 - 96317 \omega$;\\
$455731 - 2629 \omega$,\\
$292491 + 96317 \omega$
\end{tabular} &
% E8
\begin{tabular}{c}
$2643048 - 23105 \omega$,\\
$1576946 - 1384907 \omega$;\\
$399789 - 292209 \omega$,\\
$1979651 -  351916 \omega$
\end{tabular} &
% E9
\begin{tabular}{c}
$4173629 - 177804 \omega$,\\
$5749971 + 2383465 \omega$;\\
$5698849 + 1419229 \omega$,\\
$3517602 - 2115589 \omega$
\end{tabular}\\[\figjump]\hline
\end{longtable}%
}

 \end{document}